%% file: 0_main.tex
\documentclass[a4paper]{amsart}

\usepackage{graphicx} % for inserting images
\usepackage{amsmath} % standard math package 
\usepackage{amsfonts} % math fonts
\usepackage{amsthm} % thm environment upgrade
\usepackage{xcolor} % changing color of text, e.g. \textcolor
\usepackage{paralist} % enumerations, e.g. compactenum
\usepackage{verbatim} % comment environment
\usepackage{amssymb} % mathsymbols, e.g. Vdash
\usepackage[shortlabels]{enumitem} % resume for enumerations
\usepackage[colorlinks=true,linkcolor=blue]{hyperref} % links for theorems and sections
\usepackage{circuitikz} % line diagrams
\usepackage{tikz-cd} % commutative diagrams
\usepackage{adjustbox} % scaling boxes

\usepackage[sorting=nyt,
            backend=biber,
			style=numeric,
			isbn=false,
			doi=false
			]{biblatex}
\DeclareNameAlias{author}{family-given}			
\newcommand*{\Col}[2]{{\mathrm{Col}(#1,#2)}}
\newcommand*{\Lev}[2]{{\mathrm{Col}(#1,{<}#2)}}

\newcommand*{\R}{\mathbb{R}}
\newcommand*{\uB}{\mathsf{uB}}
\newcommand*{\uBp}{\mathsf{uBp}}
\newcommand*{\AD}{\mathsf{AD}}
\newcommand*{\ZF}{\mathsf{ZF}}
\newcommand*{\ZFC}{\mathsf{ZFC}}

\newcommand*{\DC}{\mathsf{DC}}
\newcommand*{\Unif}{\mathsf{Uniformization}}
\newcommand*{\Sealing}{\mathsf{Sealing}}
\newcommand*{\Treg}{{\Theta_{\mathsf{reg}}}}

\newcommand*{\rest}{{\upharpoonright}}
\newcommand*{\medcap}{\mathbin{\scalebox{1.5}{\ensuremath{\cap}}}}

\DeclareMathOperator{\id}{id}
\DeclareMathOperator{\dom}{dom}
\DeclareMathOperator{\lh}{lh}
\DeclareMathOperator{\Ord}{Ord}
\DeclareMathOperator{\HOD}{HOD}
\DeclareMathOperator{\OD}{OD}
\DeclareMathOperator{\cg}{cg}

\DeclareMathOperator{\range}{range}
\DeclareMathOperator{\crit}{crit}

\DeclareMathOperator{\trcl}{trcl}
\DeclareMathOperator{\mad}{mad}
\DeclareMathOperator{\Perm}{Perm}

\DeclareMathOperator{\Hom}{Hom}
\DeclareMathOperator{\cof}{cof}
\DeclareMathOperator{\Hull}{Hull}

\DeclareMathOperator{\TW}{TW}
\DeclareMathOperator{\meas}{meas}
\DeclareMathOperator{\oc}{oc}

\DeclareMathOperator{\sprt}{sprt}
\DeclareMathOperator{\Ult}{Ult}
\DeclareMathOperator{\SVC}{SVC}

\newtheorem{theorem}{Theorem}[section]
\newtheorem{corollary}[theorem]{Corollary}
\newtheorem{lemma}[theorem]{Lemma}
\newtheorem{conjecture}[theorem]{Conjecture}
\newtheorem{fact}[theorem]{Fact}
\newtheorem{proposition}[theorem]{Proposition}
\newtheorem{claim}{Claim}[theorem]

\theoremstyle{definition}
\newtheorem{definition}[theorem]{Definition}
\newtheorem{remark}[theorem]{Remark}
\newtheorem{question}[theorem]{Question}
\newtheorem*{remark*}{Remark}

    \makeatletter
    \patchcmd{\@startsection}
      {\@sect{#1}{\@m}}
      {\@sect{#1}{\@M}}
      {}
      {\PackageError{tocfix}{Could not patch starred headings}{}}
    \makeatother

    \makeatletter
    \renewcommand{\l@subsection}{\@tocline{2}{0pt}{1.75em}{5pc}{}}
    \makeatother

\begin{document}

\title{A coarse core model induction argument}

\author{Lukas Koschat} \address{Lukas Koschat, Institut f\"ur Diskrete Mathematik und Geometrie, TU Wien, Wiedner Hauptstra{\ss}e 8-10/104, 1040 Wien, Austria.}
\email{lukas.koschat@tuwien.ac.at}
\author{Sandra M\"uller} \address{Sandra M\"uller, Institut f\"ur Diskrete Mathematik und Geometrie, TU Wien, Wiedner Hauptstra{\ss}e 8-10/104, 1040 Wien, Austria.}
\email{sandra.mueller@tuwien.ac.at}
\author{Grigor Sargsyan} \address{Grigor Sargsyan, IMPAN,Warsaw, Poland.}
\email{gsargsyan@impan.pl}

\thanks{This research was funded in part by the Austrian Science Fund (FWF) [10.55776/Y1498, 10.55776/I6087]. The third author's work is funded by the National Science Centre, Poland under the Weave-UNISONO call in the Weave program, registration number UMO-2021/03/Y/ST1/00281. For the purpose of open access, the authors have applied a CC BY public copyright license to any Author Accepted Manuscript version arising from this submission.}

\maketitle

\begin{abstract}
Assuming two supercompact cardinals $\kappa < \lambda$ and a proper class of regular limits of Woodin cardinals, we show that there are cofinally many $\OD$-closed LSA-pointclasses in the minimal proper class inner model containing all universally Baire sets.
Under the same assumptions, we also show that, after collapsing $2^{\lambda}$ to $\aleph_0$, the uB-powerset $\uBp$, introduced in \cite{MuellerSargsyan2025}, has cofinality $\omega$, and weak Sealing holds for $L(\uBp^{\omega})$ in the collapse extension.
\end{abstract}

\tableofcontents

\section{Introduction}

    \input{1_intro}
    
\section{Preliminaries}

    \input{21_ACXandTreg}

    \input{22_homsys}

    \input{23_flipping}

    \input{24_vopenka}
    
    \input{25_geniter}

\section{uBp and Chang-over-uBp}

    \input{31_uBp}

    \input{32_chang}

\section{Ultrapowers of uBp}\label{ultrapowers}

\input{41_seals}

    \input{42_coh-seq}

    \input{43_factors}

    \input{44_R-ult}

    \input{45_quasi-factors}

\section{The cofinality of uBp}\label{cof-omega}

    \input{50_cof-omega}

\section{Full models of LSA in L(uB)}\label{lsa}

    \input{60_lsa}

\paragraph{Use of artificial intelligence.}
OpenAI's ChatGPT was only used for proofreading
and suggestions regarding English usage and style.

\printbibliography
        
\end{document}

%% file: 1_intro.tex
Core Model Induction is a powerful technique for establishing lower bounds on the consistency strength of theories (see e.g.\ \cite{Steel2005PFA,Ketchersid2000,SchindlerSteelCMI,AdolfSargsyanTrangWilsonZeman2024,SargsyanTrang2024lsa}).
For technical reasons, however, the standard Core Model Induction is confined to the realm below a Woodin cardinal that is a limit of Woodin cardinals, which is roughly as far as current fine-structural analysis allows us to understand the relevant mice and determinacy models.
Our main result for the first time applies techniques inspired by Core Model Induction beyond this threshold by circumventing the need for fine-structural mice, instead relying solely on so-called coarse methods.
Before stating the main theorem, we briefly describe its context, the question it addresses, and the philosophy underlying our approach.

\subsection*{Mice and iteration strategies}
Drawing on Steel's perspective on Gödel's program \cite{Steel2014Goedel}, the third author and Trang describe in \cite{SargsyanTrang2024} the central goal of inner model theory as building bridges between different axiomatic frameworks, such as large cardinal axioms, forcing axioms, and determinacy axioms.
These bridges are established through the construction of canonical inner models, known as mice, which are inner models with large cardinals that have fine-structural properties resembling those of Gödel's $L$.
The historically first instance of such a canonical inner model is Kunen's $L[U]$, the canonical inner model for a measurable cardinal.
In \cite{Kunen1970} Kunen showed that for any two instances, say $L[U]$ and $L[U']$, there is an iterated ultrapower embedding from one into the other.
It follows that every sentence true in $L[U]$ is also true in $L[U']$, and vice versa.
Today, we know how to construct canonical inner models with Woodin cardinals \cite{MitchellSteel2017fsit}, and even with a Woodin cardinal that is a limit of Woodin cardinals \cite{Neeman2002}, which currently stands as the strongest known result in this direction.
These modern mice can also be correlated using iterated ultrapower constructions similar to those of Kunen's models, through a procedure known as the Comparison Process.
However, in the region of Woodin cardinals, the relevant iterations are no longer linear constructions.
Instead, they form so-called iteration trees, which require guiding objects known as iteration strategies.
Each mouse must be equipped with such a strategy.

\subsection*{Core Model Induction}
A central project of inner model theory is the development of Core Model Induction (CMI), a methodology that allows us to bound from below the consistency strength of a variety of different axiomatic extensions of $\textsf{ZF}$.
These lower bounds are established by proving the existence of mice working under the given axiomatic extension. The strategies of these mice are coded as sets of reals, and from these codes we can construct determinacy models of the form $L_{\alpha}(\R,\Gamma)$ with $\Gamma \subseteq \wp(\R)$.
To advance in the inductive procedure of CMI, one needs to produce a new strategy for a mouse coded by some $A \subseteq \R$ such that $A \notin L_{\alpha}(\R,\Gamma)$. 
If the process used to construct these external strategies universally fails for the current model $L_{\alpha}(\R,\Gamma)$, it follows that the model satisfies a corresponding closure property, which in turn can be used to show that the model satisfies strong determinacy axioms.
Thus, the inductive production of more and more mice in CMI goes hand in hand with the construction of larger and larger determinacy models satisfying stronger and stronger axioms.
Contemporary CMI deals with mice and determinacy models whose consistency strength lies below a Woodin cardinal that is a limit of Woodin cardinals.
There are several technical obstructions that hinder the development of CMI beyond this threshold, and the analysis of the relevant mice grows exceedingly complex at higher levels of consistency strength.
Higher in the large cardinal hierarchy, roughly at the level of a supercompact cardinal, our current notion of a mouse is provably inadequate.\footnote{Traditional short-extender mice provably cannot contain supercompact cardinals. Although mice with long extenders have been developed at certain levels of partial supercompactness, their theory does not yet supply the analysis needed for the applications considered here.
Moreover, a recent result of \textcite{Poveda2026UltimateL} implies that mice with supercompact cardinals would have to look radically different from current mice.}
These limitations motivate an approach that retains the guiding principles of CMI while avoiding its dependence on fine-structural mice.

\subsection*{\texorpdfstring{$L(\R,\uB)$}{L(R,uB)} and Sealing}
The sets of reals that code the iteration strategies produced by CMI usually enjoy a certain generic absoluteness property known as universal Baireness ($\uB$).\footnote{More precisely, the codes satisfy a generic absoluteness property closely related to universal Baireness, known as homogeneous Suslinness, or rather a strong version of homogeneous Suslinness.
Granted the existence of Woodin cardinals, the strong version of homogeneous Suslinness coincides with a bounded version of universal Baireness (see \cite{Steel2007}).
In our context, meaning in the presence of a proper class of Woodin cardinals and after collapsing the powerset of a supercompact cardinal, the relevant generic absoluteness notions coincide with full universal Baireness (see Section~\ref{uBp}).}
If the story of CMI is to continue to the higher levels of the large cardinal hierarchy, we expect that, in an appropriate forcing extension, the mice whose strategies are coded by universally Baire sets capture the consistency strength of the large cardinals in the universe.
The model $L(\R,\uB)$ of this forcing extension should therefore inherit this consistency strength, even from higher large cardinal assumptions.
Given this, one might naturally attempt to apply the methods of CMI to recover this consistency strength in the form of strong determinacy axioms.
A priori, it is unclear which forcing extension provides the correct context for this analysis.
This is resolved by a generic absoluteness phenomenon known as Sealing: assuming a proper class of Woodin cardinals, after collapsing the powerset of a supercompact cardinal, the theory of $L(\R,\uB)$ becomes immune to further set forcing, and the Axiom of Determinacy holds in the model (see \cite{LarsonST}).
In particular, the analysis of the first-order theory of $L(\R,\uB)$ no longer depends on the forcing extension in which the model is computed.
This is known as ``fixing the theory of the universally Baire sets'' or ``sealing the universally Baire sets''.
The precise statement capturing this generic absoluteness principle is called the Sealing axiom, and it is a result of Woodin that it holds in the aforementioned collapse extension.\footnote{We give a precise definition of Sealing in Section~\ref{uBp}.}
A recent groundbreaking result of \textcite{Poveda2026UltimateL} implies that the Sealing axiom follows outright from a supercompact cardinal and a proper class of Woodin cardinals i.e. it is not necessary to collapse the powerset of the supercompact.

\subsection*{\texorpdfstring{HOD of $L(\R,\uB)$}{HOD of L(R,uB)}}
If we extrapolate our understanding of CMI to the higher levels of the large cardinal hierarchy, we should expect that a CMI analysis of the model $L(\R,\uB)$ involves mice in the region of a supercompact cardinal.
However, we currently have no method to construct mice at this level of large cardinal strength.\footnote{In fact, Povedas Sealing result implies that mice as we corrently understand them cannot contain supercompact cardinals}
The key issue is that without a concrete understanding of the relevant mice, there seems to be little hope of carrying out a HOD-analysis, which is an essential tool of modern CMI (see Section 5 of \cite{MuellerSargsyan2025gp}).
The HOD-analysis allows us to compute the $\HOD$ of a determinacy model as the direct limit of a system of so-called hod mice (see e.g.\ Section 4 of \cite{Sargsyan2015}).
In the region where CMI is currently successful, one can prove that there are enough hod mice to carry out this analysis.
In this setting, each hod mouse corresponds to a rank initial segment of the $\HOD$ of the ambient determinacy model via an elementary embedding.
Positing that this correspondence between the mice and $\HOD$ extends to $L(\R,\uB)$, we are led to the following question originally asked by Woodin: 

\begin{question}
    What large cardinals exist in initial segments of $\HOD$ of ${L(\R,\uB)}$?
\end{question}

\subsection*{The main theorem}
While a full answer to Woodin's question is still out of reach, the guiding philosophy of CMI allows us to translate it into a more approachable question.
This guiding philosophy posits that the large cardinal structure of $\HOD$ corresponds directly to the strength of the determinacy axioms satisfied by the ambient model.
Assuming this correspondence extends to $L(\R,\uB)$, Woodin's question about $\HOD$ translates into a dual question on the determinacy side:
\begin{question}
    What strong determinacy axioms hold in models of the form $L(\R,\Gamma)$, where $\Gamma \subseteq \uB$ is closed under ordinal definability in $L(\R,\uB)$?\footnote{By $\Gamma$ being closed under ordinal definability in $L(\R,\uB)$, we mean that each $A \in \uB$ that is definable in $L(\R,\uB)$ from some $B \in \Gamma$ and an ordinal is already in $\Gamma$.
    This property guarantees that the relevant initial segments of $\HOD^{L(\R,\Gamma)}$, i.e.~those coded by sets of reals, are initial segments of $\HOD^{L(\R,\uB)}$.}
\end{question}
Our main theorem makes progress on this question and essentially resolves Conjecture 1.1.7 of \cite{SargsyanTrang2024lsa} affirmatively.\footnote{In \cite{SargsyanTrang2024lsa}, they conjecture the same conclusion from just one supercompact instead of two.
We see this as mainly a technical difference.}

\begin{theorem}\label{main-thm}
    Suppose there is a supercompact cardinals and there is a proper class of regular limits of Woodin cardinals.
    Then, for every universally Baire $A \subseteq \R$, there is $\Gamma \subseteq \uB$ with $A \in \Gamma$, $\Gamma = \wp(\R) \cap L(\R,\Gamma)$, and such that
    \begin{enumerate}[(i)]
        \item the Largest Suslin Axiom holds in $L(\R,\Gamma)$, and
        \item $\Gamma$ is closed under ordinal definability in $L(\R,\uB)$.
    \end{enumerate}
\end{theorem}

The Largest Suslin Axiom (LSA) is a determinacy axiom situated very high in the consistency strength hierarchy of determinacy axioms, above $\AD_{\R} + \text{``}\Theta \text{ is regular''}$, and even above $\AD_{\R} + \text{``}\Theta \text{ is Mahlo''}$ and similar further strengthenings.\footnote{The ordinal $\Theta$ and the axiom $\AD_{\R}$ are defined in Section~\ref{choice-mod}. A definition of LSA is given in Section~\ref{lsa}.}
Still, LSA has been shown to be weaker than a Woodin cardinal that is a limit of Woodin cardinals using CMI in \cite{SargsyanTrang2024lsa}.
In fact, the argument of \cite{SargsyanTrang2024lsa} can be easily modified to produce a $\Gamma$ as in Theorem~\ref{main-thm} that satisfies only Clause (i), starting from a Woodin cardinal that is a limit of Woodin cardinals.
However, let us point out that the content of Theorem~\ref{main-thm} is not simply a consistency result.
Instead, the theorem is about what is ultimately true in every extension of $V$ by a forcing that collapses the powerset of the first supercompact to $\omega$ (given the additional large cardinal assumptions).
We believe that CMI is currently incapable of proving Theorem~\ref{main-thm}, or similar results concerning $\OD$-closed subfamilies of $\uB$.
The key issue is the lack of a fine-structural HOD-analysis for $L(\R,\uB)$.
Without such an analysis, it is unclear how hod mice are supposed to capture the global structure of ordinal definability.

\subsection*{A pseudo-HOD-analysis}
The key methodological innovation in our approach is the development of a ``pseudo-HOD-analysis'' that completely bypasses the need for fine-structural mice.
Instead of mice, we analyze ordinal definability in $L(\R,\uB)$ using relativized versions of $\HOD$, i.e.~models of the form $\HOD_X$.
Whereas the elementary embeddings between mice in a standard HOD-analysis arise from fine-structural iteration trees, our embeddings come from ultrapowers with reals as generators (see Section~\ref{seals}).
Furthermore, the fine-structural comparison process, which ensures that the relevant elementary embeddings form a directed system, finds an analogue in Lemma~\ref{comparison}.
Just as in the standard HOD-analysis, we obtain a directed system that converges to an initial segment of $\HOD$ (see Corollary~\ref{ZFC-core}).
We believe that this methodology will find many applications in future work.

\subsection*{Two theorems on the uB-powerset}
The uB-powerset is a subfamily of $\wp(\uB)$ introduced in \cite{MuellerSargsyan2025}.\footnote{For the precise definition of $\uBp$ we refer the reader to Section~\ref{uBp}.}
It is the central object that underpins our entire approach and can be understood as a hod-mouse-free version of a lower part model over $\uB$.\footnote{Constructing lower part models is an important tool in CMI, and such models play a prominent role in CMI in the region of LSA (see \cite{SargsyanTrang2024lsa}).}
In \cite{MuellerSargsyan2025}, the second and third authors show that $\uBp$ is a robust object that sensibly extends $\uB$.
They prove from large cardinals that a weak version of Sealing holds for $L(\uBp)$ in an extension by a sufficiently large collapse forcing.
We build on this analysis of $\uBp$ with two theorems that are both crucial for the proof of Theorem~\ref{main-thm}.
The first auxiliary theorem generalizes the second and third authors' theorem on weak Sealing for $L(\uBp)$.

\begin{theorem}\label{chang-thm}
    Suppose $\kappa$ is supercompact and there is a proper class of regular limits of Woodin cardinals.
    Then, letting $\mathbb{P} = \Col{\omega}{2^{\kappa}}$,
        \[
        V^{\mathbb{P}} \models \text{``weak Sealing holds for $L(\uBp^{\omega})$''}~.
        \]
\end{theorem}

\begin{remark}
    Suppose that $g$ is generic over $V$ and $h$ is generic over $V[g]$.
    Setting $A = \uBp^{V[g]}$ and $B = \uBp^{V[g*h]}$, let
        \[
        A' = \{s \in V[g] \mid s : \omega \to A\} ~ \text{ and } ~ B' = \{s \in V[g*h] \mid s : \omega \to B\} ~.
        \]
    If $V \models \text{``weak Sealing holds for $L(\uBp^{\omega})$''}$, the models $L(A')$ and $L(B')$ are elementarily equivalent models of $\AD^+$.
    A precise definition of "weak Sealing for $L(\uBp^{\omega})$" is given in Section~\ref{chang}.
\end{remark}

The proof of Theorem~\ref{chang-thm} follows a similar approach to the proof of the weak Sealing theorem for $L(\uBp)$ in \cite{MuellerSargsyan2025}.
Just as that proof, our proof relies on the construction of an $\omega_1$-length iteration of ultrapowers.
A crucial difference, however, is that rather than working with a single such ultrapower construction, we instead consider the forcing notion consisting of all suitable iterated ultrapowers of countable length.
This technique has been used by the first author in \cite{Koschat2026changub} to show that, under large cardinal assumptions, constructing the Chang model over $\uB$ does not add sets of reals, i.e.~${L(\uB,\Ord^{\omega}) \cap \wp(\R) = \uB}$.\footnote{A more intricate argument in \cite{Koschat2026changub} gives an analogue for the Chang$^+$-model over $\uB$, i.e.~the model $L(\uB,\Ord^{\omega})[ \langle \mu_{\alpha} \mid \alpha \in \Ord \rangle]$ where $\mu_{\alpha}$ is the club filter on $\wp_{\omega_1}(\alpha^{\omega})$.}

The second auxiliary theorem concerns the ordinal height of $\uBp$, i.e.
    \[
    \eta^{\uBp} = \sup \{\lh(R) \mid R \in \uBp \text{ is a prewellordering of } \uB\} ~.
    \]
    
\begin{theorem}\label{cof-thm}
    Suppose $\kappa$ is a supercompact cardinal and there is a proper class of regular limits of Woodin cardinals.
    In every forcing extension where $2^{\kappa}$ has been collapsed to $\omega$, we have
        \[
        \cof(\eta^{\uBp}) = \omega~.
        \]
\end{theorem}

To prove Theorem~\ref{cof-thm} we work with the model
    \[
    \mathcal{M}_{\uBp} = \bigcup \{ x \mid x \text{ is a transitive set coded by some } y \in \uBp\}~.
    \]
Note that $\mathcal{M}_{\uBp} \cap \Ord = \eta^{\uBp}$.
Working in a suitable forcing extension, we show that $\mathcal{M}_{\uBp}$ is the symmetric extension of a $\ZFC^-$-model $\mathcal{H}_{\uBp} \subseteq \mathcal{M}_{\uBp}$ via a Vop\v{e}nka-style forcing $\mathbb{P}$.
We then argue that a suitable Sealing map for $L(\uBp)$, i.e.~a certain elementary embedding that witnesses an instance of weak Sealing for $L(\uBp)$, is cofinal in the appropriate sense.
To do this, we argue that the relevant Sealing map, $j : L(\uBp) \to L(\uBp^{V[g]})$, can be replaced by a lifted ultrapower embedding, without changing how members of $\wp(\wp(\R))$ are moved.
The ultrapower embedding, $\pi : \mathcal{H}_{\uBp} \to H$, is derived from $j \rest \mathcal{H}_{\uBp} : \mathcal{H}_{\uBp} \to \mathcal{H}_{\uBp^{V[g]}}$ with generators in $\Theta^{\uB^{V[g]}}$, i.e.~$H = \Ult(\mathcal{H}_{\uBp},E)$, where $E$ is the extender of length $\Theta^{\uB^{V[g]}}$ derived from $j \rest \mathcal{H}_{\uBp}$.
Letting $\sigma$ be the associated factor embedding, we have the following commutative diagram:
    % https://q.uiver.app/#q=WzAsMyxbMCwxLCJcXG1hdGhjYWx7SH1fe1xcdUJwfSJdLFsyLDEsIkgiXSxbMiwwLCJcXG1hdGhjYWx7SH1fe1xcdUJwXntWW2ddfX0iXSxbMCwxLCJcXHBpIiwyXSxbMCwyLCJqIFxccmVzdCBcXG1hdGhjYWx7SH1fe1xcdUJwfSJdLFsxLDIsIlxcc2lnbWEiLDJdXQ==
    \[
    \adjustbox{scale=1.5,center}{\begin{tikzcd}
	&& {\mathcal{H}_{\uBp^{V[g]}}} \\
	{\mathcal{H}_{\uBp}} && H
	\arrow["{j \rest \mathcal{H}_{\uBp}}", from=2-1, to=1-3]
	\arrow["\pi"', from=2-1, to=2-3]
	\arrow["\sigma"', from=2-3, to=1-3]
    \end{tikzcd}
    }
    \]
By construction, we have that the critical point of $\sigma$ is above $\pi(\Theta^{\uB}) = \Theta^{\uB^{V[g]}}$.
We conclude the proof by showing that $\sigma$ lifts to $\sigma^+ : Q \to \mathcal{M}_{\uBp^{V[g]}}$, where $Q$ is a symmetric extension of $H$ via $\pi(\mathbb{P})$, and that $\sigma^+$ is simply the identity on $\mathcal{M}_{\uBp^{V[g]}}$.
The existence of this lift relies crucially on our pseudo-HOD-analysis, which yields that the $\mathcal{H}_{\uBp}$-cardinality of the Vop\v{e}nka-type forcing $\mathbb{P}$ is exactly $\Theta^{\uB}$. 
The equality $Q = \mathcal{M}_{\uBp^{V[g]}}$ then follows from the broader analysis that underlies our pseudo-HOD-analysis. 

\subsection*{On the proof of Theorem~\ref{main-thm}}
Our argument relies on a construction similar to that in the proof of Theorem~\ref{cof-thm}. 
We use this construction to show that homogeneity systems in $L(\R^{V[g]},\Gamma)$ can be reflected down to homogeneity systems below the largest member of its Solovay sequence, where
    \[
    \Gamma = \{B \in \uB^{V[g]} \mid B \text{ is ordinal definable in $C_g$ from $A,s,w$ and a real}\}~.
    \]
In this definition, $A \in \uB^{V[g]}$ is a fixed uB set, $s$ is a fixed $\omega$-sequence that is $\in$-cofinal in $\mathcal{H}_{\uBp^{V[g]}}$, $w$ is a certain well-ordering of $\mathcal{H}_{\uBp^{V[g]}}$, and $C_g = L((\uBp^{\omega})^{V[g]},w)$.\footnote{Theorem~\ref{chang-thm} still applies to this larger model.}
From this reflection argument, we conclude that $L(\R^{V[g]},\Gamma) \models \textsf{LSA}$.
Clause (ii) of Theorem~\ref{main-thm} follows immediately from the definition of $\Gamma$.

\subsection*{Towards full Nairian models}

In light of the reflection argument in the proof of Theorem~\ref{main-thm}, we are optimistic that our methods can be developed further to prove the following conjecture:

\begin{conjecture}\label{LSA-plus-conjecture}
    Suppose there is a proper class of supercompact cardinals.
    Then, for each $A \in \uB$, there is $\Gamma \subseteq \uB$ with $A \in \Gamma$, $\Gamma = \wp(\R) \cap L(\R,\Gamma)$, and such that
    \begin{enumerate}[(i)]
        \item $L(\R,\Gamma)$ has a largest member $\zeta$ of its Solovay sequence\footnote{For a definition of the Solovay sequence see e.g.~\cite{LarsonAD}}, and whenever a set of reals $A$ is definable in $L(\R,\Gamma)$ from some $s \in \Ord^{\omega}$, the set $A$ is also definable in $L(\R,\Gamma)$ from some $s' \in \zeta^{\omega}$, and
        \item $\Gamma$ is closed under ordinal definability in $L(\R,\uB)$.
    \end{enumerate}
\end{conjecture}
Clause (i) of Conjecture~\ref{LSA-plus-conjecture} is a natural strengthening of $\textsf{LSA}$.
In fact, $\textsf{LSA}$ is equivalent to the statement of Clause (i) if one replaces the condition that $A$ is definable in $L(\R,\Gamma)$ from some $s \in \Ord^{\omega}$ with the more stringent assumption that $A$ and its complement are Suslin in $L(\R,\Gamma)$. 
Our interest in Conjecture~\ref{LSA-plus-conjecture} stems from a much more ambitious goal concerning Nairian models, which have recently attracted considerable attention.
In \cite{bls2025nairian}, the authors construct a Nairian model using hod mice whose existence is consistent relative to a Woodin cardinal that is a limit of Woodin cardinals.
They also show that the intricate structure of their Nairian models yields forcing extensions with interesting combinatorics.
Subsequent papers build on this analysis and obtain further striking results, including a model of $\ZFC$ in which square fails at every uncountable cardinal \cite{BLS2026fse} and a model in which every uncountable cardinal is singular \cite{GoldbergSargsyan2026measures}.
The authors of \cite{bls2025nairian} conjecture that in $L(\R,\uB)$ the Nairian cardinals are cofinal below $\Theta$, i.e. for cofinallay many members of the Solovay sequence, the corresponding rank initial segment of $\HOD$ serves as the ``backbone'' of a Nairian model.\footnote{Currently, we do not know whether there are any Nairian cardinals, or any pointclasses $\Gamma$ as in Conjecture~\ref{LSA-plus-conjecture}, in $L(\R,\uB)$.}
We can rephrase this conjecture as follows:

\begin{conjecture}\label{nairian-conjecture}
    Suppose there is a proper class of supercompact cardinals.
    Then, for each $A \in \uB$, there is $\Gamma \subseteq \uB$ with $A \in \Gamma$, $\Gamma = \wp(\R) \cap L(\R,\Gamma)$, and such that
    \begin{enumerate}[(i)]
        \item working in $L(\R,\Gamma)$, we have $\HOD_{\Theta^{\omega}} \cap V_{\Theta} \models \ZF$, and
        \item $\Gamma$ is closed under ordinal definability in $L(\R,\uB)$.
    \end{enumerate}
\end{conjecture}

\begin{remark}
    In the above, the model $\HOD_{\Theta^{\omega}} \cap V_{\Theta}$ is a Nairian model.
\end{remark}

A positive resolution to Conjecture \ref{LSA-plus-conjecture} would offer encouraging evidence for Conjecture \ref{nairian-conjecture}.
This is because proving that the model $\HOD_{\Theta^{\omega}} \cap V_{\Theta}$ satisfies the powerset axiom boils down to a reflection phenomenon generalizing Clause (i) of Conjecture~\ref{LSA-plus-conjecture}.
One has to show that for each $\alpha < \Theta^{\Gamma}$ there is some $\zeta_{\alpha} < \Theta^{\Gamma}$ such that every $A \subseteq \alpha^{\omega}$ that is definable in $L(\R,\Gamma)$ from some $s \in (\Theta^{\Gamma})^{\omega}$ is also definable in $L(\R,\Gamma)$ from some $s' \in (\zeta_{\alpha})^{\omega}$. 

\subsection*{Organization of the paper}
In Sections~\ref{choice-mod}-\ref{gen-iter}, we review relevant basic facts about the respective topics.
In Section~\ref{uBp}, we recap what is known about the uB-powerset.
The section also contains some basic facts about $\uB$, $L(\uB)$ and $\Sealing$.\footnote{Note that $L(\R,\uB) = L(\uB)$. We will only write $L(\uB)$ from now on.}
Section~\ref{chang} concerns Theorem \ref{chang-thm}, the weak Sealing theorem for $L(\uBp^{\omega})$.
The proof of this theorem mirrors the proof of weak Sealing for $L(\uBp)$ from \cite{MuellerSargsyan2025}, which is outlined in Section~\ref{uBp}.
In Section~\ref{seals}, we study abstractly the aforementioned ultrapower constructions with reals as generators.
In Sections~\ref{pres-seq}-\ref{qua-fac} we develop our pseudo-HOD-analysis.
Section~\ref{cof-omega} contains the proof of Theorem~\ref{cof-thm}, and in Section \ref{lsa} we finally prove Theorem~\ref{main-thm}.

%% file: 21_ACXandTreg.tex
\subsection{\texorpdfstring{$\AD^+$}{AD+} and weak choice principles}\label{choice-mod}

Throughout this section we assume $\ZF$.
We write $\AD$ for the axiom of determinacy, i.e. the statement that for every Gale-Stewart game on $\omega$ of length $\omega$ one of the two players has a winning strategy.
We write $\DC$ for the axiom of dependent choice, i.e. the statement that for each relation $R$ without a maximal element there is an infinite $R$-increasing chain.
$\DC_{\R}$ asserts the same but only for relations $R \subseteq \R \times \R$. 
The axiom $\AD^+$ is an extension of $\AD + \DC_{\R}$ isolated by Woodin that holds in all known models of $\AD$.
We omit the precise statement of $\AD^+$ and instead refer the interested reader to \cite{WoodinPmax} and \cite{LarsonAD}.
Many basic facts about $\AD^+$ are used throughout this text.
We briefly review some of these facts below.

\begin{fact}\label{basicAD+facts}
    Suppose $M$ is a transitive class such that $M \models \ZF$ and $\R \subseteq M$.
    \begin{enumerate}[1.]
        \item $\AD^+ \Longrightarrow M \models \AD^+$, and
        \item if $\wp(\R) \subseteq M$, then $\AD^+ \iff M \models \AD^+$.
    \end{enumerate}
\end{fact}

Most models of determinacy that we consider in this paper are in fact also models of $\AD_{\R}$, a strengthening of $\AD$ which states that for each Gale-Stewart game on $\R$ of length $\omega$ one of the two players has a winning strategy.
Fact \ref{basicAD+facts}.1 is no longer true if we replace $\AD^+$ with $\AD_{\R}$. However, since the payoff sets and the winning strategies in games on $\R$ can be coded as sets of reals, it is clear that the analogue of Fact \ref{basicAD+facts}.2 still holds for $\AD_{\R}$.

Under the axiom of determinacy uncountable sets of reals cannot be well-ordered - and hence the axiom of choice fails - but $\AD_{\R}$ is closely related to a weak choice principle called $\Unif$.

\begin{definition}
    Suppose $X,Y$ are two classes. We say that \emph{$(X,Y)$-uniformization} holds iff for every set $R \subseteq X \times Y$ there is a uniformizing function, i.e. there is a function $F \subseteq R$ with $\dom F = \dom R$.
    $\Unif$ is $(\R,\R)$-uniformization.
\end{definition}

\begin{fact}\label{ADR-Unif-fact}
    \leavevmode
    \begin{enumerate}[1.]
        \item $\AD_{\R} \Rightarrow \Unif + \DC_{\R}$
        \item $\AD^+ + \Unif \Rightarrow \AD_{\R}$
        \item $\AD_{\R} + \DC \Rightarrow \AD^+$
    \end{enumerate}
\end{fact}

The proof of Fact \ref{ADR-Unif-fact}.1 is straightforward.
Proofs of Fact \ref{ADR-Unif-fact}.2 and \ref{ADR-Unif-fact}.3 can be found in \cite{LarsonAD}.

All models of determinacy that appear throughout this text satisfy the following weak version of the axiom of choice.

\begin{definition}[\textcite{Blass1979}]\label{choice-modX}
    \emph{Small violations of choice holds with $\wp(\R)$}, $\SVC(\wp(\R))$, states that for every set $X$ there is an ordinal $\alpha$ and a surjection from $\wp(\R) \times \alpha$ onto $X$.
\end{definition}

It is not hard to see that $\SVC(\wp(\R))$ has the following equivalent reformulations (see Theorem 4.6 in \cite{Blass1979}).

\begin{proposition}[Blass]
    The following are equivalent:
        \begin{enumerate}[(A)]
            \item $\SVC(\wp(\R))$;
            \item The axiom of choice holds in every forcing extension that adds a well-ordering of $\wp(\R)$;
            \item The axiom of choice holds in the forcing extension $V^{\Col{\omega}{\wp(\R)}}$.
        \end{enumerate}
\end{proposition}

The primary reason why determinacy models that satisfy $\SVC(\wp(\R))$ are preferable is Fact \ref{lifting-choice}, which states that, assuming $\SVC(\wp(\R))$ together with the appropriate assumptions on the Wadge order, the local choice principles $\DC_{\R}$ and $\Unif$ each imply their corresponding global counterpart, $\DC$ and $(\R,V)$-uniformization.

\begin{definition}
    \leavevmode
    \begin{enumerate}[1.]
        \item For $A,B \subseteq \R$, we say \emph{$A$ Wadge-reduces to $B$}, and we write $A \leq B$, if there is a continuous function $f$ such that $A = f^{-1} [B]$.
        \item We call $(\wp(\R),\leq)$ the \emph{Wadge-order}.
        \item We write $\Theta$ for the least ordinal that is not a surjective image of $\R$.
    \end{enumerate}
\end{definition}

\begin{fact}[Martin, Solovay, Wadge]\label{Wadge-order-fact}
    Assuming $\AD + \DC_{\R}$, the Wadge-order is a well-founded preorder of height $\Theta$, and if two sets $A,B \subseteq \R$ are incomparable in the Wadge-order, then
        \[
        A \leq \R {\setminus} B \leq A ~,
        \]
    i.e.\ $A$ and $\R {\setminus} B$ are equivalent according to the equivalence relation associated to the Wadge-order.
\end{fact}

For a proof of the above see sections 2.1 and 2.5 of \cite{LarsonAD}.

The following is the aforementioned fact about global choice principles.
The first part follows by an argument of \textcite{Solovay1978} (see also Theorem 6.31 in \cite{LarsonAD}).
The second follows by a standard argument using that, under $\AD$, for each $X \subseteq \wp(\R)$ that is bounded in the Wadge order, there is a surjection $f : \R \to X$.

\begin{fact}\label{lifting-choice}
    Assume $\AD + \DC_{\R} + \SVC(\wp(\R))$. Then, the following implications hold:
    \begin{enumerate}[1.]
        \item $\cof(\Theta) > \omega$ implies $\DC$.
        \item $\Unif + \cof(\Theta) = \Theta$ implies $(\R,V)$-uniformization. 
    \end{enumerate}
\end{fact}

\begin{remark}
    Using Fact \ref{Wadge-order-fact}, it is easy to see that the converse implications of the above are true under $\AD + \DC_{\R}$. 
\end{remark}

Most of the determinacy models in which we are interested satisfy the following strengthening of $\AD_{\R}$.

\begin{definition}
    $\Treg$ is the conjunction of $\AD_{\R}$ and ``$\Theta$ is regular''.
\end{definition}

\begin{remark}
    Recall that $\AD_{\R}$ implies $\Unif$ and $\DC_{\R}$.
    Hence, Fact \ref{lifting-choice} applies in particular to models of $\Treg + \SVC(\wp(\R))$.
\end{remark}

The following is well-known.
It follows from previous observations of this section.

\begin{corollary}
    $\Treg$ implies $\AD^+$.
\end{corollary}

\begin{proof}
    Since $\AD_{\R}$ is absolute to $L(\wp(\R))$, we have $L(\wp(\R)) \models \Treg$.
    Hence, applying Fact \ref{ADR-Unif-fact}.1 and \ref{lifting-choice}.1, we get $L(\wp(\R)) \models \DC$.
    It follows by Fact \ref{ADR-Unif-fact}.3 that $\AD^+$ holds in $L(\wp(\R))$.
    By Fact \ref{basicAD+facts}.2, we are done.
\end{proof}

%% file: 22_homsys.tex
\subsection{Towers and homogeneity systems}\label{homsys}

In this subsection, we review the basic facts about towers and homogeneity 
systems, assuming $\ZF + \DC$ throughout. The relevant results appear with 
proofs in~\cite{Steel2007, Steel2009, Cabal1}, and we mostly follow the 
notation established in these references. Definition~\ref{M-hom} introduces 
a slight variation on standard terminology and notation, which will be used 
throughout the subsequent sections.

A \emph{measure} is a countably complete ultrafilter.
We say that a measure $\mu$ is \emph{$X$-complete} if, for every $x \in X$ and every $f : x \to \mu$, the intersection $\bigcap \range f$ is in $\mu$.\footnote{In particular, for $\kappa$ a cardinal, $\mu$ is $\kappa$-complete if it is $\kappa$-complete in the usual sense.}
We let $\dim(\mu)$ be the unique $n < \omega$ such that $\mu$ concentrates on sequences of length $n$.
For two measures $\mu, \nu$, we say that \emph{$\nu$ projects to $\mu$} and we write $\mu \leq \nu$ iff $\dim(\mu) \leq \dim(\nu)$ and
    \[
    A \in \mu \iff \{x \mid \pi(x) \in A\} \in \nu
    \]
where $\pi$ is the projection of $\dim(\nu)$-sequences to the first $\dim(\mu)$ coordinates.
A \emph{tower of measures} is a sequence of measures $\vec{\mu} = \langle \mu_n \mid n \in \omega \rangle$ such that $\dim(\mu_n) = n$ and
        \[
        m \leq n \Longrightarrow \mu_m \leq \mu_n ~.
        \]
A \emph{homogeneity system} is a sequence of measures $\bar{\mu} = \langle \mu_{s} \mid s \in \omega^{< \omega} \rangle$ such that $\dim(\mu_s) = |s|$ and
        \[
        s \subseteq t \Longrightarrow \mu_s \leq \mu_t ~.
        \]
We say that a tower of measures $\vec{\mu}$ is \emph{countably complete} iff each sequence $\langle A_n \mid n <\omega \rangle$, such that $\mu_n(A_n) = 1$ for all $n < \omega$, has a thread, i.e. some $f$ with $\dom (f) = \omega$ and $f \rest \dim(\mu_n) \in A_n$.
We often say that a tower $\vec{\mu}$ is well-founded instead of countably complete, and ill-founded instead of not countably complete.
This is justified by Lemma \ref{cc-wf} below.

\begin{definition}\label{M-hom}
Suppose $M$ is a transitive model.
\begin{enumerate}
    \item We call $\mu$ an $M$-measure iff $M \models$ ``$\mu \cap M$ is a measure''.
    \item For a sequence $\vec{\mu} = \langle \mu_n \mid n < \omega \rangle$ of $M$-measures, we say that $\vec{\mu}$ is an $M$-tower iff $\dim(\mu_n) = n$ and
        \[
        m \leq n \Longrightarrow \mu_m \leq \mu_n ~.
        \]
    \item For a sequence $\bar{\mu} = \langle \mu_s \mid s \in \omega^{< \omega} \rangle$ of $M$-measures, we say that $\bar{\mu}$ is an $M$-homogeneity system iff $\dim(\mu_s) = |s|$ and
        \[
        s \subseteq t \Longrightarrow \mu_s \leq \mu_t ~.
        \]
    \item If $\bar{\mu}$ is an $M$-homogeneity system, we write $S_{\bar{\mu},M}$ for the set of reals $x$ such that the direct limit of $\langle \Ult(M,\mu_{x \rest n}) \mid n < \omega \rangle$ is well-founded.\footnote{We do not require $x \in M$, and hence $S_{\bar{\mu},M}$ is typically not contained in $M$.}
\end{enumerate}
\end{definition}

\begin{remark}
    Towers and homogeneity systems are $V$-towers and $V$-homogeneity systems, respectively.
\end{remark}

We denote from now on by $\Ult(M,\vec{\mu})$ the direct limit of $\langle \Ult(M,\mu_n) \mid n < \omega \rangle$.

\begin{lemma}\label{cc-wf}
Suppose $\vec{\mu}$ is a tower.
Then, $\vec{\mu}$ is countably complete if and only if $\Ult(V,\vec{\mu})$ is well-founded.
\end{lemma}

If $\bar{\mu}$ is a homogeneity system, we write $S_{\bar{\mu}}$ for the set of reals $x$ such that $\vec{\mu}_x = \langle \mu_{x \rest n} \mid n < \omega \rangle$ is countably complete.

\begin{corollary}
    For any homogeneity system $\bar{\mu}$, we have
        \[
        S_{\bar{\mu},V} = S_{\bar{\mu}} ~.
        \]
\end{corollary}

The following is a simple but useful fact. Its most important applications are to cases where $i$ is an inclusion or an elementary embedding.
\begin{lemma}\label{wf-goes-down}
    Suppose $M,N \models \ZF^-$ are two transitive models and $\vec{\mu},\vec{\nu}$ are an $M$-tower and an $N$-tower, respectively.
    Suppose further that $i : M \to N$ is an $\in$-embedding such that $i[\vec{\mu}] = \vec{\nu}$.
    If $\Ult(N,\vec{\nu})$ is well-founded, then so is $\Ult(M,\vec{\mu})$.
\end{lemma}

By the Lévy--Solovay theorem, every ultrafilter extends to an ultrafilter in a forcing extension by any forcing of size less than its completeness, i.e. for a forcing notion $\mathbb{P}$, the ultrafilter must be $\{\mathbb{P}\}$-complete.
Moreover, an ${\{X \times \mathbb{P}\}}$-complete ultrafilter in the ground model induces an $\{X\}$-complete ultrafilter in the forcing extension.
In particular, a $\{\omega \times \mathbb{P}\}$-complete measure lifts to a measure in the extension.
The following lemma says that lifting towers in this way does not change their well-foundedness.
In our notation, we usually do not distinguish between the measure in the ground model and its counterpart in the extension, or any intermediate model.

\begin{lemma}\label{wf-small-extension}
    Suppose $M,N \models \ZF^-$ are transitive models, $\mathbb{P} \in M$ is a forcing, $g$ is a $\mathbb{P}$-generic over $M$ such that $M \subseteq N \subseteq M[g]$, and suppose $\vec{\mu}$ is an $M$-tower such that, for all $n < \omega$,
        \[
        M \models \text{``$\mu_n \cap M$ is $\{\omega \times \mathbb{P}\}$-complete''} ~.
        \]
    Then,
        \[
        \Ord^{\Ult(M,\vec{\mu})} \cong \Ord^{\Ult(N,\vec{\mu})} ~.
        \]
\end{lemma}

\begin{remark}
    In the above, by $\Ord^{\Ult(M,\vec{\mu})}$ we just mean the direct limit of $\langle O_n/ \mu_n \mid n < \omega \rangle$ where 
        \[
        O_n = \{f \in M \mid \text{$f$ is a function with $\dom(f) \subseteq M^n$ and $\range(f) \subseteq \Ord$}\} ~.
        \]
\end{remark}

\begin{remark}
    Suppose $M,N$ are as above and satisfy $\DC$.
    For any $M$-homogeneity system $\bar{\mu}$ consisting of $M$-measures that are $\{\omega \times \mathbb{P}\}$-complete in $M$, we have 
        \[
        S_{\bar{\mu},M} = S_{\bar{\mu},N} ~.
        \]
\end{remark}

The next lemma says that, assuming a sufficiently strong fragment of the Axiom of Choice, one can produce for a given homogeneity system an underlying tree whose projection coincides with the projection of the homogeneity system.
We say that the homogeneity system witnesses that the tree is \emph{homogeneous}.
More precisely, for any set $X$ and a tree $T$ on $\omega \times X$, we say that $T$ is homogeneous if there is a homogeneity system $\bar{\mu}$ such that, for each $s \in \omega^{< \omega}$, the measure $\mu_s$ concentrates on 
    \[
    T_s = \{t \mid (s,t) \in T\} ~,
    \]
and whenever
    \[
    x \in p[T] = \{y \in \omega^{\omega} \mid \exists z \in X^{\omega} : (y,z)  \text{ is a branch of } T\}
    \]
the tower $\vec{\mu}_x$ is countably complete.

\begin{lemma}
    Suppose $M,N \models \ZF^- + \DC$ are transitive models such that there are a forcing $\mathbb{P} \in M$ and a $\mathbb{P}$-generic $g$ over $M$ such that $M \subseteq N \subseteq M[g]$.
    Suppose $T \in M$ is a tree that is homogeneous in $M$ as witnessed by $\bar{\mu} \in M$, and such that, in $M$, each measure of $\bar{\mu}$ is $\{\omega \times \mathbb{P}\}$-complete.
    Then,
        \[
        N \models p[T] = S_{\bar{\mu}} ~.
        \]
\end{lemma}

\begin{lemma}\label{hom-to-hom-suslin}
    Assume $\SVC(\wp(\R))$ holds and $\bar{\mu}$ is a homogeneity system consisting of $\{\wp(\R)\}$-complete measures.\footnote{$\SVC(\wp(\R))$ is defined in Section \ref{choice-mod}.}
    Then, there is a tree $T$ such that $\bar{\mu}$ witnesses that $T$ is homogeneous.
\end{lemma}

We conclude this subsection by noting a standard fact upon which several later arguments rely.
It is an immediate consequence of the main result of~\cite{MartinSteel2008}, combined with the fact that $\text{AD}^+ + \text{Unif}$ implies that every set of reals is Suslin (see, for example, Theorem~13.18 of~\cite{LarsonAD}).

A set of reals $A$ is called \emph{homogeneously Suslin} if there is a homogeneous tree $T$ on $\omega \times \alpha$ for some $\alpha \in \Ord$ such that $A = p[T]$.
\begin{lemma}[$\AD^+ + \Unif$]
    Every set of reals is homogeneously Suslin.
\end{lemma}

%% file: 23_flipping.tex
\subsection{Flipping functions}\label{flip-fun}

Generally speaking, a flipping function is a function that sends measures to measures, preserving their dimension and the projection relation between them, such that well-founded towers are mapped to ill-founded towers and vice versa.
In this subsection, we consider two kinds of flipping functions.
The first typically decreases the completeness of measures, while the second allows us to increase their completeness. Accordingly, we refer to them as \emph{downwards flipping functions} and \emph{upwards flipping functions}.

Downwards flipping functions are introduced in \cite{Steel2007}, Lemma 2.1, where they are constructed from a Woodin cardinal.
We restate this result below as Lemma~\ref{exist-dw-flipping-fct}.
We use downwards flipping function for the same purpose as in \cite{Steel2007}: in combination with Lemma~\ref{wf-goes-down}, they allow us to “push forward” well-foundedness of towers along elementary embeddings.
This complements Lemma~\ref{wf-goes-down}, yielding a form of absoluteness for the well-foundedness of towers.
This absoluteness is formulated in Lemma~\ref{wf-up-and-down}, and its consequence for homogeneity systems is then recorded in Corollary~\ref{up-down-corollary}.

For a transitive model $M$ and a set $x \subseteq M$ we say that $x$ is \emph{$\alpha$-generic over $M$} if there is a forcing $\mathbb{P} \in M \cap V_{\alpha}$ such that $x$ is in a $\mathbb{P}$-extension of $M$ (possibly by a generic that exists in a set forcing extension of $V$).

\begin{definition}\label{dw-flipping}
    Suppose $\alpha$ is an ordinal.
    We say that $f$ is an \emph{$\alpha$-downwards flipping function} iff the following hold:
    \begin{enumerate}[(i)]
        \item The domain and the range of $f$ consist of measures that are $V_{\alpha}$-complete;
        \item For all $\mu \in \dom(f)$
            \[
            \dim(\mu) = \dim(f(\mu)) ~;
            \]
        \item For all $\mu,\nu \in \dom(f)$
            \[
            \mu \leq \nu \Rightarrow f(\mu) \leq f(\nu) ~;
            \]
        \item For each $\vec{\mu}$ that is $\alpha$-generic over $V$ and consists of measures in $\dom(f)$,
            \[
            \Ult(V,\vec{\mu}) \text{ is well-founded} \iff \Ult(V,f \circ \vec{\mu}) \text{ is ill-founded} ~.
            \]
    \end{enumerate}
\end{definition}

\begin{lemma}[Steel; $\ZFC$]\label{exist-dw-flipping-fct}
    Suppose $\delta$ is a Woodin cardinal and $X$ is a set of fewer than $\delta$-many $\delta^+$-complete measures.
    Then, for every $\alpha < \delta$ there is an $\alpha$-downwards flipping function with $\dom(f) \supseteq X$.
\end{lemma}

\begin{remark}\label{dw-flipping-rem}
    In \cite{Steel2007}, the above lemma is proved via the fact from \cite{MartinSteel1989} that the Martin-Solovay tree for a sufficiently complete homogeneity system is homogeneous.
    The resulting measures in the range of the flipping function have rank above $\delta$.
    But a careful look at the proof in \cite{MartinSteel1989} reveals that one can obtain measures in $V_{\delta}$, by deriving them directly from the embedding normal form constructed in Theorem 5.5 of \cite{MartinSteel1989} (see also Lemma 2.9 of \cite{MuellerSargsyan2025}).
    Another often useful modification is to make the downwards flipping function injective.
    To do this, start with a downwards flipping function $f$ such that $|\dom(f)| < \delta$ and $f(\mu) \in V_{\delta}$ for each $\mu \in \dom(f)$.
    Then, construct an injective $f'$ by induction on the dimension of the measures.
    During the induction, we also construct an injective function $\phi_{\mu}$, such that $f(\mu)$ concentrates on $\dom(\phi_{\mu})$ and $f'(\mu)$ concentrates on $\range(\phi_{\mu})$.
    Suppose we have defined $f'(\mu)$ and $\phi_{\mu}$ for each measure of dimension $n$.
    Partition $V_{\delta}$ into subsets
        \[
        \{X_{\mu} \mid \mu \in \dom(f), ~ \dim(\mu) = n+1\}
        \]
    each of size $\delta$.
    Define $\phi_{\mu} (s) \rest n = \phi_{\mu \rest n}(s \rest n)$.
    Then, define $\phi_{\mu}$ on sequences of length $n+1$ such that $\{x \mid s \frown \langle x \rangle \in \range(\phi_{\mu})\} \subseteq X_{\mu}$.
    Finally, define $f'(\mu) = \{\phi_{\mu}[A] \mid A \in f(\mu)\}$.
\end{remark}

\begin{lemma}\label{wf-up-and-down}
    Suppose $M,N \models \ZFC^-$ are transitive models, $j : M \to N$ is an elementary embedding and $\delta$ is a Woodin cardinal in $M$.
    Let $\alpha = \sup j''\delta$, and suppose $\vec{\mu} \subseteq M$ is an $M$-tower such that
        \begin{enumerate}
            \item $\vec{\mu}$ is $\delta$-generic over $M$,
            \item $j'' \vec\mu$ is $\alpha$-generic over $N$, and
            \item in $M$, each measure of $\vec{\mu}$ is $\delta^+$-complete.
        \end{enumerate}
    Then,
       \[
       \Ult(M,\vec\mu) \text{ is well-founded} \iff \Ult(N,j''\vec{\mu}) \text{ is well-founded} ~.
       \] 
\end{lemma}

\begin{corollary}\label{up-down-corollary}
    Suppose $M,N,j,\delta,\alpha$ are as above and $\bar{\mu}$ is an $M$-homogeneity system that is $\delta$-generic over $M$, such that $j[\bar{\mu}]$ is $\alpha$-generic over $N$, and, in $M$, each measure of $\bar{\mu}$ is $\delta^+$-complete.
    Let
        \[
        A = \{x \in \R \mid x \text{ is $\delta$-generic over $M[\bar{\mu}]$ and $\alpha$-generic over $N[j''\bar{\mu}]$}\} ~.
        \]
    Then, 
        \[
        S_{\bar{\mu},M} \cap A = S_{j''\bar{\mu},N} \cap A ~.
        \]
\end{corollary}

Next, we turn to upwards flipping functions.
Following \cite{Steel2009}, Lemma 7.7, they are constructed from partition measures.
The only addition here to the argument in \cite{Steel2009}, Lemma 7.7, is the trivial observation that the completeness of the partition measures carries over to the completeness of the image measures.
Let us first recall the relevant partition property: for an uncountable cardinal $\kappa$ we say that $\kappa \rightarrow (\kappa)^{\kappa}$ iff for each $f : [\kappa]^{\kappa} \to 2$ there is some $A \in [\kappa]^{\kappa}$ that is homogeneous for $f$, i.e.\ $f$ is constant on $[A]^{\kappa}$.
The existence of the partition measures is then given by the following lemma.
For a proof see Chapter 5 of \cite{LarsonAD}. 

\begin{lemma}
    Suppose $\kappa$ is an uncountable cardinal such that $\kappa \rightarrow (\kappa)^{\kappa}$.
    Then, for each $\alpha < \kappa$, there is a $\kappa$-complete ultrafilter $\mu_{\kappa,\alpha}$ on $[\kappa]^{\alpha}$, and this ultrafilter is uniformly definable from $(\kappa,\alpha)$. 
\end{lemma}

The existence of upwards flipping functions is provided by the next lemma, which is Lemma 7.7 from \cite{Steel2009} with the above mentioned additional observation concerning the completeness of the measures.
We briefly recall the relevant part of the proof.

For an ordinal $\gamma$ we write $\meas_{\gamma}$ for the set of measures on finite powers of $\gamma$, and we write $\TW_{\gamma}$ for the set of towers of measures in $\meas_{\gamma}$.

\begin{lemma}[Steel; $\DC$]\label{existence-of-uw-flipping}
Suppose $\kappa \rightarrow (\kappa)^{\kappa}$.
Then, for every $\gamma < \kappa$, there is a function $F_{\gamma,\kappa} : \meas_{\gamma} \to \meas_{\kappa}$ such that
    \begin{enumerate}[(i)]
        \item each measure in the range of $F_{\gamma,\kappa}$ is $\kappa$-complete,
        \item for all $\mu \in \meas_{\gamma}$
            \[
            \dim(\mu) = \dim(F_{\gamma,\kappa}(\mu)) ~,
            \]
        \item for all $\mu,\nu \in \meas_{\gamma}$
            \[
            \mu \leq \nu \Rightarrow F_{\gamma,\kappa}(\mu) \leq F_{\gamma,\kappa}(\nu) ~,
            \]
        \item for all $\vec{\mu} \in \TW_{\gamma}$
            \[
            \text{$\vec{\mu}$ is well-founded} \iff \text{$F_{\gamma,\kappa} \circ \vec{\mu}$ is ill-founded} ~.
            \]
    \end{enumerate}
\end{lemma}
    
\begin{proof}[Sketch of proof]
    Fix $\gamma$ and $\kappa$.
    For $n< \omega$, let $\alpha_n$ be the order type of 
        \[
        \leq_{\text{BK}} \rest \bigcup_{i \leq n} \gamma^i
        \]
    where $\leq_{\text{BK}}$ is the Brouwer--Kleene order, and let $\sigma_n$ be the measure on the set 
        \[
        \{f : \bigcup_{i \leq n} \gamma^i \to \kappa \mid f \text{ is strictly $(\leq_{\text{BK}},\leq)$-monotone}\}
        \]
    induced by $\mu_{\kappa,\alpha_n}$ via the isomorphism between $\leq \rest \alpha_n$ and $\leq_{\text{BK}} \rest ( \bigcup_{i \leq n} \gamma^i)$.\footnote{The $\sigma_n$ defined here coincides with the $\sigma_{W_n}$ introduced in the proof of Lemma 7.7 of \cite{Steel2009}.}
    Given a finite tower $\langle \nu_i \mid i \leq n \rangle$, define 
        \[
        A \in F_{\gamma,\kappa}(\nu_n) \iff \text{ for $\sigma_n$-a.e. $f$} : \langle [f \rest \gamma^1]_{\nu_1} , \dots , [f \rest \gamma^n]_{\nu_n} \rangle \in A ~.
        \]
    Since $\sigma_n$ is $\kappa$-complete, so is $F_{\gamma,\kappa}(\nu_n)$.
    The rest of the proof is as in \cite{Steel2009}.
\end{proof}

\begin{remark}\label{uw-flipping-rem}
    The function $F_{\gamma,\kappa}$ is uniformly definable from $(\gamma,\kappa)$.
    We call $F_{\gamma,\kappa}$ the \emph{$(\gamma,\kappa)$-upwards flipping function}.
    We call $F$ a \emph{$\lambda$-upwards flipping function} if there are $\gamma < \lambda < \kappa$ such that $F = F_{\gamma,\kappa}$.
\end{remark}

\begin{remark}\label{DC-rem}
    As is done in \cite{Steel2009}, one can replace $\DC$ by the assumptions $\AD + \DC_{\R} + \kappa < \Theta$.
    In this context, one uses Moschovakis' Coding Lemma.
    The same method works for the results of the previous subsection that rely on $\DC$, with the modification that, for a tower $\vec{\mu}$, one replaces the well-foundedness of $\Ult(V,\vec{\mu})$ by the well-foundedness of the appropriate initial segment of $\Ult(V,\vec{\mu})$.
\end{remark}

\begin{remark}
    A result of Kechris, Kleinberg, Moschovakis, and Woodin \cite{KKMW1981} shows that, under $\mathsf{AD}$, there are cofinally many $\kappa < \Theta$ such that $\kappa \to (\kappa)^{\kappa}$.\footnote{In fact, \cite{KKMW1981} proves the stronger result that, under $\AD$, there are cofinally many strong partition cardinals below $\Theta$.
    A proof of this can also be found in Chapter 5 of \cite{LarsonAD}.}
    Hence, assuming $\AD + \DC_{\R}$, $F_{\gamma,\kappa}$ exists for cofinally many $\kappa < \Theta$.
\end{remark}

We want to apply upwards flipping functions in forcing extensions of $\HOD$.
For this to make sense, let us recall two important fundamental facts.
First, Kunen's theorem on the ordinal definability of measures.
A proof of this can also be found in Chapter 13 of \cite{LarsonAD}.
The second is a basic instance of $\Sigma_1$-reflection (see \cite{SteelTrangSigma1refl}).
The proof of the below lemma is essentially the same as the proof of Lemma 12 of \cite{SteelTrangSigma1refl}.

\begin{theorem}[Kunen; $\AD + \DC_{\R}$]
    Every measure on an ordinal $<\Theta$ is ordinal definable.
\end{theorem}

\begin{lemma}[$\AD$ + $\DC_{\R}$ + ``$V = L(\wp(\R))$'' + ``$\Theta$ is regular'']\label{ODrefl}
    Suppose $x,y$ are two sets such that the transitive closure of $\{x,y\}$ is a surjective image of $\R$, and such that $y \in \OD_{\{x\}}$.
    Then, $y$ is definable from $x$ and some ordinal $<\Theta$.
\end{lemma}

\begin{proof}
    Let $\alpha$ be such that $y$ is ordinal definable from $x$ in $L_{\alpha}(\wp(\R))$.
    For a satisfiable formula $\varphi(v)$ with parameters in $L_{\alpha}(\wp(\R))$ and one free variable $v$, let $\gamma_{\varphi}$ be the least ordinal such that there is a set of reals $A$ of Wadge rank $\gamma_{\varphi}$ with $\exists z \in \OD_{\{A\}} : \varphi(z)$, and for each such $A$ let $z_A$ be the minimal witness among these $z$'s.
    Then, set
        \[
        Z_{\varphi} = \{z_A \mid w(A) = \gamma_{\varphi}\} ~.
        \]
    This gives multi-valued Skolem functions for $L_{\alpha}(\wp(\R))$. Using these Skolem functions and the fact that $\Theta$ is regular we construct an elementary submodel $M \prec L_{\alpha}(\wp(\R))$, such that the transitive closure of $\{x,y\}$ is in $M$ and $M$ is a surjective image of $\R$.
    Now, just note that the transitive collapse of $M$ is of the form $L_{\alpha'}(\Gamma)$ with $\Gamma$ some proper Wadge-initial segment of $\wp(\R)$, and $y$ is ordinal definable from $x$ in the transitive collapse of $M$.
\end{proof}

\begin{remark}\label{ODrefl-rem}
    The assumption that $\Theta$ is regular can be replaced by $\AD^+ + \Unif$. The same conclusion then follows by an application of $\Sigma_1$-reflection to Suslin-co-Suslin (Theorem 1 of \cite{SteelTrangSigma1refl}).
    It follows that the conclusion holds true in every model of $\AD^+$+``$V = L(\wp(\R))$'', since every model of this form is either a model of $\Unif$ or a model of ``$\Theta$ is regular'' (see Remark 6.30 of \cite{LarsonAD}).
\end{remark}

Suppose $\AD^+ + V=L(\wp(\R))$.
Given $x \in \OD$, we let $\oc(x)$ be the least ordinal that codes an ordinal definition of $x$.
More precisely, $\oc(x)$ is the Gödel code for the minimal $(\alpha,\varphi,\vec{\beta})$ such that $x \subseteq L_{\alpha}(\wp(\R))$ and
    \[
    y \in x \iff L_{\alpha}(\Gamma_{\alpha}) \models \varphi(\vec{\beta},y) ~,
    \]
where $\Gamma_{\alpha}$ denotes the collection of all sets of reals with Wadge rank $<\alpha$. 
In light of Kunen's theorem, for an upwards flipping function $F$ we define 
    \[
    \tilde{F} = \oc \circ F \circ \oc^{-1} ~.
    \]
By Lemma \ref{ODrefl} and Remark \ref{ODrefl-rem}, $\tilde{F}$ is a partial function from $\Theta$ to $\Theta$, and by Remark \ref{uw-flipping-rem}, $\tilde{F}$ is in $\HOD$.
The following lemma reduces the question of countable completeness for certain towers to the well-foundedness of the corresponding limit ultrapower of $\HOD$.
In particular, this means that in many cases $S_{\bar{\mu}}$ coincides with $S_{\bar{\mu},\HOD}$.

\begin{lemma}[$\AD^+$ + ``$V = L(\wp(\R))$'' + $\DC$]\label{uw-flipping-HOD}
    Suppose $\gamma < \kappa < \Theta$ are three ordinals and $\kappa \rightarrow (\kappa)^{\kappa}$.
    Suppose $\vec{\mu} \in \TW_{\gamma}$ is such that $\oc \circ \vec{\mu}$ is $\kappa$-generic over $\HOD$.
    Then, $F_{\gamma,\kappa} \circ \vec{\mu}$ is countably complete if and only if $\Ult(\HOD,F_{\gamma,\kappa} \circ \vec{\mu})$ is well-founded.
\end{lemma}

\begin{proof}
    On the one hand, note that if $F_{\gamma,\kappa} \circ \vec{\mu}$ is countably complete, by Lemma \ref{wf-goes-down}, the limit ultrapower $\Ult(\HOD,F_{\gamma,\kappa} \circ \vec{\mu})$ is well-founded.
    On the other hand, setting $s = \oc \circ \vec{\mu}$, if $\Ult(\HOD,F_{\gamma,\kappa} \circ \vec{\mu})$ is well-founded, then so is $\Ult(\HOD[s],F_{\gamma,\kappa} \circ \vec{\mu})$, by Lemma \ref{wf-small-extension}.
    Now, note that $(F_{\gamma,\kappa} \circ \vec{\mu}) \rest \HOD$ is in $\HOD[s]$, since $\tilde{F}_{\gamma,\kappa} \in \HOD$.
    Set $\vec{\nu} = (F_{\gamma,\kappa} \circ \vec{\mu}) \rest \HOD$.
    Then,
        \[
        \HOD[s] \models \text{``$\vec{\nu}$ is countably complete''} ~.
        \]
    For positive $n<\omega$, define
        \[
        A_n = \{(\alpha_1,\dots,\alpha_n) \mid \forall i < n : \pi_{i,i+1}(\alpha_i) > \alpha_{i+1}\} ~,
        \]
    where $\pi_{i,i+1} : \Ult(V,\mu_i) \to \Ult(V,\mu_{i+1})$ is the canonical factor embedding.
    Note that, $A_n \in F_{\gamma,\kappa}(\mu_n)$ for each positive $n<\omega$, and $\langle A_n \mid 0 < n < \omega \rangle \in \HOD[s]$.
    Then, there is a thread for $\langle A_n \mid 0 < n < \omega \rangle$ in $\HOD[s]$.
    This thread witnesses that $\vec{\mu}$ is ill-founded, and hence $F_{\gamma,\kappa} \circ \vec{\mu}$ is well-founded.
    \end{proof}

    \begin{remark}
        By the argument hinted at in Remark \ref{DC-rem}, one can remove $\DC$ from the assumptions in the above lemma.
    \end{remark}

%% file: 24_vopenka.tex
\subsection{Vop\v{e}nka forcing}\label{vopenka}

In this subsection, we review two Vop\v{e}nka-type forcings, i.e. two forcings that allow us to extend $\HOD_{P}$ to $\HOD_{P \cup X}$ for certain $X$, and $P$ an appropriate\footnote{We require that $P \in \OD_P$.} parameter set.
The first of the two forcings is the ``vanilla'' Vop\v{e}nka forcing (see Theorem 15.46 in \cite{Jech2007set}), which lets us extend $\HOD_{P}$ to $\HOD_{P \cup \{x\}}$ for $x$ any set of ordinals.
The second forcing adds an $\omega \times \omega$ matrix of ordinals to $\HOD_P$, and we are primarily interested in an associated symmetric extension, which arises from permutations of the matrix columns.
This construction is based on Woodin's observation that any $\AD^+$ model that satisfies ``$V = L(\wp(\R))$'' is a symmetric extension of its $\HOD$ (see Section 1.4 of \cite{Steel2022MousePairs}).
We fix for this subsection a parameter set $P \in \OD_P$.

\begin{definition}
    For an ordinal $\alpha$, the forcing $\mathbb{V}_{\alpha}^P$ consists of all non-empty $\OD_P$ subsets of $\wp(\alpha)$ ordered by inclusion.
\end{definition}

\begin{remark}
    Every $x \subseteq \alpha$ induces an associated filter
    \[
    g_x = \{X \subseteq \wp(\alpha) \mid X \in \OD_P, ~ x \in X\}~.
    \]
    By mapping each member to a code for its minimal ordinal definition, we construct an $\OD_P$ isomorphism $\Phi : \mathbb{V}_{\alpha}^P \to \tilde{\mathbb{V}}_{\alpha}^P$ such that $\tilde{\mathbb{V}}_{\alpha}^P \in \HOD_P$, i.e. $\tilde{\mathbb{V}}_{\alpha}^P$ is a representation of $\mathbb{V}_{\alpha}^P$ inside of $\HOD_P$.
    It is then easy to see that $\Phi''g_x$ is a $\tilde{\mathbb{V}}_{\alpha}^P$-generic filter over $\HOD_P$ and $\HOD_P[\Phi''g_x] = \HOD_{P \cup \{x\}}$.
\end{remark}

In later sections, it will be important that we can compute a bound for the size of $\mathbb{V}_{\alpha}^P$ when $V$ is a model of determinacy.
The next lemma produces such a bound that is sufficient for all our applications.

\begin{lemma}[$\AD$]\label{vop-bound1}
    Suppose that, for some ordinal $\alpha < \Theta$, there are a set of reals $A \subseteq \R$ and a surjection $f : \R \to \alpha$ such that $P \cup \{P,f\} \subseteq \OD_{\R \cup \{A\}}$.
    Suppose further that $C \subseteq \R$ is not ordinal definable from $A$ and a real, and that there is a well-ordering of $P$ that is ordinal definable from $C$ and a real.
    Then,
        \[
        |\mathbb{V}_{\alpha}^P| < \Theta^{\HOD_{\R \cup \{C\} }} ~.
        \]
\end{lemma}

\begin{proof}
    Let $\Gamma_A$ be the pointclass of all sets of reals that are ordinal definable from $A$ and a real.
    By the Moschovakis Coding Lemma, there is a surjection $g : \R \to \wp(\alpha)$ in $\HOD_{\R \cup \{A\}}$.
    Now, $g^{-1}[x] \in \Gamma_A$ for each $x \subseteq \wp(\alpha)$ that is ordinal definable from parameters in $P$.
    In particular, there is a surjection from $\Gamma_A$ to $\mathbb{V}_{\alpha}^P$ in $\HOD_{\Gamma_A}$, and thus there is a surjection from $\R$ to $\mathbb{V}_{\alpha}^P$ in $\HOD_{\R \cup \{C\}}$.
\end{proof}

We now turn to the second variant of Vop\v{e}nka forcing.
For our purposes, it will suffice to restrict to the case where the parameter set is a singleton, $P = \{J\}$.

\begin{definition}\label{vop-matrix-def}
    Suppose $J$ is any set and $S \subseteq \Ord^{\omega}$ is $\OD_{\{J\}}$. Let $\theta$ be the minimal ordinal such that $\sup(x) < \theta$ for every $x \in S$ and suppose $\theta$ is a limit ordinal.
        \begin{enumerate}[1.]
            \item The forcing $\mathbb{P}(J,S)$ consists of conditions $(a,B)$ such that
                \begin{enumerate}[(i)]
                    \item $a$ is a finite partial function from $\omega$ to $\theta$,
                    \item $B$ is a non-empty $\OD_{\{J\}}$ subset of
                        \[
                        \prod_{i \in \dom(a)} S \cap a(i)^{\omega}
                        \]
                    such that $a(i)$ is the strict supremum of $b(i)$, for each $b \in B$ and every $i \in \dom(a)$.
                \end{enumerate}
            \item The order on $\mathbb{P}(J,S)$ is given by
                \[
                (a,B) \geq (a',B') \iff a \subseteq a' \wedge B' \rest \dom(a) \subseteq B
                \]
            where $B' \rest \dom(a)$ denotes the projection of $B$ to the coordinates $\dom(a)$.
            \item For $s \in [\omega]^{<\omega}$, let $\Perm(J,S,s)$ be the group of automorphisms of $\mathbb{P}(J,S)$ induced by finite support permutations of $\omega$ that fix $s$.\footnote{A permutation $g : \omega \to \omega$ induces the automorphism $f_g : (a,B) \mapsto (a \circ g , \{b \circ g \mid b \in B\})$.}
            \item For any $\OD_{\{J\}}$ injection $\Phi : \mathbb{P}(J,S) \to \HOD_{\{J\}}$ we obtain an isomorphic copy $\Phi[\mathbb{P}(J,S)]$ of $\mathbb{P}(J,S)$ inside $\HOD_{\{J\}}$ and we let
                \[
                \Perm^{\Phi}(J,S,s) = \{ \Phi \circ f \circ \Phi^{-1} \mid f \in \Perm(J,S,s)\}
                \]
            be the set of automorphisms corresponding to $\Perm(J,S,s)$.
        \end{enumerate}
\end{definition}

The central lemma corresponding to the above definition is the following.
We use the language for symmetric extensions as presented in \cite{Karagila2019} and \cite{KaragilaLN}.
Both references also provide many details for readers who are less familiar with symmetric extensions.

\begin{lemma}\label{Vopenka-main-lemma}
    Let $J,S$ be as above, set $\mathbb{P} = \mathbb{P}(J,S)$, and let $\Phi$ be an $\OD_{\{J\}}$ bijection from $\mathbb{P}$ onto some ordinal.
    Then, $\HOD_{\{J\} \cup S}$ is a symmetric forcing extension of $\HOD_{\{J\}}$ via $\Phi[\mathbb{P}]$.
    In fact, every $\Col{\omega}{S}$ generic $g$ over $V$ induces a filter
        \[
        v_g = \{(a,B) \in \mathbb{P} \mid g \rest \dom(a) \in B\} 
        \]
    such that $\Phi[v_g]$ is $\Phi[\mathbb{P}]$-generic over $\HOD_{\{J\}}$ and, setting
        \[
        \mathcal{F} = \{ \Perm^{\Phi}(J,S,s) \mid s \in [\omega]^{<\omega}\} ~,
        \]
    we have
        \[
        \HOD_{\{J\} \cup S}  = \{\dot{x}^{\Phi[v_g]} \mid \dot{x} \in \HOD_{\{J\}},~ \dot{x} \text{ is hereditarily $\mathcal{F}$-sym. $\Phi[\mathbb{P}]$-name} \} ~.
        \]
\end{lemma}

\begin{proof}
    Fix $g$ and let $v_g$ be as above.
    A straightforward density argument for $\Col{\omega}{S}$ shows that $\Phi[v_g]$ is generic over $\HOD_{\{J\}}$.
    Denote by $M$ the $(\Phi[\mathbb{P}],\mathcal{F})$-symmetric extension of $\HOD_{\{J\}}$.
    We first show $M \subseteq \HOD_{\{J\} \cup S}$.
    Fix a symmetric name $\dot{x} \in \HOD_{\{J\}}$ such that $\dot{x}^{\Phi[v_g]} \subseteq \HOD_{\{J\} \cup S}$, and let $s \in [\omega]^{<\omega}$ witness that $\dot{x}$ is symmetric.
    Note that, by the symmetry of $\dot{x}$, the evaluation of $\dot{x}$ only depends on $g \rest s$ and this evaluation can be done in $V$ in an $\OD_{\{J\}}$ way.
    Hence, we have $\dot{x}^{\Phi[v_g]} \in \HOD_{\{J\} \cup S}$.
    For the second inclusion, $M \supseteq \HOD_{\{J\} \cup S}$, fix $x \subseteq M$ such that $x \in \HOD_{\{J\} \cup S}$.
    Fix a formula $\varphi$, an ordinal parameter $\alpha$, and $s \in [\omega]^{< \omega}$, such that
        \[
        y \in x \iff \varphi(y,\alpha,J,g \rest s).
        \]
    Take any $X \in \HOD_{\{J\}}$ containing only hereditarily $\mathcal{F}$-symmetric names such that $X$ is closed under the actions of automorphisms in $\Perm^{\Phi}(J,S,\emptyset)$, and such that each element $y$ of $x$ has a name $\dot{y}$ in $X$ with $\dot{y}^{\Phi[v_g]} = y$.
    Now, define the name $\dot{x}$ as the set of all $(p,\dot{y}) \in \Phi[\mathbb{P}] \times X$ such that, setting $(a,B) = \Phi^{-1}(p)$, we have 
    \begin{itemize}
        \item $s \subseteq \dom(a)$, and
        \item $a(i)$ is the strict supremum of $g(i)$ for all $i \in s$,
    \end{itemize} 
    and $B$ consists of all $q$ such that
    \begin{itemize}
        \item $\dom(q) = \dom(a)$,
        \item $ q \Vdash V \models \varphi (\dot{y}^{\Phi[v_{\dot{g}}]},\alpha, J, q \rest s)$, and
        \item $q(i) \in S$ and $a(i)$ is the strict supremum of $q(i)$, for each $i \in \dom(q)$.
    \end{itemize}
    Note that $\dot{x}$ is in $\HOD_{\{J\}}$.
    One readily checks that $\dot{x}^{\Phi[v_g]} = x$ and that $\dot{x}$ is $\mathcal{F}$-symmetric as witnessed by $\Perm^{\Phi}(J,S,s)$.
\end{proof}

\begin{remark}\label{homogeneous-like}
    Note that in the above context, for every sentence $\varphi(x)$ with $x \in \HOD_{\{J\}}$, the truth value of $\varphi(x)$ in the symmetric extension is decided already by the maximal condition of $\mathbb{P}(J,S)$.
    This is because, for any $p \in \mathbb{P}(J,S)$, we can find $g$ as above with $p \in v_g$.
\end{remark}

We can easily compute a bound for the size of $\mathbb{P}(J,S)$, by viewing $\mathbb{P}(J,S)$ as a subset of $\bigcup_{\alpha < \gamma} \mathbb{V}_{\alpha}^{\{J\}}$ for some appropriate $\gamma$, and then applying Lemma \ref{vop-bound1}.
Below, given a finite partial function $s : \omega \rightharpoonup S$, we let $GC(s) \subseteq \Ord$ be its Gödel code.

\begin{lemma}
    Suppose $J,S$ are as above and suppose $\gamma > \sup(GC(s))$ for each finite partial function $s : \omega \rightharpoonup S$.
    Then, $(a,B) \mapsto GC[B]$ injects $\mathbb{P}(J,S)$ into $\bigcup_{\alpha < \gamma} \mathbb{V}_{\alpha}^{\{J\}}$.
\end{lemma}

\begin{corollary}[$\AD + \DC_{\R}$]\label{vop-bound2}
    Suppose $J,S,\gamma$ are as above and suppose $\gamma$ is a limit member of the Solovay sequence above $\Theta^{\HOD_{\{J\} \cup \R} }$.
    Then, there is an $\OD_{\{J\}}$ injection from $\mathbb{P}(J,S)$ to $\gamma$.
\end{corollary}

%% file: 25_geniter.tex
\subsection{Genericity iterations}\label{gen-iter}

We use notation and language for extenders and iteration trees that is used in \cite{Steel2015} and \cite{Neeman2010}.

Lemma~\ref{genericity-iteration} summarizes the relevant facts about Neeman's genericity iterations in the generality we require, and it includes the existence of realizable branches.
It does not introduce any new ideas.
For completeness, we sketch the proof, which combines well-known facts about iteration trees.

We consider genericity iterations of models $N \models \ZF$ such that $M \subseteq N \subseteq N[h] = M[g]$, where $M \models \ZFC$.\footnote{$M,N$ here correspond to $\bar{V},\bar{N}$ in Lemma~\ref{genericity-iteration}.}
In the proof of Lemma~\ref{genericity-iteration}, we construct an iteration tree by applying Neeman's theorem (Theorem 7.16 of \cite{Neeman2010}) to $M[g]$, with the additional requirement that the resulting tree be a lift-up of an iteration tree on $M$.
This is automatic if we restrict ourselves to nice extenders, as we shall do throughout.
Such a restriction is standard.
We then want to view the resulting iteration tree as an iteration tree on $N$.

We begin by describing the construction that lifts ultrapowers from $M$ to $N$, generalizing the standard case $N=M[g]$.
This standard case is treated, for example, in \cite{Hamkins1998}.
The generalization requires no new ideas, so we omit the proof.

Recall that a $(\kappa,\lambda)$-extender $E$ over $M$ is amenable if and only if for each $a \in [\lambda]^{<\omega}$ and every $F : \kappa \to \wp([\kappa]^{|a|})$
    \[
    F \in M \Longrightarrow F^{-1}[E_a] \in M
    \]
We say that a generic filter over some transitive model is an $\alpha$-generic (filter) if it is a generic filter for forcing with rank less than $\alpha$.
Given an amenable $(\kappa,\lambda)$-extender over $M$ and a $\kappa$-generic $g$ over $M$, we write
    \[
    E_g = \langle (E_a)_g \mid a \in [\lambda]^{<\omega} \rangle
    \]
where $(E_a)_g$ is the $M[g]$-measure given by the Levy--Solovay theorem (from \cite{LevySolovay1967}) applied to $E_a$, and the lifted ultrapower embedding $i_E^+ : M[g] \to \Ult(M,E)[g]$ is given by $i_E^+(\dot{x}^g) = i_E(\dot{x})^g$, where $i_E : M \to \Ult(M,E)$ is the ultrapower embedding.
Below, we write $i(N)$ for
     \[
    i(N) = \{i(f)(a) \mid f \in M[g],~ \range(f) \subseteq N, ~ a \in [\lambda]^{< \omega}\} ~.
    \]

\begin{lemma}\label{lifting-lemma}
    Suppose $M \models \ZFC$ and $N \models \ZF$ are two transitive models such that for some $\kappa \in M \cap \Ord$ there are an $\kappa$-generic $g$ over $M$ and an $\kappa$-generic $h$ over $N$ with $M \subseteq N \subseteq N[h] = M[g]$.
    Then, for any amenable $(\kappa,\lambda)$-extender over $M$, letting $i : M[g] \to \Ult(M,E)[g]$ be the lifted ultrapower embedding, the following hold:
        \begin{enumerate}
            \item $i(N)$ is the ultrapower of $N$ by $E_g \cap N$, i.e.
                \[
                i(N) = \{i(f)(a) \mid f \in N, ~ a \in [\lh(E)]^{< \omega}\} ~;
                \]
            \item \L{}o\'s' theorem holds for $i(N)$, i.e. for each $\in$-formula $\varphi$, for every $f \in M[g]$ with $\range(f) \subseteq N$ and every $a \in [\lh(E)]^{< \omega}$
                \[
                i(N) \models \varphi(i(f)(a)) \iff \{b \mid N \models \varphi(f(b))\} \in (E_a)_g~;
                \]
            \item $i(N)[h] = \Ult(M,E)[g]$
        \end{enumerate}
\end{lemma}

\begin{lemma}[$\ZFC$]\label{genericity-iteration}
    Suppose $\alpha < \delta < \theta$ are three inaccessible cardinals with $\delta$ a Woodin cardinal.
    Suppose $G$ is an $\alpha$-generic over $V$.
    Suppose further that, in $V[G]$, there are transitive models $\bar{V},N,\bar{N} \models \ZF$ with $\bar{V},\bar{N}$ countable, generic filters $g,h,H$, and an elementary embedding $j : \bar{N} \to N$ such that the following hold:
        \begin{enumerate}[(i)]
            \item $\bar{V} \subseteq \bar{N} \subseteq \bar{N}[h] =  \bar{V}[g]$ and $V_{\theta} \subseteq N \subseteq N[H] = V_{\theta}[G]$;
            \item $j \rest \bar{V}$ is an elementary embedding from $\bar{V}$ to $V_{\theta}$;
            \item $\alpha,\delta$ are in the range of $j$ and $\alpha < \sup (\range(j) \cap \delta)$;
            \item setting $\bar{\alpha} =j^{-1}(\alpha)$, $g$ is an $\bar{\alpha}$-generic over $\bar{V}$ in $V[G]$ and $h$ is an $\bar{\alpha}$-generic over $\bar{N}$ in $V[G]$, and 
            \item $G$ is an $\alpha$-generic over $V$ and $H$ is an $\alpha$-generic over $N$.
        \end{enumerate}
    Then, in $V[G]$, for every real $x$, there are $\mathcal{T}$, $M$, $i$, $k$ and $q$ such that the following hold:
        \begin{enumerate}[(i)]
            \item $\mathcal{T}$ is a nice iteration tree on $\bar{V}$ above $\bar{\alpha}$ with $\lh(\mathcal{T}) = \omega + 1$;
            \item $M$ is a transitive model such that $M_{\omega}^{\mathcal{T}} \subseteq M \subseteq M[h] = M_{\omega}^{\mathcal{T}}[g]$;
            \item $i : \bar{N} \to M$ is an elementary embedding extending the iteration map $i^{\mathcal{T}}_{0,\omega}$;
            \item $k : M \to N$ is an elementary embedding such that $k \circ i = j$;
            \item $q$ is a $\Col{\omega}{i(\bar{\delta})}$-generic over $M[h]$ and $x \in M[h][q]$.
        \end{enumerate}
\end{lemma}

\begin{proof}
    We start by applying Theorem 7.16 from \cite{Neeman2010} to $\bar{V}[g]$ to obtain an iteration tree $\mathcal{T}^+$ which absorbs $x$ into an extension by an image of $\Col{\omega}{\bar{\delta}}$.
    Since extenders in $\bar{V}[g]$ that are lift-ups of extenders from $\bar{V}$ and each have critical point above $\bar{\alpha}$ witness Woodiness of $\bar{\delta}$ in $\bar{V}[g]$, we can arrange that $\mathcal{T}^+$ is the lift-up of an iteration tree $\mathcal{T}$ on $\bar{V}$ above $\bar{\alpha}$.
    Copying $\mathcal{T}$ along $j$ we obtain an iteration tree $j \mathcal{T}$ on $V$.
    Since $j \mathcal{T}$ is above $\alpha$, it lifts to an iteration tree $(j \mathcal{T})^+$ on $V[G]$.
    Now, the key observation is that we can use Lemma \ref{lifting-lemma} to extend the copy maps from iterates of $\bar{V}$ to iterates of $\bar{N}$, i.e. we obtain copy maps of the form
        \[
        \pi_n : i_{0,n}^{\mathcal{T}^+}(\bar{N}) \to i_{0,n}^{(j \mathcal{T})^+}(N) ~.
        \]
    Now, the usual argument for the existence of a realizable branch applies:
    if there was no realizable branch, we would get that $(j \mathcal{T})^+$ is continuously ill-founded (see Lemma 2.6 of \cite{Neeman2010}).
\end{proof}

%% file: 31_uBp.tex
\subsection{Universally Baire sets and the uB-powerset}\label{uBp}

We write $\uB$ for the family of \emph{universally Baire} sets of reals, introduced in \cite{FMW1992ub}.
For $A \in \uB$ and $g$ a generic over $V$, we write $A_g$ for the reinterpretation of $A$ in $V[g]$, i.e. for $\alpha \in \Ord$ sufficiently large and $(S,T)$ any pair of $\alpha$-absolutely complementing trees $(S,T)$ with $(p[S])^V = A$, we set $A_g = (p[S])^{V[g]}$.\footnote{As before, $p[S]$ denotes the set of reals $x$ such that $(x,y)$ is a branch of $S$ for some $y$.}
Hence, $\R_g$ is just $\R^{V[g]}$.
We also write $\uB_g$ for $\uB^{V[g]}$.
We say that a set of reals is $\kappa$-\emph{homogeneously Suslin} ($\Hom_{\kappa}$) if it is the projection of a homogeneous tree with a homogeneity system consisting of $\kappa$-complete measures.
A set is \emph{${<}\delta$-homogeneously Suslin} ($\Hom_{<\delta}$) if it is $\kappa$-homogeneously Suslin for every $\kappa < \delta$, and it is \emph{$\infty$-homogeneously Suslin} ($\Hom_{\infty}$) if it is $\kappa$-homogeneously Suslin for every $\kappa$. 
Throughout this subsection we assume $\ZFC$+``there is a proper class of Woodin cardinals''.
Consequently, a set of reals is universally Baire if and only if it is $\infty$-homogeneously Suslin, and thus, every $A \in \uB$ is determined.
In fact, for every $A \in \uB$, the model $L(\R,A)$ satisfies $\AD^+$, and $(\R,A)^{\#}$ exists and is universally Baire (see for example \cite{Steel2009}).
The axiom $\Sealing$ asserts that these properties of $L(\R,A)$ generalize to $L(\uB)$, in the correct sense.

If $g$ is a generic over $V$ and $h$ is a generic over $V[g]$, we say $g,h$ are \emph{consecutive} generics.

\begin{definition}[Woodin]\label{sealing}
    $\Sealing$ says that, for each pair of consecutive generics $g,h$,
        \begin{enumerate}[(i)]
            \item $L(\uB_g) \models \AD^+$,
            \item $\wp(\R)^{L(\uB_g)} = \uB_g$, and
            \item there is an elementary embedding $j_{g,h} : L(\uB_g) \to L(\uB_{g * h})$ such that $j_{g,h}(A) = A_{g * h}$ for every $A \in \uB_g$.
        \end{enumerate}
\end{definition}

\begin{remark}
    Since the existence of a Woodin cardinal implies that each $A \in \uB$ is determined (see \cite{Neeman2010}), and since the existence of a proper class of Woodin cardinals implies that every $\uB$ set has a $\uB$ scale (see \cite{Steel2009}, Theorem 4.3), clause $(ii)$ from the above definition together with the existence of a proper class of Woodin cardinals already implies that $L(\uB)$ satisfies $\AD +$``every set of reals is Suslin'', and hence also $\AD^+$ and $\Unif$ (see \cite{LarsonAD}).
    Moreover, assuming a proper class of Woodin cardinals, $L(\uB)$ satisfies $\DC$, by the countable closure of $\uB$ ($= \Hom_{\infty}$).
\end{remark}

Woodin (see \cite{LarsonST}) proved that Sealing is consistent from a proper class of Woodin cardinals together with a supercompact cardinal.
A recent result of \textcite{Poveda2026UltimateL} improves this consistency result to an outright implication.

\begin{theorem}[Woodin]\label{sealing-thm}
    Suppose there is a proper class of Woodin cardinals and $\kappa$ is a supercompact cardinal.
    Then, 
        \[
        V^{\Col{\omega}{2^{\kappa}}} \models \Sealing ~.
        \]
\end{theorem}

\begin{theorem}[Poveda]\label{poveda}
    Suppose there is a proper class of Woodin cardinals and $\kappa$ is a supercompact cardinal.
    Then, $\Sealing$ holds.
\end{theorem}

Woodin's proof uses stationary tower forcing.
In \cite{MuellerSargsyan2025}, the second and third authors give an alternate proof that relies on genericity iterations instead.
With their methods they also prove that a stronger version of Sealing, which they call \emph{Generically Correct Sealing}, holds in $V^{\Col{\omega}{2^{\kappa}}}$ for $\kappa$ supercompact.
Furthermore, they show that, if one assumes additionally that there is a proper class of inaccessible limits of Woodin cardinals, in $V^{\Col{\omega}{2^{\kappa}}}$ a version of Sealing holds for a certain subset of $\wp(\uB)$ which they call \emph{uB-powerset}.

\begin{definition}[Müller-Sargsyan]\label{def-uBp}
    Suppose $g \subseteq \Col{\omega}{\uB}$ is generic over $V$ and let $J_g : \uB \to \uB_g$ be given by $A \mapsto A_g$.
    The \emph{uB-powerset} is 
        \[
        \uBp = \Bigl\{z \in \OD_{X_g}^{L(\uB_g)} \mid z \subseteq \uB \Bigr\}
        \]
    with $X_g = \dom(J_g) \cup \{J_g\} = \uB \cup \{J_g\}$.
\end{definition}

\begin{remark}
    By homogeneity of the collapse forcing, the above definition is independent of the choice of $g$.
    In particular, $\uBp$ is in $V$.
\end{remark}

We say that two consecutive generics $g,h$ are \emph{far apart} iff $\uB_g$ is countable in $V[g * h]$.
Given a generic $g$ over $V$, we write $\uBp_g$ for $\uBp^{V[g]}$.

\begin{definition}\label{weak-seal-def}
    $\mathsf{Weak~Sealing~for~uBp}$ says that, for each pair of far apart consecutive generics $g,h$,
    \begin{enumerate}[(i)]
        \item $L(\uBp_g) \models AD^+$,
        \item $\wp(\R)^{L(\uBp_g)} = \uB_g$, \label{claus2}
        \item there is an elementary embedding $j_{g,h} : L(\uBp_g) \to L(\uBp_{g * h})$ such that $j_{g,h}(A) = A_h$ for every $A \in \uB_g$.
    \end{enumerate}
\end{definition}

\begin{theorem}[Müller-Sargsyan]\label{uBp-weak-sealing}
    Suppose that $\kappa$ is a supercompact cardinal and that there is a proper class of inaccessible cardinals that are limits of Woodin cardinals.
    Then,
        \[
        V^{\Col{\omega}{2^{\kappa}}} \models \mathsf{Weak~Sealing~for~uBp} ~.
        \]
\end{theorem}

\begin{remark}
    Note that Clause \ref{claus2} of Definition \ref{weak-seal-def} implies that 
        \[
        \wp(\wp(\R))^{L(\uBp_g)} = \uBp_g ~.
        \]
    Assuming a proper class of Woodin cardinals, clause $(i)$ also implies that $L(\uBp_g)$ satisfies $\AD^+ + \Unif$.
\end{remark}

% \begin{remark}
%     For technical reasons, Definition \ref{def-uBp} here differs slightly from the original Definition 1.15 of \cite{MuellerSargsyan2025}: we have changed the forcing in the definition to also collapse $2^{\omega_1}$.
%     In light of Lemma \ref{basic-uBp-lemma}, the two definitions are equivalent in the presence of $\Sealing$.
%     However, if we do not assume $\Sealing$ and we consider the $\uBp$ of $V^{\Lev{\omega}{\kappa}}$, for $\kappa$ the least supercompact cardinal, we really want to work with the above definition instead of the original one (see e.g.\ the proof of Theorem 1.19 in \cite{MuellerSargsyan2025}).
%     The reason for this is that, after forcing with $\Col{\omega}{< \kappa} * \Col{\omega}{\iota}$, $\Sealing$ holds by Theorem \ref{sealing-thm}, but it is unclear whether $\Sealing$ holds already after forcing with $\Col{\omega}{< \kappa} * \Col{\omega}{|\uB|}$.
% \end{remark}

\begin{lemma}\label{basic-uBp-lemma}
    Suppose $\Sealing$ holds and $g$ is any generic over $V$ such that $\uB^V$ is countable in $V[g]$.
    Let $J_g : A \mapsto A_g$ and $X_g = \uB^V \cup\{J_g\}$.
    Then, 
        \[
        \uBp = \Bigl\{ z \in \OD_{X_g}^{L(\uB_g)} \mid z \subseteq \uB^V \Bigr\} ~.
        \]
\end{lemma}

\begin{proof}
    Set $g_0 = g$, $J_{g_0} = J_g$ and $X_{g_0} = X_g$.
    Let $\alpha$ be sufficiently large and $k \subseteq \Col{\omega}{\alpha}$ generic over $V$ such that $g_0 \in V[k]$ and such that there is a $V$-generic $h_0 \subseteq \Col{\omega}{\uB}$ in $V[k]$.
    Now, let $g_1,h_1$ be generics such that
        \[
        V[g_0][g_1] = V[k] = V[h_0][h_1] ~,
        \]
    and let $j_{g_0,g_1}$ and $j_{h_0,h_1}$ be the associated Sealing-embeddings, as in clause $(iii)$ of Definition \ref{sealing}.
    Define $J_{h_0} : \uB \to \uB_{h_0}$ by $J_{h_0}(A) = A_{h_0}$ and $J_k : \uB \to \uB_k$ by $J_k(A) = A_k$.
    Note that
        \[
        j_{g_0,g_1}(A_{g_0}) = A_{k} = j_{h_0,h_1}(A_{h_0}) ~,
        \]
    and thus
        \[
        j_{g_0,g_1}(J_{g_0}) = J_k = j_{h_0,h_1}(J_{h_0}) ~.
        \]
    Set $X_{h_0} = \uB \cup\{J_{h_0}\}$ and $X_k = \uB \cup \{J_k\}$.
    Now, take any $z \subseteq \uB$ that is ordinal definable in $L(\uB_{g_0})$ from $X_{g_0}$.
    By elementarity of $j_{g_0,g_1}$ and since $z = j_{g_0,g_1}(z)$, $z$ is ordinal definable in $L(\uB_k)$ from $X_k$.
    Hence, $z$ is in $V$, by homogeneity of $\Col{\omega}{\alpha}$.
    But then $z$ is countable in $V[h_0]$ and thus $z \in L(\uB_{h_0})$ and $j_{h_0,h_1}(z) = z$.
    By elementarity of $j_{h_0,h_1}$, $z$ is ordinal definable from $X_{h_0}$ in $L(\uB_{h_0})$.
    We have shown
        \[
        \uBp \supseteq \Bigl\{ z \in \OD_{X_g}^{L(\uB_g)} \mid z \subseteq \uB^V \Bigr\}
        \]
    and, switching the roles of $(g_0,g_1)$ and $(h_0,h_1)$, the same argument shows
        \[
        \uBp \subseteq \Bigl\{ z \in \OD_{X_g}^{L(\uB_g)} \mid z \subseteq \uB^V \Bigr\} ~.
        \]
\end{proof}

The proof of Theorem \ref{uBp-weak-sealing} presented in \cite{MuellerSargsyan2025} relies on two key lemmas.
The first is Lemma 10.4 of \cite{MuellerSargsyan2025}.

\begin{lemma}\label{dm-rep}
    Suppose there is a proper class of Woodin cardinals, $\kappa$ is a supercompact cardinal, $\lambda$ is an inaccessible limit of Woodin cardinals above $\kappa$ and there is another inaccessible limit of Woodin cardinals above $\lambda$.
    Let $g$ be a $\Lev{\omega}{\lambda}$-generic over $V$.
    Then,
        \[
        \wp(\R)^{L(\uBp_g)} = \uB_g ~.
        \]
\end{lemma}

The second lemma is implicit in the proof of Theorem 1.19 of \cite{MuellerSargsyan2025}.
It combines results from Section 6 and Lemma 10.3 of that reference with the construction used in the proof of Theorem 1.19.

\begin{lemma}\label{dm-seq}
    Suppose there is a proper class of Woodin cardinals, $\kappa$ is a supercompact cardinal and $\lambda$ is an inaccessible limit of Woodin cardinals above $\kappa$.
    Given a $\lambda$-generic $h_0$ over $V$ such that $(2^{\kappa})^V$ is countable in $V[h_0]$ and a $\lambda$-generic $h_1$ over $V[h_0]$ such that $h_0$ and $h_1$ are far apart, in any $\Col{\omega_1}{\uB_{h_0 * h_1}}$-generic extension of $V[h_0 * h_1]$, there are inner models $M_0$ and $M_1$, elementary embeddings $i_0 : V \to M_0$ and $i_1 : M_0 \to M_1$ and a generic $k \subseteq \Lev{\omega}{i_1 \circ i_0(\kappa)}$ over $M_1$ such that the following hold:
        \begin{enumerate}
            \item $\crit(i_0) = \kappa$;
            \item $\crit(i_1) = i_0(\kappa)$;
            \item $\wp(\kappa)^{M_0} = \wp(\kappa)^V$ and $\wp(i_0(\kappa))^{M_1} = \wp(i_0(\kappa))^{M_0}$;
            \item $\uBp^{M_0[k \rest i_0(\kappa)]} = \uBp_{h_0}$ and $\uBp^{M_1[k]} = \uBp_{h_0 * h_1}$. 
        \end{enumerate}
\end{lemma}

\begin{remark}
    There is also a version of the above lemma for $h_1 = \emptyset$.
    In that case, $M_0 = M_1$ and $i_1$ is the identity.
\end{remark}

\begin{remark}\label{dm-seq-rmk}
    The elementary embeddings $i_0$ and $i_1$ of the above lemma are derived from a supercompactness embedding $j : V \to M$ and, in the same forcing extension by $\Col{\omega_1}{\uB_{h_0 * h_1}}$ of $V[h_0 * h_1]$, there are factor embeddings $\sigma_0 : M_0 \to M$ and $\sigma_1 : M_1 \to M$ such that $j = \sigma_0 \circ i_0$ and $\sigma_0 = \sigma_1 \circ i_1$.
    In fact, any sufficiently supercompact $j : V \to M$ can be chosen beforehand to facilitate the construction in the proof of the above lemma, yielding some $i_0 : V \to M_0$ and $i_1 : M_0 \to M_1$ as in the statement of the lemma, as well as the according factor embeddings $\sigma_0$ and $\sigma_1$.
\end{remark}

An observation that is fundamental for the analysis of $\uBp$ in \cite{MuellerSargsyan2025}, and that is important in later sections here, is the following:  given a generic $g$ and a sufficiently supercompact elementary embedding $i : V \to M$ we have $\uBp^{V[g]} = \uBp^{M[g]}$.
Below, we make this precise.

\begin{lemma}\label{uBg-supercompact}
    Suppose there is a proper class of Woodin cardinals, $\delta$ is a Woodin cardinal and $g$ is $\delta$-generic over $V$ such that $\uB_g = \Hom_{<\delta}^{V[g]}$.
    Let $i : V \to M$ be a $\delta$-supercompactness embedding.
    Then, 
        \[
        \R^{V[g]} = \R^{M[g]} \text{ and } \uB^{V[g]} = \uB^{M[g]} = \Hom_{<\delta}^{M[g]} ~.
        \]
\end{lemma}

\begin{proof}[Proof sketch]
    First, note that $i$ is $\delta + 1$-strong and thus $\delta$ is Woodin in $M$.
    Strongness of $i$ also implies $\R^{V[g]} = \R^{M[g]}$, since $V$ and $M$ must have the same canonical names for reals.
    Furthermore, the strength of $i$ implies that $V[g]$ and $M[g]$ have the same homogeneity systems of rank $<\delta$, and the two models agree on the projections of these homogeneity systems.
    Then, the claim of the lemma follows from the existence of injective downwards flipping functions with range in $V_{\delta}$ (see Remark \ref{dw-flipping-rem}), together with Lemma \ref{wf-small-extension} and Lemma \ref{wf-up-and-down}.
\end{proof}

\begin{corollary}\label{same-uBp}
    Suppose there is a proper class of Woodin cardinals, $\delta$ is a Woodin cardinal and $g$ is $\delta$-generic over $V$ such that $\uB_g = \Hom_{<\delta}^{V[g]}$.
    Suppose further that for $h \subseteq \Col{\omega}{\iota}$ generic over $V[g]$, we have $\uB_{g * h} = \Hom_{<\delta}^{V[g * h]}$, where $\iota$ is as in Definition \ref{def-uBp} computed in $V[g]$.
    Let $i : V \to M$ be a $\delta$-supercompactness embedding.
    Then,
        \[
        \uBp^{V[g]} = \uBp^{M[g]} ~.
        \]
\end{corollary}

Assuming the existence of proper class of Woodin cardinals, there is always some Woodin cardinal $\delta$ such that $\uB_{g * h} = \Hom_{< \delta}^{V[g * h]}$.\footnote{This is because, for $\delta < \delta'$, any $A \in \Hom_{< \delta} \setminus \Hom_{<\delta'}$ must be above every $B \in \Hom_{\delta'}$ in the Wadge hierarchy, and the Wadge order on the homogenously Suslin sets is well-founded.}
Above a supercompact cardinal this stabilization occurs immediately. 
This is essentially Lemma 3.4.11 of \cite{LarsonST}.

\begin{lemma}[Woodin]\label{hom-above-sc}
    Suppose there is a proper class of Woodin cardinals, $\kappa$ is a supercompact cardinal, $\delta > \kappa$ is a measurable cardinal and $g$ is a $\delta$-generic over $V$.
    Then,
        \[
        \uB^{V[g]} = \Hom_{\delta + 1}^{V[g]} ~.
        \]
\end{lemma}

An important consequence of Corollary \ref{same-uBp} is that, for a sufficiently supercompact $i : V \to M$ with critical point $\kappa$ and a generic $g' \subseteq \Col{\omega}{<i(\kappa)}$, setting $g = g' \rest \kappa$, we have
    \[
    \uBp^{V[g]} = \Bigl\{z \in \OD^{L(\Gamma)}_{X} \mid z \subseteq \uB_g\Bigr\} ~,
    \]
where $\Gamma = \uB^{M[g']}$, $X = \uB_g \cup \{i^+ \rest \uB_g\}$, and $i^+ : V[g] \to M[g']$ is the lift-up of $i$.
This is because we can compute $\uBp^{M[g]}$ using Corollary \ref{ee-is-se} together with Lemma \ref{basic-uBp-lemma}.

\begin{lemma}\label{uBg-measurable}
    Suppose there is a proper class of Woodin cardinals, $\kappa$ is measurable, $i : V \to M$ witnesses that $\kappa$ is measurable and $g$ is a $\Lev{\omega}{\kappa}$-generic over $V$.
    Then, 
        \[
        \R^{V[g]} = \R^{M[g]} \text{ and } \uB^{V[g]} = \uB^{M[g]} ~.
        \]
\end{lemma}

\begin{proof}
    $V[g]$ and $M[g]$ have the same reals, since each real of $V[g]$ appears already in $V[g \rest \alpha]$ for some $\alpha < \kappa$, and each real of $M[g]$ appears in $M[g \rest \alpha]$ for some $\alpha < \kappa$.
    Applying the same idea to homogeneity systems in $V[g]$, together with Lemma \ref{wf-small-extension} and Lemma \ref{wf-up-and-down}, yields $\uB^{V[g]} \subseteq \uB^{M[g]}$.
    To see that $\uB^{M[g]} \subseteq \uB^{V[g]}$ one can use the fact that $i : V \to M$ lifts to $i^+ : V[g] \to M[g']$ for any $M$-generic $g' \subseteq \Lev{\omega}{i(\kappa)}$ with $g \subseteq g'$.
    We may also assume that $g'$ is generic over $V$, so that $i^+$ is in the forcing extension $V[g']$ of $V$.
    Fix $i(\kappa)$-complementing trees $S,T$ in $M[g]$.
    Note that $S,T$ are complementing trees in $V[g]$ and their respective projections in $V[g]$ agree with their respective projections in $M[g]$.
    Now, if a real $x$ is in $p[S]^{M[g']}$ as witnessed by a branch $b \subseteq S$ in $M[g']$, the branch $i[b]$ witnesses that $x \in p[i^+(S)]^{V[g']}$.
    By absoluteness of well-foundedness, we have $x \in p[i^+(S)]^{M[g']}$.
    Of course, the same argument works for $T$.
    Since $S,T$ and $i^+(S),i^+(T)$ are two pairs of complementing trees in $M[g']$, it follows that $p[i^+(S)]^{M[g']} = p[S]^{M[g']}$.
    Hence, if $p[S]^{M[g]} \in \uB^{M[g]}$, and thus $p[S]^{M[g']} \in \uB^{M[g']}$, we have $p[S]^{M[g]} \in \uB^{V[g]}$, by elementarity of $i^+$.
\end{proof}

The following is a corollary of the proof of Lemma \ref{uBg-measurable}.

\begin{corollary}\label{ee-is-se}
    Suppose there is a proper class of Woodin cardinals and $g, g',i^+,M$ are as above.
    Let $J : \uB^{M[g]} \to \uB^{M[g']}$ be the canonical map, sending uB-sets of $M[g]$ to their generic reinterpretations in $M[g']$.
    Then,
        \[
        J = i^+ \rest \uB_g
        \]
\end{corollary}

%% file: 32_chang.tex
\subsection{The Chang-over-uBp model}\label{chang}

We will generalize Theorem \ref{uBp-weak-sealing} to a certain Chang-type extension of $L(\uBp)$.
We write
        \[
        \mathcal{M}_{\uBp} = \bigcup \{ M \mid M \text{ is transitive and } \exists A,B,C  \in \uBp : (M,\in) \cong (A , B)/C\}~,
        \]
    where we view $B,C$ as subsets of $\wp(\R)^2$ (under some sensible coding) and $(A , B)/C$ denotes the quotient of the structure $(A,B)$, with domain $A$ and a binary relation $B$, by the equivalence relation $C$.

\begin{definition}\label{Chang-over-uBp}
    The \emph{Chang-over-uBp model} is the model 
        \[
        L(\uBp,W,\zeta^{\omega})
        \]
    where $W$ and $\zeta$ are defined as follows: set $\iota = \max\{|\uB|, 2^{\omega_1}\}$; let $g \subseteq \Col{\omega}{\iota}$ be a generic and let $J : \uB \to \uB_g$ be the canonical $\R$-extender; then,
        \begin{enumerate}
            \item let $D_A \subseteq \mathcal{M}_{\uBp}$ consist of all elements of $\mathcal{M}_{\uBp}$ that are ordinal definable in $L(\uB_g)$ from $\{J,A\}$,
            \item let $W = \langle W_A \mid A \in \uB \rangle$ where $W_A$ is the least well-ordering of $D_A$ that is definable from $\{J,A\}$ over $L(\uB_g)$, and
            \item let $\zeta$ be the supremum of $\{\lh(W_A) \mid A \in \uB\}$.
        \end{enumerate}
\end{definition}

\begin{remark}
    It follows from the homogeneity of the collapse forcing that $W$ and $\zeta$ are independent of the choice of $g$.
    In particular, the above definition makes sense in $V$.
\end{remark}

To prove the main theorem of this subsection we want to mirror the proof of Theorem \ref{uBp-weak-sealing} presented in \cite{MuellerSargsyan2025}.
Hence, we need a souped-up version of Lemma 10.3 from \cite{MuellerSargsyan2025}.
First, we make a basic observation about $\uBp$.

\begin{lemma}\label{uBp-card}
    Suppose there is a proper class of Woodin cardinals and $\Sealing$ holds.
    Then, $|\uBp| = |\uB|$.
\end{lemma}

\begin{proof}
    Let $g \subseteq \Col{\omega}{\uB}$ be generic over $V$.
    Note that $L(\uB_g) \models |\uB| = \aleph_0$.
    Fix a well-ordering $w \in L(\uB_g)$ of $\uB$ in order-type $\omega$.
    Then, each $x \subseteq \uB$ in $L(\uB_g)$ corresponds via $w$ to some $x' \subseteq \omega$.
    Now, just note that for each $x \in \uBp$, there is some $A \in \uB$ such that $x \in \OD_{\{J,A\}}^{L(\uB_g)}$, and hence there is a real $x' \in \OD_{\{J,A,w\}}^{L(\uB_g)}$ that codes $x$.
    It follows that, $L(\uB_g) \models |\uBp| = \aleph_0$, since there are no uncountable sequences of different reals in $L(\uB_g)$.
    Hence, $\uBp^V$ is countable in $V[g]$, and $|\uB| = |\uBp|$ must hold in $V$.
\end{proof}

The next lemma shows that the Chang-over-uBp model has a resurrection property analogous to the resurrection property of $L(\uBp)$ from Lemma 10.3 of \cite{MuellerSargsyan2025}.

\begin{lemma}\label{resurrection}
    Suppose $\kappa$ is a supercompact cardinal and there is a proper class of Woodin cardinals.
    Suppose $\chi > \lambda$ are two inaccessible limits of Woodin cardinals above $\kappa$.
    Let $j : V \to M$ be a $\chi$-supercompactness embedding with $\crit(j) = \kappa$ and let $\mathbb{P} \in V_{\lambda}$ be a forcing.
    Suppose $g \subseteq \Lev{\omega}{\lambda}$ is generic over $V$ and $g_0 \in V[g]$ is a $\mathbb{P}$-generic over $V$.
    Set $\lambda_0 = \omega_1^{V[g_0]}$ and let $(\pi, N, \sigma) \in V[g]$ be such that the following hold:
    \begin{enumerate}[(1)]
        \item $N$ is a transitive subset of $V_{\chi}[g]$;
        \item $\pi : V_{\chi} \to N$ is an elementary embedding with $\pi(\lambda) = \lambda$ and $\pi(\kappa) \leq \lambda_0$;
        \item $\sigma : N \to j(V_{\chi})$ is an elementary embedding such that $\sigma \circ \pi = j \rest V_{\chi}$;
        \item in $N$, $\lambda_0$ is an inaccessible limit of Woodin cardinals;
        \item for every $\alpha<\lambda_0$, the restriction of $\sigma$ to $(V_{\alpha})^N$ is in $V[g_0]$.
    \end{enumerate}
    Then, for any $h \subseteq \Lev{\omega}{\lambda_0}$ generic over $N$ with $\uB^{N[h]} = \uB^{V[g_0]}$, we have
        \[
        \uBp^{N[h]} = \uBp^{V[g_0]} \text{ and } W^{N[h]} = W^{V[g_0]} ~,
        \]
    where $W$ is as in Definition \ref{Chang-over-uBp}.
    If in addition $N(\R_{g_0})$ appears in a countably closed forcing extension of $V[g_0]$ and $N[h] \models |\zeta^{N[h]}| = \aleph_1$, we also have
        \[
        (\zeta^{\omega})^{N[h]} = (\zeta^{\omega})^{V[g_0]} ~,
        \]
    for $\zeta$ as in Definition \ref{Chang-over-uBp}.
\end{lemma}

\begin{proof}
    That $\uBp^{N[h]} = \uBp^{V[g_0]}$ is proved in Lemma 10.3 of \cite{MuellerSargsyan2025}, and $W^{N[h]} = W^{V[g_0]}$ follows by the same proof.
    It immediately follows that $\zeta^{N[h]} = \zeta^{V[g_0]}$.
    For remaining claim first notice that $(\zeta^{\omega})^{N[h]} \subseteq N(\R_{g_0})$, and hence, $(\zeta^{\omega})^{N[h]} \subseteq (\zeta ^{\omega})^{V[g_0]}$.
    We finish by showing that also the other inclusion holds.
    Take any bijection $f : \lambda_0 \to \zeta^{N[h]}$ in $N$ and simply note that, for each $s \in (\zeta^{\omega})^{V[g_0]}$, its preimage $f^{-1}[s]$ can be coded as a real in $\R_{g_0}$.
    Since $\R_{g_0} \subseteq N[h]$, we have $(\zeta^{\omega})^{V[g_0]} \subseteq N[h]$, and we are done.
\end{proof}

Next, we generalize Lemma 10.4 of \cite{MuellerSargsyan2025}.
The main difference between our approach here and the proof of Lemma 10.4 in \cite{MuellerSargsyan2025}, is that the $\omega_1$-genericity iteration we will consider is generic for an appropriate forcing.

\begin{lemma}
    Suppose there is a proper class of Woodin cardinals, $\kappa$ is a supercompact cardinal and $\lambda < \lambda' < \chi$ are three inaccessible limits of Woodin cardinals above $\kappa$.
    Let $g \subseteq \Lev{\omega}{\lambda}$ be generic over $V$, and let $C$ be the Chang-over-uBp model of $V[g]$.
    Then,
        \[
        \wp(\R)^{C} = \uB_g ~.
        \]
\end{lemma}

\begin{proof}
    We start by constructing an $\omega_1$-genericity iteration (in the sense of Definition 10.2 of \cite{MuellerSargsyan2025}), that is generic over $V[g]$ for a countably closed forcing.
    Fix a $\chi$-supercompactness embedding $j : V \to M$ and a strictly increasing sequence $\langle \eta_{\alpha} \mid \alpha < \lambda \rangle$ of Woodin cardinals that is above $\kappa$ and unbounded in $\lambda$.
    Consider the following forcing $\mathbb{P} \in V[g]$ consisting of initial segments of $j$-realized $\omega_1$-genericity iterations: $p \in \mathbb{P}$ iff $p = \langle M^p_{\alpha}, \mathcal{T}^p_{\alpha}, \sigma^p_{\alpha} \mid \alpha < \gamma_p\rangle$ is such that
    \begin{enumerate}[(P1)]
        \item $\gamma_p \in (\omega_1)^{V[g]}$ ($=\lambda$),
        \item $M^p_0 = V_{\chi}$ and $\sigma^p_0 = j \rest V_{\chi}$,
        \item $\mathcal{T}^p_{\alpha}$ is a nice iteration tree of length $\omega + 1$ on $M^p_{\alpha}$,
        \item $M^p_{\alpha+1}$ is the last model of $\mathcal{T}^p_{\alpha}$ whenever $\alpha +1 < \gamma_p$,
        \item $M^p_{\alpha}$ is the direct limit of $\langle M_{\beta},\pi_{\beta,\beta'}^p \mid \beta \leq \beta' < \alpha \rangle$ whenever $\alpha$ is a limit ordinal, where $\pi_{\beta,\beta'}^p$ is the iteration embedding of $\langle \mathcal{T}_{\xi}^p \mid \xi \in [\beta,\beta') \rangle$,
        \item $\sigma^p_{\alpha} : M^p_{\alpha} \to j(V_{\chi})$ is an elementary embedding such that $\sigma^p_{\alpha} \circ \pi_{\alpha',\alpha}^p = \sigma^p_{\alpha'}$ holds for all $\alpha' < \alpha$,
        \item $\mathcal{T}^p_{\alpha}$ is above $\pi^p_{0,\alpha}(\eta_{\alpha})$ and below $\pi^p_{0,\alpha}(\eta_{\alpha +1})$,
    \end{enumerate}
    lastly, to guarantee that $|\mathbb{P}|^{V[g]} < \lambda'$, we fix some well-ordering $w$ of $\wp(j(V_{\chi}))^{V[g]}$ and we add the following requirement:
    \begin{enumerate}[(P1),resume]
        \item $\sigma^p_{\alpha}$ is such that ${\sigma^p_{\alpha}}'' M^p_{\alpha}$ is the $w$-least member of $\{\sigma''M^p_{\alpha} \mid \sigma \text{ satisfies (P6)}\}$.
    \end{enumerate}
    Fix $k \subseteq \mathbb{P}$ generic over $V[g]$.
    Then,
    \begin{itemize}
        \item let $\langle M_{\alpha},\mathcal{T}_{\alpha},\sigma_{\alpha} \mid \alpha < \lambda \rangle$ be $\bigcup k$,
        \item let $\langle \pi_{\alpha,\alpha'} : M_{\alpha} \to M_{\alpha'} \mid \alpha \leq \alpha'  < \lambda \rangle$ be the corresponding iteration maps,
        \item let $M_{\lambda}$ be the direct limit,
        \item let $\langle \pi_{\alpha,\lambda} : M_{\alpha} \to M_{\lambda} \mid \alpha < \lambda \rangle$ be the direct limit maps, and
        \item let $\sigma_{\lambda} : M_{\lambda} \to j(V_{\chi})$ be such that $\sigma_{\alpha} = \sigma_{\lambda} \circ \pi_{\alpha,\lambda}$ for all $\alpha<\lambda$.
    \end{itemize}
    Note that $\pi_{0,\lambda}(\kappa,\lambda) = (\kappa,\lambda)$.
    It follows from the proof of Lemma 3.1.5 of \cite{LarsonST}, that there is an $M_{\lambda}$-generic $h \subseteq \Lev{\omega}{\lambda}$ in a forcing extension of $V[g][k]$ by some forcing in $V_{\lambda'}[g][k]$ such that $\R^{M_{\lambda}[h]} = \R^{V[g]}$.
    Then, by Lemma 10.1 of \cite{MuellerSargsyan2025}, we have that $\uB^{M_{\lambda}[h]} = \uB^{V[g]}$.\footnote{Though Lemma 10.1 of \cite{MuellerSargsyan2025} assumes that $M_{\lambda}[h]$ is in an extension of $V[g]$ by a countably closed forcing, the same proof still works if one only assumes $M_{\lambda}(\R_g)$ is in said extension.}
    Notice also that $(\pi_{0,\lambda},M_{\lambda},\sigma_{\lambda})$ satisfy the clauses (1)-(5) of Lemma \ref{resurrection}.
    By applying Lemma \ref{uBp-card} to $V[g]$, we get $V[g] \models |\zeta| = \aleph_1$, and thus $M_{\lambda}[h] \models |\zeta| = \aleph_1$, by the elementarity of $\pi_{0,\lambda}$ together with the homogeneity of $\Lev{\omega}{\lambda}$.
    Hence, Lemma \ref{resurrection} applies and we have
        \[
        (W,\zeta^{\omega})^{M_{\lambda}[h]} = (W,\zeta^{\omega})^{V[g]}~.
        \]
    In particular, the Chang-over-uBp model of $M_{\lambda}[h]$ is $C$.
    
    Suppose now towards contradiction that there is some $A \in \wp(\R)^C \setminus \uB_g$.
    Setting $(W_g,\zeta_g) = (W,\zeta)^{V[g]}$, there is an $\omega$-sequence $s \in (\zeta_g^{\omega})^{V[g]}$ and some $B \in \uB_g$ such that $A \in \OD_{\{s,B,W_g\}}^C$.
    We may take $A$ to be the minimal member of $\OD_{\{s,B,W_g\}}^C$ that is not in $\uB_g$.
    So, in particular, we can pick an $A$ that is definable from $\{s,B,W_g\}$ in $C$ by some formula $\varphi$: 
        \[
        x \in A \iff C \models \varphi(x,s,B,W_g) ~.
        \]
    Let $\bar{\mu}$ be a homogeneity system for $B$ in $M_{\lambda}[h]$.
    We have $s,\bar\mu \in M_{\lambda}(\R_g)$, and thus, there are $\alpha,\beta<\lambda$ and $t,\bar\nu \in M_{\alpha}[h \rest \pi_{0,{\alpha}}(\eta_{\beta})]$ such that $\pi_{\alpha,\lambda}[t] = s$ and $\pi_{\alpha,\lambda}[\bar\nu]=\bar\mu$.
    By taking $\alpha$ sufficiently large, we may assume $\alpha > \beta$ and
        \[
        \langle M_{\xi},\mathcal{T}_{\xi},\sigma_{\xi} \mid \xi < \alpha \rangle\Vdash_{\mathbb{P}}^{V[g]} \dot\pi_{\alpha,\lambda}[
        t] = s ~\wedge~ S_{\dot\pi_{\alpha,\lambda}[\bar\nu] ,\dot{M_{\lambda}}} \cap \R_g = B ~, \tag{$\star$}
        \]
    where $\dot\pi_{\alpha,\lambda}$ and $\dot{M_{\lambda}}$ are $\mathbb{P}$-names for $\pi_{\alpha,\lambda}$ and $M_{\lambda}$ derived from the canonical name for the $\mathbb{P}$-generic.
    Setting $h' = h \rest (\pi_{0,{\alpha}}(\eta_{\alpha}) + 1)$ and $\mathbb{Q} = \Lev{\omega}{\lambda}/h'$ $(\cong \Col{\omega}{\pi_{0,{\alpha}}(\eta_{\alpha+1})} * \Lev{\omega}{\lambda})$, let $\dot{C},\dot{W}, \dot{B} \in M_{\alpha}[h']$ be $\mathbb{Q}$-names such that
        \begin{itemize}
            \item $\dot{C}$ is a name for the Chang-over-uBp model of the $\mathbb{Q}$-extension of  $M_{\alpha}[h']$,
            \item $\dot{W}$ is a name for $W$ as in Definition \ref{Chang-over-uBp} computed in the $\mathbb{Q}$-extension of $M_{\alpha}[h']$, and 
            \item $\dot{B}$ is a name for $S_{\bar\nu}$ computed in the $\mathbb{Q}$-extension of $M_{\alpha}[h']$.
        \end{itemize}
    Then, setting $\mathbb{Q}_0 = \Col{\omega}{\pi_{0,{\alpha}}(\eta_{\alpha+1})}$ let $\tau \in M_{\alpha}[h']$ be the set of all $(p,\dot{x})$ with $p \in \mathbb{Q}_0$, $\dot{x}$ a standard $\mathbb{Q}_0$-name for a real, and such that
        \[
        p \Vdash_{\mathbb{Q}_0}^{M_{\alpha}[h']} \text{ `` }1 \Vdash_{\Lev{\omega}{\lambda}} \dot C \models \varphi(\dot{x},t,\dot{B},\dot{W})
        \text{ ''}
        \]
    where we view $\dot C, \dot B, \dot W$ as $\mathbb{Q}_0$-names for $\Lev{\omega}{\lambda}$-names.
    Setting $N = (V_{\eta_{\alpha +2}})^{M_{\alpha}}$ and $\sigma = \sigma_{\alpha} \rest N$, let $\Sigma \in M[g]$ be the set of all $\mathcal{T} \in M[g]$ such that
    \begin{itemize}
        \item $\mathcal{T}$ is a nice iteration tree of length $\omega+1$ on $N$,
        \item $\mathcal{T}$ is above $\pi_{0,\alpha}(\eta_{\alpha})$ and below $\pi_{0,\alpha}(\eta_{\alpha+1})$, and
        \item the final model $\mathcal{M}^{\sigma\mathcal{T}}_{\omega}$ of the copy tree $\sigma\mathcal{T}$ on $M$ is well-founded.
    \end{itemize}
    By Windszus' Lemma (see Lemma 1.1. of \cite{Steel2007}), $\Sigma$ is $j(\eta_{\alpha})$-homogeneously Suslin in $M[g]$.
    By Lemma \ref{uBg-supercompact} and Lemma \ref{hom-above-sc}, $\Sigma$ is universally Baire in $V[g]$.
    To arrive at the desired contradiction, it suffices to see that $A \in L(\R_g, \Sigma)$, and indeed we can compute $A$ in $L(\R_g, \Sigma)$ as follows: $x \in A$ iff there is $\mathcal{T} \in \Sigma$ and an $\mathcal{M}^{\mathcal{T}}_{\omega}$-generic $h'' \subseteq \Col{\omega}{i^{\mathcal{T}}_{0,\omega} \circ \pi_{0,\alpha}(\eta_{\alpha+1})}$ such that $x \in i^{\mathcal{T}}_{0,\omega}(\tau)^{h''}$.
    To see that this really defines $A$, let $p \in \mathbb{P}$ be the condition induced by $\langle \mathcal{T}_{\xi} \mid \xi < \alpha \rangle \frown \langle \mathcal{T} \rangle$, pick a $V[g]$-generic $k \subseteq \mathbb{P}$ with $p \in k$, and recall $(\star)$ as well as the definition of $\tau$.
\end{proof}

We can now proceed as in the proof of Theorem 1.19 of \cite{MuellerSargsyan2025} to get a weak version of Sealing for the Chang-over-uBp model (see also Theorem \ref{uBp-weak-sealing} and the discussion that follows it).
The key observation is that, by Lemma \ref{resurrection}, the necessary analogue of Lemma \ref{dm-seq} holds for the Chang-over-uBp model.

Below, we write $C_g$ for the Chang-over-uBp model of $V[g]$, and as before, we call two consecutive generics $g,h$ far apart if $\uB_g$ is countable in $V[g*h]$.
\begin{definition}
    $\mathsf{Weak~Sealing~for~Chang\text{-}over\text{-}uBp}$ says that, for each pair of consecutive generics $g,h$ that are far apart, we have
    \begin{enumerate}[(i)]
        \item $C_g \models \AD^+$,
        \item $\wp(\R)^{C_g} = \uB_g$,
        \item there is an elementary embedding $j_{g,h} : C_g \to C_{g * h}$ such that $j_{g,h}(A) = A_{g * h}$ for every $A \in \uB_g$.
    \end{enumerate}
\end{definition}

\begin{theorem}\label{Chang-weak-sealing}
    Suppose that there is a proper class of inaccessible cardinals that are limits of Woodin cardinals and $\kappa$ is a supercompact cardinal.
    Then,
        \[
        V^{\Col{\omega}{2^{\kappa}}} \models \mathsf{Weak~Sealing~for~Chang\text{-}over\text{-}uBp} ~.
        \]
\end{theorem}

\begin{remark}
    By Poveda's result, $\Sealing$ already holds in $V$.
    Thus, we can apply Lemma \ref{uBp-card} in $\Lev{\omega}{\kappa}$-extension of $V$, and hence to the models $M_0[k \rest i_0(\kappa)],M_1[k]$ from Lemma \ref{dm-seq}.
    This lets us apply Lemma \ref{resurrection}.
\end{remark}

%% file: 41_seals.tex
Recall the definition of $\mathcal{M}_{\uBp}$ at the beginning of Section \ref{chang}.
Similarly, we define, for any $\mathcal{A} \subseteq \wp(\wp(\R))$,
        \[
        \mathcal{M_A} = \bigcup \{ M \mid M \text{ is transitive and } \exists A,B,C  \in \mathcal{A} : (M,\in) \cong (A , B)/C\}~.
        \]
Then define, for a function $J \in L(\uB)$,
    \[
    \mathcal{A}_J = \wp(\wp(\R)) \cap \HOD_{\dom(J) \cup \{J\}}^{L(\uB)} ~ \text{ and } ~ \mathcal{N}_J = \mathcal{M}_{\mathcal{A}_J} ~.
    \]
A major part of this section is dedicated to showing that, for certain transitive models $Q$ with an elementary embedding $\sigma : Q \to \mathcal{M}_{\uBp}$, we have $Q = \mathcal{N}_J$ where $J = \sigma \rest \wp(\R)^Q$.
More precisely, starting from an appropriate elementary embedding $j : M_0 \to M_1$ between two $\ZFC$-models, we consider ultrapowers of the form $\pi : (\mathcal{M}_{\uBp})^{M_0} \to Q$ derived from $j \rest \uB^{M_0}$ with $\sigma : Q \to (\mathcal{M}_{\uBp})^{M_1}$ the associated factor embedding, and we shall see that $Q = (\mathcal{N}_J)^{M_1}$ where $J = \sigma \rest \wp(\R)^Q$.
The key point is that, in the case $Q = \Ult((\mathcal{M}_{\uBp})^{M_0}, j \rest \uB^{M_0})$, the associated factor $\sigma$ is the identity on $\wp(\R)^Q$ and hence, for $J = \sigma \rest \wp(\R)^Q$, the model $\mathcal{N}_J$ is an initial segment of $\HOD_{\Omega}^{L(\Gamma)}$,
where $\Omega = \wp(\R)^Q$ and $\Gamma = \uB^{M_1}$ (see Lemma \ref{R-ult-PPR}).
We start by considering the relevant ultrapowers in an abstract setting.

\subsection{A comparison lemma for real-generated ultrapowers}\label{seals}

Given a generic $g$, and assuming a proper class of Woodin cardinals, the map $J_g : \uB \to \uB_g$, $J_g(A) = A_g$, can be understood as an extender with reals in $\R_g$ as generators.
The following definition abstracts the relevant properties.

\begin{definition}\label{R-extender}
    Suppose $R$ is a set of reals. 
    A function $J \subseteq \wp(R) \times \wp(R)$ is a \emph{real-extender with support $R$}, or simply an \emph{$R$-extender}, iff it satisfies the following conditions:
    \begin{enumerate}[(i)]
        \item $J$ is a Boolean embedding of $\dom(J)$ into $\wp(R)$;
        \item $J$ is the identity on singletons;
        \item $J$ respects images and preimages under recursive functions;\footnote{Here a function $f$ is called recursive if there is a uniform way to compute $f(x)$ from $x$.}
        \item $J$ maps graphs of functions to graphs of functions, i.e., setting $D = \bigcup \dom(J)$, if $f : D \to D$ is a function with $\{\langle x,y \rangle \mid f(x) = y\} \in \dom(J)$, then there is a function $g : R \to R$ such that
            \[
            J(\{\langle x,y \rangle \mid f(x) = y\}) = \{ \langle x,y \rangle \mid g(x) = y\} ~;
            \]
        \item $J$ respects $\omega$-intersections, i.e. 
            \[ J(\medcap_{\omega}A) = \medcap_{\omega} J(A) \text{ , where }\medcap_{\omega} A = \{x \mid \forall n : \langle n , x \rangle \in A \} ~.
            \]
    \end{enumerate}
    We call $R$ the support of $J$ and we denote it by $\sprt(J)$.
\end{definition}

In later sections we often want to consider a model $M$ equipped with an extender $J$ as above and such that $\dom(J) = \wp(\R)^M$.
For such pairs $(M,J)$, we want to make sense of $\Ult(M,J)$, the ultrapower of $M$ by $J$.
We shall restrict ourselves to pairs $(M,J)$ as in the following definition.

\begin{definition}\label{real-ext-pair}
    A \emph{real-extender pair} is a pair $(M,J)$ such that $\omega^M = \omega$, 
        \[
        M \models \ZF^- + \text{``$\R$ exists''} + (\R,V)\text{-Uniformization}
        \]
    and $J$ is an $R$-extender for some $R \subseteq \R$ and such that $\dom(J) = \wp(\R) \cap M$.
\end{definition}

For a finite sequence of reals $x = (x_0,\dots, x_{n-1})$, let us write $\tilde{x}$ for its Gödel code $\langle x_0,\dots,x_{n-1} \rangle \in \R$, and, for $A \subseteq \R^{<\omega}$, write $\tilde{A} = \{ \tilde{x} \mid x \in A\}$.
For a partial function $f : \R^n \to \wp(\R)$ let the \emph{coded-graph of $f$} be  
    \[
    \cg(f)= \{\langle \tilde{x},y \rangle \mid y \in f(x)\} ~.
    \]
For a set of reals $B$ and a real $x$, let $B \rest x = \{y \mid \langle x,y \rangle \in B\}$.

\begin{definition}
    Suppose $(M,J)$ is a real-extender pair with $\sprt(J) = R$.
    For $x \in R^{<\omega}$, \emph{the $x$-ultrapower of $(M,J)$} is the pair $(\Ult_x(M,J), J_x)$, where $\Ult_x(M,J)$ is the ultrapower of $M$ by the ultrafilter
        \[
        U_x = \{A \mid \tilde{x} \in J(\tilde{A})\}
        \]
    and $J_x$ with $\dom(J_x) = \wp(\R)^{ \Ult_x(M,J)}$ is given by
        \[
        J_x([f]_{U_x}) = J(\cg(f)) \rest \tilde{x} ~.
        \]
    If the choice of $J$ is clear from context, we sometimes write $M_x$ for $\Ult_x(M,J)$.
\end{definition}

\begin{remark}
    To see that $J_x$ is well-defined note that, for $f \sim_{U_x} g$, $\tilde{x}$ is not in the left projection of $J(\cg(f) \setminus \cg(g))$, and hence
    \[
    J(\cg(f)) \rest \tilde{x} \setminus J(\cg(g))\rest\tilde{x} = J(\cg(f) \setminus \cg(g))\rest\tilde{x} = \emptyset ~.
    \]
\end{remark}

Below we list some basic facts about real-extender pairs.
The proofs are straight-forward, and hence we omit them.
For ease of notation, we always assume that the well-founded part of a model has been transitivized.

\begin{lemma}\label{x-ult-lemma}
    Suppose $(M,J)$ is a real-extender pair with $\sprt(J) = R$, $x,y \in R$ and $s \in R^{< \omega}$. Then, all of the following are true:
    \begin{enumerate}[1.]
        \item
        \L{}os' theorem holds for $M_s$, and thus we have an elementary embedding $\pi_s^{(M,J)} : M \to M_s$ such that $[f]_{U_s} = \pi_s^{(M,J)}(f)([\id]_{U_s})$ and $J_s \circ \pi_s^{(M,J)} = J$;
        \item
        $\omega^{M_s} = \omega$, and thus $[\id]_{U_s} = s$;
        \item
        $(M_s,J_s)$ is a real-extender pair with $\sprt(J_s) = R$;
        \item
        \begin{enumerate}
            \item $\Ult_x(\Ult_s(M,J),J_s) = \Ult_{s \frown (x)}(M,J)$,
            \item $(J_s)_x = J_{s \frown (x)}$, and
            \item $\pi_{s \frown (x)}^{(M,J)} = \pi_x^{(M_s,J_s)} \circ \pi_s^{(M,J)}$;
        \end{enumerate} 
        \item 
        \begin{enumerate}
            \item $\Ult_{(x,y)}(M,J) = \Ult_{(y,x)}(M,J)$,
            \item $J_{(x,y)} = J_{(y,x)}$, and
            \item $\pi_{(x,y)}^{(M,J)} = \pi_{(y,x)}^{(M,J)}$;
        \end{enumerate}
        \item
        if $x \in M$, we have $(M_x,J_x) = (M,J)$ and $\pi_x^{(M,J)} = \id$.
    \end{enumerate}
\end{lemma}

In light of the above lemma, given a real-extender pair $(M,J)$ with $\sprt(J) = R$ and some $a \in [R]^{<\omega}$, we define $(M_a,J_a) = (M_s,J_s)$ for any $s \in R^{|a|}$ such that $a = \{s(i) \mid i<|s|\}$.
Furthermore, for $a \subseteq b \in [R]^{< \omega}$, we define $\pi_{a,b}^{(M,J)} = \pi_{t}^{(M_s,J_s)}$ for any $s,t \in R^{< \omega}$ such that $a = \{s(i) \mid i < |s|\}$ and $b = \{t(i) \mid i < |t|\}$.

\begin{definition}\label{R-ult-def}
Suppose $(M,J)$ is a real-extender pair with $\sprt(J) = R$ and $A$ is any subset of $R$.
Then, the \emph{$A$-ultrapower of $(M,J)$} is $(M_A,J_A)$, where $M_A$ is the direct limit of
    \[
    \langle \pi_{a,b}^{(M,J)} : M_a \to M_b \mid a \subseteq b \in [A]^{< \omega} \rangle
    \]
and $J_A$ is the function with $\dom(J_A) = \wp(\R) \cap M_A$ given by 
    \[
    J_A(\pi_{a,A}^{(M,J)}(X)) = J_a(X)
    \]
with $\pi_{a,A}^{(M,J)} : M_a \to M_A$ the direct limit map.
If $A = R$ we write $\Ult(M,J)$ for $M_A$, and we call $\Ult(M,J)$ the \emph{ultrapower of $M$ by $J$}.
\end{definition}

\begin{remark}
Note that we have a natural map $\pi^{(M,J)}_{A,B} : M_A \to M_B$ whenever $A \subseteq B \subseteq R$, given by
    \[
    \pi^{(M,J)}_{A,B}(\pi^{(M,J)}_{a,A}(x)) = \pi^{(M,J)}_{a,B}(x)~.
    \]
\end{remark}

It follows easily from Lemma \ref{x-ult-lemma} that $J_A$ as above is well-defined.
Moreover, standard arguments give the following corollary.

\begin{corollary}
    Suppose $(M,J)$ is a real-extender pair with $\sprt(J) = R$.
    \begin{enumerate}[1.]
        \item 
        $\pi^{(M,J)}_{\emptyset,R}\rest \wp(\R)^M = J$.
        \item 
        For every $A \subseteq R$, the $A$-ultrapower $(M_A,J_A)$ is a real-extender pair with $\sprt(J_A) = R$.
        \item
        For all $A, B \in \wp(R)$, the $B$-ultrapower of $(M_A,J_A)$ is $(M_{A \cup B},J_{A \cup B})$ and $\pi_{\emptyset,B}^{(M_A,J_A)} = \pi^{(M,J)}_{A, A \cup B}$. 
    \end{enumerate}
\end{corollary}

We derive extenders from elementary embeddings in the usual fashion.

\begin{lemma}\label{realizations}
Suppose $M,N$ are models with $\omega^M = \omega^N = \omega$ that satisfy
    \[
    \ZF^- + \text{``$\R$ exists''} + (\R,V)\text{-Uniformization}
    \]
and $j : M \to N$ is an elementary embedding.
Set $J = j \rest (\wp(\R) \cap M)$.
Then, $(M,J)$ is a real-extender pair and, for each $X \subseteq \R \cap N$, there is an elementary embedding $\sigma_X : M_X \to N$ such that $\sigma_X \circ \pi_{\emptyset,X} = j$ and $\sigma_X \rest (\wp(\R) \cap M_X)= J_X$.
\end{lemma}

The next lemma shows that, for any real-extender pair $(M,J)$, the range of $J$ is Wadge-cofinal in $\wp(\R) \cap \Ult(M,J)$.

\begin{lemma}
Suppose $(M,J)$ is a real-extender pair with $\sprt(J) = \R$.
Then,
    \[
    \wp(\R) \cap M_{\R} = \{X \in \wp(\R) \mid \exists Y \in \dom(J) : X \leq J(Y)\} ~,
    \]
where $\leq$ denotes the Wadge order.
\end{lemma}

\begin{proof}
First, note that $\range(J) \subseteq M_{\R}$, since $J = J_{\R} \circ \pi_{\emptyset,\R}$ and $J_{\R}$ is the identity with domain $\wp(\R)$.
It remains to show that $J[\wp(\R \cap M)]$ is Wadge-cofinal in $\wp(\R) \cap M_{\R}$.
To see this, fix $s \in \R^{< \omega}$ and $f : \R^{|s|} \to \wp(\R) \cap M$ in $M$.
Set $C = \cg(f)$ and note that $M_s \models [f]_s \leq \pi_s(C)$, by \L{}os.
Hence, $M_{\R} \models \pi_{s',\R}([f]_s) \leq \pi_{\emptyset,\R}(C)$, where $s' = \{s(i) \mid i < |s|\}$.
Since $J = \pi_{\emptyset,\R} \rest (\wp(\R) \cap M)$ and Wadge reducibility is absolute to $M_{\R}$, we are done.
\end{proof}

The main result of this subsection is the following lemma.
Its proof adapts ideas from the Comparison Lemma for mice (see \cite{Steel2024}; see also \cite{Steel2010}).

\begin{lemma}[DC]\label{comparison}
Suppose $(M,I)$ and $(N,J)$ are two real-extender pairs with $\sprt(I) = \sprt(J) = \R$ such that $(M \cup N) \cap \wp(\R)$ is countable.
If $I,J$ are such that
    \[
    \range(I) \subseteq \{X \in \wp(\R) \mid \exists Y \in \dom(J) : X \leq J(Y)\} ~,
    \]
then, there is a countable $B \subseteq \R$ such that $I_B = J_B \rest \dom(I_B)$.
\end{lemma}

\begin{proof}
Let $\lambda$ be sufficiently large and take a countable, transitive hull $\sigma : H \to V_{\lambda}$ such that $(M,I)$, $(N,J)$ and all sets of reals in $M \cup N$ are in $\range(\sigma)$.
Set $B = \R \cap H$.
We claim that $B$ is the desired set of reals.
Let $(\bar{M}, \bar{I}) = \sigma^{-1}(M,I)$ and $(\bar{N}, \bar{J}) = \sigma^{-1}(N,J)$.
Note that $\bar{M}_B \cap \wp(\R)$ is a subset of $\bar{N}_B \cap \wp(\R)$, by the previous lemma.
Further note that $\bar{M}_B \cap \wp(\R) = M_B \cap \wp(\R)$ since $\wp(\R) \cap M \subseteq H$, and similarly $\bar{N}_B \cap \wp(\R) = N_B \cap \wp(\R)$ since $\wp(\R) \cap N \subseteq H$.
The same is true if we replace $B$ by any $s \in [B]^{<\omega}$.
Now, consider any $X \in \dom(I_B)$.
Let $s \in [B]^{<\omega}$ and $X' \in M_s$ such that $\pi^{(M,I)}_{s,B}(X') = X$, and note that also $\pi^{(\bar{M},\bar{I})}_{s,B}(X') = X$.
Then, we have
    \[
    I_B(X) = \pi_{s,\R}^{(M,I)}(X') = \sigma \circ \pi^{(\bar{M},\bar{I})}_{s,B}(X') = \sigma(X) ~,
    \]
and the same works for $J_B$.
\end{proof}

\begin{remark}
It is not hard to see that the converse of the above theorem is also true.
Moreover, there is a countable $B \subseteq \R$ such that $I_B = J_B$ if and only if
    \[
    \{X \mid \exists Y : X \leq I(Y)\} = \{X \mid \exists Y: X \leq J(Y)\} ~.
    \]
\end{remark}

%% file: 42_coh-seq.tex
\subsection{Prescient sequences}\label{pres-seq}

For the remainder of this section, we work with certain sequences of consecutive elementary embeddings that we call \emph{prescient sequences}.
The models of these prescient sequences will be of the following form.

\begin{definition}
    Suppose $R$ is a set of reals, $J$ is an $R$-extender and $\Gamma \subseteq \wp(R)$ is such that $J \in L(\Gamma)$.
    Let  $X = \dom(J) \cup \{J\}$.
    The \emph{uBp-model of $(J,\Gamma)$} is
            \[
            \mathcal{N}_J^{\Gamma} = (\HOD_X)^{L(\Gamma)} ~.
            \]
\end{definition}

\begin{remark}
    Given $g$ and $J_g$ as in Definition \ref{def-uBp}, assuming $L(\uBp) \cap \wp(\R) = \uB$, we have
        \[
        \wp(\R) \cap \mathcal{N}_{J_g}^{\uB_g} = \uB \text{ and } \wp(\wp(\R)) \cap \mathcal{N}_{J_g}^{\uB_g} = \uBp ~.
        \]
\end{remark}

\begin{definition}\label{coh-seq}
Suppose $m$ is a natural number. A \emph{prescient sequence of uBp-models} of length $m+2$ is a sequence
    \[
    \mathcal{N}_0 \xrightarrow{j_0} \mathcal{N}_1 \xrightarrow{j_1} ... \xrightarrow{j_m} \mathcal{N}_{m+1}
    \]
such that the following hold:
    \begin{enumerate}[(i)]
        \item each $\mathcal{N}_i$ is a transitive proper class model of $\ZF + \Theta_{\text{reg}}$;
        \item each $j_i : \mathcal{N}_i \to \mathcal{N}_{i+1}$ is an elementary embedding;
    \end{enumerate}
    setting $\R_i = \R^{\mathcal{N}_1}$, $\Gamma_i = \wp(\R)^{\mathcal{N}_i}$ and $J_i = j_i \rest \Gamma_i$,
    \begin{enumerate}[resume*]
        \item $J_i$ is countable in $\mathcal{N}_{i+1}$ and $\mathcal{N}_i = \mathcal{N}_{J_i}^{\Gamma_{i+1}}$, for $i \leq m$;
        \item for each $\in$-formula $\varphi$ and for every $a \in \Ord^{<\omega}$,
            \[
            L(\Gamma_{i+1}) \models \varphi(J_i,a) \iff L(\Gamma_{i+2}) \models \varphi(J_{i+1},j_i(a)) ~,
            \]
        for $i<m$.
    \end{enumerate}
\end{definition}

\begin{remark}
    Recall the definition of $\SVC(\wp(\R))$ (Definition \ref{choice-modX}) and notice that $\mathcal{N}_i \models \SVC(\wp(R))$.
    Hence, Fact \ref{lifting-choice} applies and
        \[
        \mathcal{N}_i \models \ZF + \Treg + \DC + (\R,V)\text{-uniformization}
        \]
    Thus, since $\dom(J_i) = \wp(\R)^{\mathcal{N}_i}$, each $(\mathcal{N}_i,J_i)$ is a real-extender pair (Definition \ref{real-ext-pair}).
\end{remark}

Definition \ref{coh-seq} is an abstraction of the scenario described in Proposition \ref{ms-to-cs}.
All instances of prescient sequences that we consider in later sections are derived as in that proposition.

\begin{proposition}\label{ms-to-cs}
    Suppose there is a proper class of Woodin cardinals, $m$ is a natural number, $j$ is an elementary embedding of $V$ into an inner model, and $j$ is definable from parameters.
    Let $\kappa = \crit(j)$ and $g \subseteq \Col{\omega}{<j^{m+2}(\kappa)}$ be a generic over $V$.
    Set
        \begin{alignat*}{3}
            &g_i = g \rest j^i(\kappa)~, & \qquad & M_i = j^i(V)~, & \qquad & \Gamma_i = (\Gamma^{\infty})^{M_i[g_i]} ~, \\
            &J_i = j_i^+ \rest \Gamma_i~, & & \mathcal{N}_i = \mathcal{N}_{J_i}^{\Gamma_{i+1}}~, & & j_i = j_i^+ \rest \mathcal{N}_i ~,
        \end{alignat*}
    where $j_i^+ : M_i[g_i] \to M_{i+1}[g_{i+1}]$ is the lift-up of the elementary embedding $j^i(j)$.
    Suppose $\wp(\R)^{\mathcal{N}_0} = \Gamma_0$ and $\mathcal{N}_0 \models \Treg$.
    Then,
        \[
        \mathcal{N}_0 \xrightarrow{j_0} \mathcal{N}_1 \xrightarrow{j_1} ... \xrightarrow
        {j_m} \mathcal{N}_{m+1}
        \]
    is a prescient sequence of uBp-models.
\end{proposition}

\begin{proof}
    Note that Lemma \ref{uBg-measurable} applies, and thus 
        \[
        \Gamma_i = \uB^{M_i[g_i]} = \uB^{M_{i+1}[g_i]} ~.
        \]
    By Corollary \ref{ee-is-se}, $j_i^+ \rest \Gamma_i$ is the canonical map from $\uB^{M_{i+1}[g_i]}$ to $\uB^{M_{i+1}[g_{i+1}]}$.
    It follows that $J_i$ is a countable set in $M_{i+1}[g_{i+1}]$ and can be coded as an element of $\Gamma_{i+1}$.
    The rest of Definition \ref{coh-seq} follows from the homogeneity of the Levy collapse.
\end{proof}

\begin{remark}
    We call $\mathcal{N}_* = (\mathcal{N}_0 \xrightarrow{j_0} \mathcal{N}_1 \xrightarrow{j_1} ... \xrightarrow{j_m} \mathcal{N}_{m+1})$ from Proposition \ref{ms-to-cs} the \emph{prescient sequence (of length $m+2$) derived from $j,g$}.
    In this context, we always assume implicitly that $\wp(\R)^{\mathcal{N}_0} = \Gamma_0$ and $\mathcal{N}_0 \models \Treg$, so that $\mathcal{N}_*$ satisfies Definition \ref{coh-seq}.
\end{remark}

Recall that, under $\AD_{\R}$, all sets of reals are ${<}\Theta$-homogeneous.
For the models of a prescient sequence, this can be strengthened as follows:

\begin{lemma}\label{every-set-is-hom}
    Suppose $\mathcal{N}_*$ is a prescient sequence of uBp-models of length $\geq 2$. Then,
        \[
        \mathcal{N}_0 \models \text{``Every set of reals is ${<}\Theta^{\Gamma_1}$-homogeneous''}
        \]
\end{lemma}

\begin{proof}
    Fix a set of reals $A$ in $\mathcal{N}_0$ and some sufficiently large $\alpha < \Theta^{\Gamma_1}$.
    Take a homogeneity system $\bar{\mu}$ for $\R_0 \setminus A$ on an ordinal below $\Theta^{\Gamma_0}$ in $L(\Gamma_0)$ and an $\alpha$-upwards-flipping function $F$ in $L(\Gamma_1)$ such that the measures of $j_0(\bar{\mu})$ are in the domain of $F$.
    By Lemma \ref{existence-of-uw-flipping}, such an upwards flipping function exists.
    Set $\bar{\nu} = (F \circ j_0 (\bar{\mu})) \rest \mathcal{N}_0$.
    Note that $\bar{\nu}$ is definable in $L(\Gamma_1)$ from $\{\bar{\mu},J_0\}$, a member of $\Gamma_0$ and an ordinal, and thus $\bar{\nu} \in \mathcal{N}_0$.
    Also $\bar{\nu} \in \HOD^{L(\Gamma_1)}[g]$ for some Vop\v{e}nka generic $g \in L(\Gamma_1) \cap V_{\Theta^{\Gamma_1}}$ that adds a set coding $J_0$ and all members of $\Gamma_0$.
    Given that $\alpha$ was chosen sufficiently large, we may apply Lemma \ref{uw-flipping-HOD}, and we get
        \[
        A = \R_0 \cap j_0(A) = \R_0 \cap (S_{F \circ j_0(\bar{\mu})})^{L(\Gamma_1)} = \R_0 \cap S_{\bar{\nu},\HOD} ~.
        \]
    Since $\HOD^{L(\Gamma_1)} \subseteq \mathcal{N}_0 \subseteq \HOD^{L(\Gamma_1)}[g]$, we have $(S_{\bar{\nu}})^{\mathcal{N}_0} = A$, by Lemma \ref{wf-small-extension}.
\end{proof}

\begin{remark}
    Notice that the homogeneity system $\bar{\nu}$ is $\{\Gamma_0\}$-complete in $\mathcal{N}_0$, and thus there is a tree $T \in \mathcal{N}_0$ with $p[T]^{\mathcal{N}_0} = A$ and such that $\bar{\nu}$ witnesses that $T$ is homogeneous, by Lemma \ref{hom-to-hom-suslin}.
    Furthermore, for any homogeneity system $\bar{\nu} \in \mathcal{N}_0$ its restriction is already in $\HOD_{\{A,J_0\}}$ for some $A \in \Gamma_1$.
    Since $\HOD_{\{A,J_0\}}$ is a $\ZFC$-model with cofinally many Woodin cardinals below $\Theta^{\Gamma_1}$, if $\bar{\nu}$ is sufficiently complete, we can produce from it absolutely complementing trees (see \cite{Steel2009}).
    It is not hard to see that these trees are still absolutely complementing for $\mathcal{N}_0$.
    Hence, in $\mathcal{N}_0$, every set of reals is also ${<}\Theta^{\Gamma_1}$-universally Baire.
\end{remark}

%% file: 43_factors.tex
\subsection{Factors}

For this subsection, we fix a prescient sequence $\mathcal{N}_*$ of length $4$, with notation $\mathcal{N}_i$, $j_i$, $\R_i$, $\Gamma_i$ and $J_i$, as in Definition \ref{coh-seq}.
Given a sufficiently large limit of Woodin cardinals $\lambda < \Theta^{\Gamma_1}$ in $\mathcal{N}_0$, we want to use genericity iterations as in Lemma \ref{genericity-iteration} to construct an iteration embedding $i : \mathcal{N}_0 \to Q^*$ such that the derived model\footnote{Derived models are certain canonical models of determinacy that are constructed from large cardinals.
For a detailed exposition see \cite{Steel2009}.} over $Q^*$ at $i(\lambda)$ reflects certain truths from $L(\Gamma_3)$.
During the construction of the iteration we will realize the iterates into $\mathcal{N}_2$.
It is not clear whether we can ensure that the final realization embedding $k : Q^* \to \mathcal{N}_2$ is such that $k \circ i = j_0$, but we can ensure that $k \circ i$ and $j_0$ at least agree on sets of reals.
More generally, we can produce such an iteration and a corresponding realization embedding starting from appropriate models $Q$ for which there exist embeddings $\pi : \mathcal{N}_0 \to Q$ and $\sigma : Q \to \mathcal{N}_1$ with $\sigma \circ \pi = j_0$.
The following definition isolates the properties of $(\pi,Q,\sigma)$ that we require.

\begin{definition}\label{factor}
    We say that $(\pi,Q,\sigma)$ is a \emph{good factor} of $\mathcal{N}_*$ if the following hold
    \begin{enumerate}[(i)]
        \item $\pi : \mathcal{N}_0 \to Q$ and $\sigma : Q \to \mathcal{N}_1$ are elementary embeddings with $\sigma \circ \pi = j_0$,
        \item $\pi(\Theta^{\Gamma_1}) = \Theta^{\Gamma_1}$,
        \item $\sigma \rest \wp(\R)^Q \in \mathcal{N}_1$, and
        \item $(V_{\Theta^{\Gamma_1}})^Q$ is countable in $\mathcal{N}_2$.
    \end{enumerate}
\end{definition}

\begin{remark}
    The arguments in this section still apply if we replace the assumption $\pi(\Theta^{\Gamma_1}) = \Theta^{\Gamma_1}$ with the weaker assumption that $\pi"\Theta^{\Gamma_1}$ is cofinal in $\pi(\Theta^{\Gamma_1})$.
    However, $\pi(\Theta^{\Gamma_1}) = \Theta^{\Gamma_1}$ holds in all of our applications in later sections.
\end{remark}

To ensure that a derived model of an iterate of $Q$ will reflect the relevant truths from $L(\Gamma_3)$, we use certain homogeneity systems that inflate the derived model to include a large enough Wadge initial segment of $\Gamma_3$.
The next definition describes these homogeneity systems, although it is formulated as a property of the sets of reals that are Wadge below the projection of such a homogeneity system.
It uses the definition of an $\alpha$-upwards flipping function from Remark \ref{uw-flipping-rem}.

\begin{definition}\label{within-reach}
    For $C \in \Gamma_1$, we say that \emph{$C$ is within reach} of $\mathcal{N}_*$ if there are $C' \geq_{\R_1} C$ and $\bar{\mu} \in L(\Gamma_1)$ such that the following hold:
    \begin{enumerate}[(i)]
        \item $L(\Gamma_1) \models$``$\bar{\mu}$ is a hom. system on an ordinal below $\Theta^{\Gamma_1}$ and $S_{\bar{\mu}} = C'$'';
        \item $j_1 \circ j_0[\oc^{L(\Gamma_1)} \circ \bar{\mu}] \in \mathcal{N}_3$.
        \item for all sufficiently large $\alpha < \Theta^{\Gamma_1}$, for every $\alpha$-upwards-flipping function $F$ in $L(\Gamma_1) \cap V_{\Theta^{\Gamma_1}}$ acting on all measures of $\bar{\mu}$, setting $\bar{\nu} = j_1 \circ j_0[(F \circ \bar{\mu}) \rest \mathcal{N}_0]$, we have
            \[
            S_{\bar{\nu}, \mathcal{N}_2} \cap \R_{3} = \R_{3} \setminus j_2 \circ j_1 (C') ~.
            \]
    \end{enumerate}
\end{definition}

The following lemma produces the aforementioned iteration starting from a good factor of $\mathcal{N}_*$.
Its proof is based on ideas from \cite{Steel2007}.
        
\begin{lemma}\label{dm-capturing}
    Suppose $(\pi,Q,\sigma)$ is a good factor of $\mathcal{N}_*$ and $C \in \Gamma_1$ is within reach for $\mathcal{N}_*$.
    Then, for every $\alpha < \Theta^{\Gamma_1}$, in any forcing extension of $V$ where $\R_3$ is countable, there are elementary embeddings $i : (V_{ \Theta^{\Gamma_1}})^Q \to Q^*$ and $k : Q^* \to (V_{\Theta^{\Gamma_3}})^{\mathcal{N}_2}$, and a generic $h^*$ over $Q^*$ such that
        \begin{enumerate}[(i)]
            \item $\crit(i) > \alpha$,
            \item $k \circ i \rest \wp(\R)^Q = j_1 \circ \sigma \rest \wp(\R)^Q$, and
            \item $h^*$ is a generic for the Levy collapse at a limit of Woodin cardinals in $Q^*$ such that, for the derived model $D$ associated to $h^*$, we have 
                \[
                \R^D = \R_3 \text{ and } j_2 \circ j_1 (C) \in D \subseteq L(\Gamma_3) ~.
                \]
        \end{enumerate}
\end{lemma}

\begin{proof}
    Fix $\alpha$ and $C$.
    Let $\bar{\mu} \in L(\Gamma_1)$ witness that $C$ is within reach.
    By increasing $\alpha$ if necessary, we may assume that there is some $A \subseteq \alpha$ in $L(\Gamma_1)$ such that $A$ codes $j_0 \rest \Theta^{\Gamma_0}$, $\Gamma_0$ and every member of $\Gamma_0$, and that $\alpha > \sup (\oc^{L(\Gamma_1)} \circ \bar{\mu})$.\footnote{$\oc$ is the ordinal coding function defined in Section \ref{flip-fun}.}
    Let $\lambda > \alpha$ be a limit member of the Solovay sequence of $L(\Gamma_1)$.
    Then, $\lambda$ is a limit of Woodin cardinals in $\HOD^{L(\Gamma_1)}$.
    Let $F$ be a $\lambda$-upwards-flipping function in $L(\Gamma_1)$ with all the measures of $\bar{\mu}$ in the domain of $F$.
    The diagram below depicts the set-up in $\mathcal{N}_0$.
    However, note that not $\bar{\mu}$ but only its measures are in $\mathcal{N}_0$.

\begin{figure}[!ht]
\centering
\resizebox{0.15\textwidth}{!}{
\begin{circuitikz}
\tikzstyle{every node}=[font=\fontsize{14.2pt}{18.5pt}\selectfont]
\draw (5.875,10.25) to[short] (5.875,5.625);
\node [font=\fontsize{14.2pt}{23.7pt}\selectfont, inner xsep=0.080cm, inner ysep=0.085cm, rounded corners=0.020cm] at (6,11) {$\mathcal{N}_0$};
\draw [short] (5.625,9.875) -- (6.125,9.875);
\draw [short] (5.625,8) .. controls (5.875,8) and (5.875,8) .. (6.125,8);
\draw [short] (5.625,7.375) -- (6.125,7.375);
\draw [short] (5.625,6.125) -- (6.125,6.125);
\node [font=\fontsize{14.2pt}{18.5pt}\selectfont, fill={rgb,255:red,255; green,255; blue,255}, fill opacity=1, text opacity=1, inner xsep=0.080cm, inner ysep=0.085cm, rounded corners=0.020cm] at (6.75,9.875) {$\Theta^{\Gamma_1}$};
\draw [short] (5.625,8.625) -- (6.125,8.625);
\node [font=\fontsize{14.2pt}{18.5pt}\selectfont, fill={rgb,255:red,255; green,255; blue,255}, fill opacity=1, text opacity=1, inner xsep=0.080cm, inner ysep=0.085cm, rounded corners=0.002cm] at (6.375,8.625) {$\lambda$};
\node [font=\fontsize{14.2pt}{18.5pt}\selectfont, fill={rgb,255:red,255; green,255; blue,255}, fill opacity=1, text opacity=1, inner xsep=0.080cm, inner ysep=0.085cm, rounded corners=0.012cm] at (6.375,8) {$\alpha$};
\node [font=\fontsize{14.2pt}{18.5pt}\selectfont, fill={rgb,255:red,255; green,255; blue,255}, fill opacity=1, text opacity=1, inner xsep=0.080cm, inner ysep=0.085cm, rounded corners=0.020cm] at (6.375,7.375) {$\bar{\mu}$};
\node [font=\fontsize{14.2pt}{18.5pt}\selectfont, fill={rgb,255:red,255; green,255; blue,255}, fill opacity=1, text opacity=1, inner xsep=0.080cm, inner ysep=0.085cm, rounded corners=0.020cm] at (6.75,6.125) {$\Theta^{\Gamma_0}$};
\draw [-{Stealth[scale=1.5]}, ] (7,7.375) .. controls (7.875,7.875) and (7.875,8.5) .. (7,9) ;
\node [font=\fontsize{14.2pt}{18.5pt}\selectfont, fill={rgb,255:red,255; green,255; blue,255}, fill opacity=1, text opacity=1, inner xsep=0.080cm, inner ysep=0.085cm, rounded corners=0.020cm] at (8,8.125) {$F$};
\end{circuitikz}
}
\label{fig:my_label}
\end{figure}
    
    We want to apply Lemma \ref{genericity-iteration} inductively to produce an $\omega$-sequence of consecutive iterations.
    In step $0$, we apply Lemma \ref{genericity-iteration} with the following assignments
        \begin{itemize}
            \item $V = \HOD^{L(\Gamma_3)}$,
            \item $N = \mathcal{N}_2$,
            \item $\bar{V} = \pi(\HOD^{L(\Gamma_1)}) \cap V_{ \Theta^{\Gamma_1}}$,
            \item $\bar{N} = Q \cap V_{\Theta^{\Gamma_1}}$,
        \end{itemize} 
    and using some sufficiently large Woodin cardinal in $\pi(\HOD^{L(\Gamma_1)})$ below $\pi(\lambda)$.
    Note that there are generics $g,h$ for $\bar{V},\bar{N}$ as in Clause $(i)$ of Lemma \ref{genericity-iteration}, since there are such $g,h$, which are Vop\v{e}nka-generics, for $\HOD^{L(\Gamma_1)}$ and $\mathcal{N}_0$ - namely those adding $A$.
    By Lemma \ref{vop-bound1}, we can take $g,h$ to be $\pi(\lambda)$-generics, and since $(V_{ \Theta^{\Gamma_1}})^Q$ is countable in $\mathcal{N}_2$, we may take $g,h \in \mathcal{N}_2$.
    Note that $\sup(j_1 \circ \sigma '' \pi(\lambda))$ is a limit member of the Solovay sequence in $L(\Gamma_3)$, by Clause $(iv)$ of Definition \ref{coh-seq}.
    Thus, there is an ordinal $\beta < \sup(j_1 \circ \sigma '' \pi(\lambda))$ on the Solovay sequence of $L(\Gamma_3)$ such that some $B_0 \subseteq \beta$ in $L(\Gamma_3)$ codes $j_1 \circ j_0 [\oc^{L(\Gamma_1)} \circ \bar{\mu}]$ and $j_1 \circ \sigma[\wp(\R)^Q]$, as well as $j_2 \rest \Theta^{\Gamma_2}$, $\Gamma_2$ and every member of $\Gamma_2$.
    We let $G,H$ be Vop\v{e}nka generics adding $B_0$ to $\HOD^{L(\Gamma_3)}$ and $\mathcal{N}_2$, respectively.
    Again by Lemma \ref{vop-bound1}, we can take $G,H$ to be generics for forcings whose rank is below $\sup(j_1 \circ \sigma " \pi(\lambda))$.
    Take $\alpha' \in (\pi(\alpha) ,\pi(\lambda))$ such that the forcings associated to $g,h$ are of rank $< \alpha'$ and the forcings associated to $G,H$ are of rank $<j_1 \circ \sigma(\alpha')$.
    Below we have depicted the situation in $\mathcal{N}_2$.\footnote{Technically, we have not specified the order of $\beta$ and $j_1 \circ j_0 (\alpha)$.}

\begin{figure}[!ht]
\centering
\resizebox{0.21\textwidth}{!}{%
\begin{circuitikz}
\tikzstyle{every node}=[font=\fontsize{18.2pt}{23.7pt}\selectfont]
\draw (5.875,10.25) to[short] (5.875,4.5);
\node [font=\fontsize{18.2pt}{23.7pt}\selectfont, inner xsep=0.080cm, inner ysep=0.085cm, rounded corners=0.020cm] at (5.875,11) {$\mathcal{N}_2$};
\draw [short] (5.625,9.875) -- (6.125,9.875);
\draw [short] (5.625,6.25) .. controls (5.875,6.25) and (5.875,6.25) .. (6.125,6.25);
\draw [short] (5.625,5) -- (6.125,5);
\node [font=\fontsize{14.2pt}{18.5pt}\selectfont, fill={rgb,255:red,255; green,255; blue,255}, fill opacity=1, text opacity=1, inner xsep=0.080cm, inner ysep=0.085cm, rounded corners=0.020cm] at (6.75,9.875) {$\Theta^{\Gamma_3}$};
\draw [short] (5.625,8.625) -- (6.125,8.625);
\node [font=\fontsize{14.2pt}{18.5pt}\selectfont, fill={rgb,255:red,255; green,255; blue,255}, fill opacity=1, text opacity=1, inner xsep=0.080cm, inner ysep=0.085cm, rounded corners=0.002cm] at (8,8.625) {$\sup (j_1 \circ \sigma'' \pi(\lambda))$};
\node [font=\fontsize{14.2pt}{18.5pt}\selectfont, fill={rgb,255:red,255; green,255; blue,255}, fill opacity=1, text opacity=1, inner xsep=0.080cm, inner ysep=0.085cm, rounded corners=0.020cm] at (7.25,6.25) {$j_1 \circ j_0 (\alpha)$};
\node [font=\fontsize{14.2pt}{18.5pt}\selectfont, fill={rgb,255:red,255; green,255; blue,255}, fill opacity=1, text opacity=1, inner xsep=0.080cm, inner ysep=0.085cm, rounded corners=0.020cm] at (6.75,5) {$\Theta^{\Gamma_2}$};
\draw [short] (5.625,7) .. controls (5.875,7) and (5.875,7) .. (6.125,7);
\node [font=\fontsize{14.2pt}{18.5pt}\selectfont, fill={rgb,255:red,255; green,255; blue,255}, fill opacity=1, text opacity=1, inner xsep=0.080cm, inner ysep=0.085cm, rounded corners=0.008cm] at (6.375,7) {$\beta$};
\node [font=\fontsize{14.2pt}{18.5pt}\selectfont, fill={rgb,255:red,255; green,255; blue,255}, fill opacity=1, text opacity=1, inner xsep=0.080cm, inner ysep=0.085cm, rounded corners=0.020cm] at (7.25,7.75) {$j_1 \circ \sigma (\alpha')$};
\draw [short] (5.625,7.75) .. controls (5.875,7.75) and (5.875,7.75) .. (6.125,7.75);
\end{circuitikz}
}%
\end{figure}

    We would like for $j_1 \circ \sigma \rest (V_{\Theta^{\Gamma_1}})^Q$ to take the role of $j$ from Lemma \ref{genericity-iteration}, but this function is not necessarily in $\mathcal{N}_2$ or even in a small forcing extension of $\mathcal{N}_2$.
    We solve this problem, by producing an appropriate replacement $k_0$ that is in $\HOD_{\{B_0\}}^{L(\Gamma_3)}$.
    Let $\tilde{F} \in \HOD^{L(\Gamma_1)}$ be the function induced by $F$ using ordinal codes, as described in Section \ref{flip-fun}, fix some $\upsilon < \Theta^{\Gamma_1}$ with $F \in V_{\upsilon}$, and let 
        \[
        \tilde{\oc} = \{(\nu \rest \HOD^{L(\Gamma_1)}, \alpha) \mid \nu \in L(\Gamma_1) \cap V_{\upsilon}, ~ \oc^{L(\Gamma_1)}(\nu) = \alpha\}~.
        \]
    Note that also $\tilde{\oc} \in \HOD^{L(\Gamma_1)}$
    
    \begin{claim}\label{replace-emb}
        In $\HOD_{\{B_0\}}^{L(\Gamma_3)}$, there is an elementary embedding
            \[
            k_0 : (V_{\Theta^{\Gamma_1}})^Q \to (V_{\Theta^{\Gamma_3}})^{\mathcal{N}_2}
            \]
        that agrees with $j_1 \circ \sigma$ on 
            \[
            \wp(\R)^Q \cup \{\alpha',\pi(\tilde{F}), \pi(\tilde{\oc})\} \cup \pi[\oc^{L(\Gamma_1)} \circ \bar{\mu}],
            \]
        and that restricts to an elementary embedding
            \[
            k_0' : (V_{\Theta^{\Gamma_1}})^{\pi(\HOD^{L(\Gamma_1)})} \to (V_{\Theta^{\Gamma_3}})^{\HOD^{L(\Gamma_3)}} ~.
            \]
    \end{claim}

    \begin{proof}[Proof of Claim \ref{replace-emb}]
        Since the pointwise image of $\wp(\R)^Q \cup \{\alpha',\pi(\tilde{F}), \pi(\tilde{\oc})\} \cup \pi[\oc^{L(\Gamma_1)} \circ \bar{\mu}]$ under $j_1 \circ \sigma$ is in $\HOD_{\{B_0\}}^{L(\Gamma_3)}$, there is a tree $T$ in $\HOD_{\{B_0\}}^{L(\Gamma_3)}$ searching for an appropriate elementary substructure of $(\mathcal{N}_2 \cap V_{\Theta^{\Gamma_3}}, \HOD^{L(\Gamma_3)} \cap V_{\Theta^{\Gamma_3}} )$.
        Then, the pointwise image of $(V_{\Theta^{\Gamma_1}})^Q$ under $j_1 \circ \sigma$ yields a branch through $T$ in $V$ and, by absoluteness of well-foundedness, there is a branch in $\HOD_{\{B_0\}}^{L(\Gamma_3)}$.
    \end{proof}

% https://q.uiver.app/#q=WzAsNCxbMCwyLCJcXG1hdGhjYWx7Tn1fMCJdLFsyLDIsIlEiXSxbMiwxLCJcXG1hdGhjYWx7Tn1fMSJdLFs0LDAsIlxcbWF0aGNhbHtOfV8yIl0sWzAsMSwiXFxwaSIsMl0sWzAsMiwial8wIl0sWzIsMywial8xIl0sWzEsMiwiXFxzaWdtYSJdLFsxLDMsImtfMCIsMix7InN0eWxlIjp7ImJvZHkiOnsibmFtZSI6ImRhc2hlZCJ9fX1dXQ==

\begin{figure}[!ht]
\adjustbox{scale=1.2,center}{%
\begin{tikzcd}
	&&&& {\mathcal{N}_2} \\
	&& {\mathcal{N}_1} \\
	{\mathcal{N}_0} && Q
	\arrow["{j_1}", from=2-3, to=1-5]
	\arrow["{j_0}", from=3-1, to=2-3]
	\arrow["\pi"', from=3-1, to=3-3]
	\arrow["{k_0}"', dashed, from=3-3, to=1-5]
	\arrow["\sigma", from=3-3, to=2-3]
\end{tikzcd}}
\end{figure}

    We now describe an inductive construction of an $\omega$-sequence of consecutive genericity iterations.
    In $\HOD_{\{B_0\}}^{L(\Gamma_3)}$, fix a strictly increasing sequence $\langle \delta_n \mid n < \omega \rangle$ of Woodin cardinals in $Q$ unbounded in $\pi(\lambda)$ and above $\alpha'$.
    Working in a forcing extension of $V$ where $\R_3$ is countable, fix an enumeration $\langle x_n \mid n < \omega \rangle$ of $\R_3$.
    Assume without loss of generality that $x_0 \in \HOD_{\{B_0\}}$.
    Let $\langle B_n \mid n < \omega \rangle$ be a sequence of subsets of $\beta$ such that
        \begin{itemize}
            \item each $B_n$ is in $L(\Gamma_3)$,
            \item $\HOD_{\{B_n\}}^{L(\Gamma_3)} \subseteq \HOD_{\{B_{n+1}\}}^{L(\Gamma_3)}$, and
            \item $x_n \in \HOD_{\{B_n\}}$.
        \end{itemize}
    Set $Q_0 = (V_{\Theta^{\Gamma_1}})^Q$, $h_0 = \emptyset$.
    By induction, for all $n < \omega$, we construct
    \begin{itemize}
        \item a model $Q_{n+1}$ and an elementary embedding $i_{n,n+1} : Q_n \to Q_{n+1}$ with $\crit(i_{n,n+1}) > i_{0,n}(\delta_n)$,\footnote{$i_{0,n}$ denotes the composition $i_{n-1,n} \circ ... \circ i_{0,1}$.}
        \item an elementary embedding $k_{n+1} : Q_{n+1} \to (V_{\Theta^{\Gamma_3}})^{\mathcal{N}_2}$ such that $k_{n+1} \circ i_{n,n+1} = k_n$, and
        \item a generic $h_{n+1}$ for 
            \[
            \Lev{\omega}{i_{0,n+1}(\delta_{n+1})} \times \Col{\omega}{i_{0,n+1}(\delta_{n+1})}
            \]
        over $Q_{n+1}[h]$ such that $h_n \subseteq h_{n+1}$ and $x_n \in Q_{n+1}[h][h_{n+1}]$.
    \end{itemize}
    In step $n$ of the construction, we apply \ref{genericity-iteration} with
    \begin{itemize}
        \item $\bar{V} = i_{0,n} \circ \pi (V_{\Theta^{\Gamma_1}} \cap \HOD^{L(\Gamma_1)})$
        \item $\bar{N} = Q_n$,
        \item $g,h$ the generics described above,
        \item $V = \HOD^{L(\Gamma_3)}$
        \item $G,H$ Vop\v{e}nka generics that add $B_n$ to $V$ and $N$, respectively, and
        \item $j = k_n$.
    \end{itemize}
    We let $Q^*$ be the direct limit of the $Q_n$'s with direct limit embedding $i : Q_0 \to Q^*$ and realization map $k : Q^* \to (V_{\Theta^{\Gamma_3}})^{\mathcal{N}_2}$.
    By the usual book keeping argument, we ensure that $h_{\omega} = \bigcup_n h_n$ is generic over $Q^*[h]$.
    Let $D$ be the derived model over $Q^*[h]$ at $i \circ \pi (\lambda)$ associated to $h_{\omega}$.
    Since each proper initial segment of the construction happens in $L(\Gamma_3)$, we get $\R^D = \R_3$.

    \begin{claim}\label{CinD}
        Setting $C' = S_{\bar{\mu}}^{L(\Gamma_1)}$, we have $j_2 \circ j_1(C')$ is in $D$.
    \end{claim}

    \begin{proof}[Proof of Claim \ref{CinD}]
        Set $\bar{\nu} = (F \circ \bar{\mu}) \rest \mathcal{N}_0$ and note first that
            \[
            S_{j_1 \circ j_0 [\bar{\nu}],\mathcal{N}_2} \cap \R_3 = \R_3 \setminus j_2 \circ j_1 (C')
            \]
        by assumption.
        Notice also that $\pi[\oc^{L(\Gamma_1)} \circ \bar{\mu}]$ is coded by some real in $\R_3$ and hence $\pi[\oc^{L(\Gamma_1)} \circ \bar{\mu}] \in Q^*[h][h_{\omega}]$.
        Since $\crit(i)>\sup(\pi[\oc^{L(\Gamma_1)} \circ \bar{\mu}])$, we have
            \[
            i \circ \pi[\oc^{L(\Gamma_1)} \circ \bar{\mu}] = \pi[\oc^{L(\Gamma_1)} \circ \bar{\mu}]~.
            \]
        By applying $i \circ \pi (\tilde{F})$ and $i \circ \pi(\tilde{\oc}^{-1})$, we see that $i \circ \pi[\bar{\nu}]$ is in $Q^*[h][h_{\omega}]$.
        In particular, $i \circ \pi[\bar{\nu}]$ is $i \circ \pi(\lambda)$-generic over $Q^*$.
        Similarly, we have that $j_1 \circ j_0[\bar{\nu}]$ is $j_1 \circ j_0(\lambda)$-generic over $\mathcal{N}_2$.
        Since 
            \[
            k \circ i \circ \pi (\tilde{F},\tilde{\oc}) = j_1 \circ j_0(\tilde{F},\tilde{\oc})
            \]
        and 
            \[
            k \circ i \circ \pi[\oc^{L(\Gamma_1)} \circ \bar{\mu}] = j_1 \circ j_0 [\oc^{L(\Gamma_1)} \circ \bar{\mu}]
            \]
        we have $j_1 \circ j_0 [\bar{\nu}] = k \circ i \circ \pi [\bar{\nu}]$, and thus
            \[
            S_{i \circ \pi [\Bar{}\nu],Q^*} \cap \R_3 = S_{j_1 \circ j_0[\bar{\nu}],\mathcal{N}_2} \cap \R_3 ~,
            \]
        by Lemma \ref{wf-up-and-down}.
        And since
            \[
            S_{i \circ \pi [\bar{\nu}],Q^*} \cap \R_3 \in D ~,
            \]
        by the definition of a derived model, we are done.
    \end{proof}

    It remains to show that $D \subseteq L(\Gamma_3)$.
    We will do so by proving that, for each set of reals $A$ that is Suslin-co-Suslin in $D$, we have $A \in L(\Gamma_3)$.
    Fix an $A \in \wp(\R)^D$ that is Suslin-co-Suslin in $D$.
    Let $m<\omega$ be sufficiently large such that there is a ${<} i\circ\pi(\lambda)$-homogeneously Suslin $B$ in $Q^*[h][h_m]$ with $B^* = A$, where $B^*$ is defined as in Section 2 of \cite{Steel2007}.
    Now, let $n > m$ be such that $B \in Q_n[h][h_m]$.
    Let $A'$ be the set of all reals $x$ in $\R_3$ such that there is some $\kappa < i_{0,n} \circ \pi (\lambda)$ for which $x \in S_{k_n[\bar{\mu}] , \mathcal{N}_2}$ for every $\kappa$-complete homogeneity system $\bar{\mu}$ in $Q_n[h][h_m]$ with $(S_{\bar{\mu}})^{Q_n[h][h_m]} = B$.
    Notice that $Q_n$, $h$, $h_m$ and $k_n$ are in $L(\Gamma_3)$ and thus so is $A'$.
    We claim that $A' = A$.
    Let $W_{\kappa}$ be the set of all $\kappa$-complete homogeneity system $\bar{\mu}$ in $Q_n[h][h_m]$ with $(S_{\bar{\mu}})^{Q_n[h][h_m]} = B$.
    Using Lemma \ref{wf-up-and-down} and the fact that $k \circ i_{n,\infty} = k_n$, we compute
        \[
        A' = \bigcup_{\kappa < i_{0,n}( \pi(\lambda))} \bigcap_{\bar{\mu} \in W_{\kappa}} S_{k_n[\bar{\mu}] , \mathcal{N}_2} \cap \R_3 = \bigcup_{\kappa < i_{0,n}(\pi(\lambda))} \bigcap_{\bar{\mu} \in W_{\kappa}} S_{i_{n,\infty}[\bar{\mu}] , Q^*} \cap \R_3 = B^* = A ~.
        \]
    The first equality is the definition of $A'$, the second equality follows from Lemma \ref{wf-up-and-down}, and the third equality follows easily from the definition of $B^*$.
\end{proof}

Our next goal is to show that $\wp(\wp(\R))^Q$ of a suitable good factor $(\pi,Q,\sigma)$ only depends on $\sigma \rest \wp(\R)^Q$.
In fact, we will show that $Q$ has the same $\wp(\wp(\R))$ as $\mathcal{N}_{\sigma \rest \wp(\R)^Q}^{\Gamma_1}$.
The strategy is as follows.
Let $X \subseteq \wp(\R)^Q$ be defined in $L(\Gamma_1)$ by a formula $\varphi$ such that     \[
    A \in X \Leftrightarrow L(\Gamma_1) \models \varphi(A) ~,
    \]
for all $A \in \wp(\R)^Q$.
We will use Lemma \ref{dm-capturing} to find an iterate of $Q$ that can consult its derived model to check, for each $A \in \wp(\R)^Q$, whether $L(\Gamma_1) \models \varphi(A)$.
To allow the derived model to access this information, we need to reflect the definition of $X$ down to a model that is coded as a set of reals within reach of $\mathcal{N}_*$.
The next two definitions introduce the kinds of coded models that will be relevant for this purpose.

\begin{definition}\label{apt-def}
    For sets $\Gamma$, $p$ and $X \subseteq \Gamma$, an \emph{apt $(\Gamma,p)$-definition of $X$} consists of a limit ordinal $\alpha$, a formula $\varphi$ and a finite sequence $a \in \Ord^{<\omega}$ such that $\Gamma \cup \{p,a\} \subseteq L_{\alpha}(\Gamma_{\alpha})$ with $\wp(\R)^{L_{\alpha}(\Gamma_{\alpha})} = \Gamma_{\alpha}$ and, for all $x \in \Gamma$,
        \[
        x \in X \iff L_{\alpha}(\Gamma_{\alpha}) \models \varphi(x,a,p) ~,
        \]
    where $\Gamma_{\alpha} = \{A \subseteq \R \mid A \text{ has Wadge-rank }<\alpha\}$.
\end{definition}
        
\begin{definition}\label{reach-defs}
    Suppose $p,\Gamma,X \in L(\Gamma_1)$ are such that $X \subseteq \Gamma \subseteq \Gamma_1$, and suppose $J$ is an $\R_1$-extender with $\dom(J) = \Gamma$.
    \begin{enumerate}[1.]
        \item We say that $\mathcal{N}_*$ \emph{has an apt $(\Gamma,p)$-definition of $X$ within reach} if there is $C\in \Gamma_1$ within reach such that $C$ codes a transitive model $M_C = L_{\alpha_C}(\Gamma_C)$ with
            \begin{compactenum}[(i)]
                \item $\alpha_C$ is a limit ordinal,
                \item $\Gamma_C = \wp(\R)^{M_C} = \{A \in \Gamma_1 \mid A \text{ has $L(\Gamma_1)$-Wadge rank }<\alpha_C\}$,
                \item $\Gamma \cup \{p\} \subseteq M_C$, and
                \item $X$ is ordinal definable over $M_C$ as a subset of $\Gamma$, i.e. there are a formula $\varphi$ and a sequence $a \in \Ord^{< \omega} \cap M_C$ such that, for all $x \in \Gamma$,
                    \[
                    x \in X \iff M_C \models \varphi(x,a,p) ~.
                    \]
            \end{compactenum}
        \item We say that $\mathcal{N}_*$ \textit{reaches} $J$ if, for each $q \in (\Gamma \cup \{J\})^{<\omega}$ and every $Y \subseteq \Gamma$ that is ordinal definable from $q$ in $L(\Gamma_1)$, $\mathcal{N}_*$ has an apt $(\Gamma,q)$-definition of $Y$ within reach.
    \end{enumerate}
\end{definition}

To prove that a given set of reals is within reach for $\mathcal{N}_*$, we rely on the following lemma.
        
\begin{lemma}\label{reach-lemma}
    Suppose there is a proper class of Woodin cardinals and $\mathcal{N}_*$ is a prescient sequence of uBp-models derived from $j : V \to M$ with $\crit(j) = \kappa$ and a Levy collapse generic $g$ as in Proposition \ref{ms-to-cs}.
    Suppose $C \in \Gamma_1$ is such that there is $\bar{\mu} \in L(\Gamma_1)$ with
        \[
        L(\Gamma_1) \models \text{``$\bar{\mu}$ is a hom. system on some ordinal ${<}\Theta^{\Gamma_1}$ and $S_{\bar{\mu}} = C$''} ~,
        \]
    and such that $j[\oc^{L(\Gamma_1)} \circ \bar{\mu}] \in M[g \rest j(\kappa)]$.
    Then, $C$ is within reach.
\end{lemma}

\begin{proof}
    We use the notation from Proposition \ref{ms-to-cs}.
    First, note that $j_0[\oc^{L(\Gamma_1)} \circ \bar{\mu}] \in L(\Gamma_2)$, since it is an $\omega$-sequence of ordinals ${<}\Theta^{\Gamma_2}$ in $M_2[g_2]$.
    Similarly, we have $j_1 \circ j_0 [\oc^{L(\Gamma_1)} \circ \bar{\mu}] \in L(\Gamma_3)$, as well as $j_2 \circ j_1 \circ j_0 [\oc^{L(\Gamma_1)} \circ \bar{\mu}] \in L(\Gamma_4)$.
    We finish by showing that (iii) from Definition \ref{within-reach} holds for $\bar{\mu}$.
    Let $\alpha < \Theta^{\Gamma_1}$ be an ordinal above $\sup(\oc^{L(\Gamma_1)} \circ \bar{\mu})$ and such that there is some $A \subseteq \alpha$ in $L(\Gamma_1)$ coding $j_0 \rest \Theta^{\Gamma_0}$, $\Gamma_0$ and every member of $\Gamma_0$.
    Let $\theta > \alpha$ be a limit member of the Solovay sequence of $L(\Gamma_1)$.
    Fix a $\theta$-upwards-flipping function $F \in L(\Gamma_1) \rest \Theta^{\Gamma_1}$ acting on $\bar{\mu}$.
    For $i = 0,1,2,3$, set
        \[
        \bar{\nu}^{(i)} = j_{i-1} \circ ... \circ j_0[(F \circ \bar{\mu}) \rest \mathcal{N}_0]
        \]
    Let us first show the following claim.
    \begin{claim}   
        \[
        S_{\bar{\nu}^{(1)},\mathcal{N}_1} = \R_1 \setminus C ~.
        \]
    \end{claim}

    \begin{proof}[Proof of the claim]
        By Corollary \ref{up-down-corollary},
            \[
            S_{\bar{\nu}^{(0)},\mathcal{N}_0} \cap \R_1 = S_{\bar{\nu}^{(1)},\mathcal{N}_1} \cap \R_1
            \]
        and thus the claim follows from Lemma \ref{uw-flipping-HOD}.
    \end{proof}
    Let $j_{1,3}^{+} : M_1[g_1] \to M_3[g_3]$ be the lift up of $j(j^2) : M_1 \to M_3$.
    Applying $j_{1,3}^{+}$ to the equation of the claim, we get
        \[
        S_{\bar{\nu}^{(3)}, \mathcal{N}_{3}} \cap \R_3 = \R_3 \setminus j_2 \circ j_1 (C) ~.
        \]
    Hence, by Corollary \ref{up-down-corollary}, we have
        \[
        S_{\bar{\nu}^{(2)}, \mathcal{N}_2 } \cap \R_3 = \R_3 \setminus j_2 \circ j_1 (C)~.
        \]
\end{proof}

Lemma \ref{reach-lemma} has the following corollary.

\begin{corollary}\label{sealing-reach-corollary}
    Suppose there is a proper class of Woodin cardinals and $\Sealing$ holds.
    Suppose $\mathcal{N}_*$ is derived from a generic $g$ for a sufficiently large Levy collapse together with a $\lambda$-supercompactness embedding $j : V \to M$ for some inaccessible cardinal $\lambda > \crit(j) = \kappa$.
    Suppose $\alpha < \lambda$ and $C \in \Gamma_1$ is in the range of the Sealing embedding from $L(\uB)^{M[g \rest \alpha]}$ to $L(\uB)^{M[g \rest j(\kappa)]} = L(\Gamma_1)$.
    Then, $C$ is within reach of $\mathcal{N}_*$.
\end{corollary}

Recall that $(\mathcal{N}_0,J_0)$ is a real-extender pair.
Below we use the notation from Section \ref{seals}. 
        
\begin{lemma}\label{sc-to-cs-reach}
    Suppose there is a proper class of Woodin cardinals and $\Sealing$ holds.
    Suppose $j,M,g,\kappa,\lambda,\mathcal{N}_*$ are as in Corollary \ref{sealing-reach-corollary}. 
    Then,
    \begin{enumerate}
        \item for every $x \in \R_1$, $\mathcal{N}_*$ reaches $(J_0)_x$, and
        \item $\mathcal{N}_*$ reaches $(J_0)_{\R_1}$.
    \end{enumerate}
\end{lemma}
        
\begin{proof}
    Let 
        \[
        \Gamma_x = \dom((J_0)_x) = \wp(\R)^{(\mathcal{N}_0)_x}
        \]
    and
        \[
        \Omega = \dom((J_0)_{\R}) = \{B \in \Gamma_1 \mid \exists C : B \leq_{\R_1} J_0(C)\} ~.
        \]
    Recall that $(J_0)_{\R_1}$ is just the identity on $\Omega$ (and hence ordinal definable in $L(\Gamma_1)$).
    We will work in $L(\Gamma)$ where $\Gamma = (\Gamma^{\infty})^{V[h]} = (\Gamma^{\infty})^{M[h]}$ with $h = g \rest \alpha$ for some sufficiently large $\alpha < \lambda$.
    Note that $L(\Gamma) \models \Treg$ since $L(\Gamma_0) \models \Treg$ and $\Sealing$ holds in $M$.
    Let $k_0$ be the Sealing-embedding from $L(\Gamma_0)$ to $L(\Gamma)$ and let $k_1$ be the Sealing-embedding from $L(\Gamma)$ to $L(\Gamma_1)$. 
    Set $J = k_0 \rest \Gamma_0$ and note that $J$ is a countable set in $L(\Gamma)$.
    Let $N = \mathcal{N}_J^{\Gamma}$ and note that, by \ref{basic-uBp-lemma}, the models $N$ and $\mathcal{N}_0$ have the same $\wp(\wp(\R))$.
    Note also that $(N,J)$ is a real-extender pair.
    By Lemma \ref{ODrefl}, since $\Theta^{\Gamma}$ is regular in $L(\Gamma)$, we find a set of reals $C \in \Gamma$ coding a model $M_{C} = L_{\gamma}(\Gamma_{<\gamma}) \supseteq \R_h$ such that, for every $x \in \R_h$, for each $p \in \Gamma_x$ and every $X \subseteq \Gamma_x$, if $X \in \OD_{\{p,J_x\}}^{L(\Gamma)}$, then $X$ is also ordinal definable from $p$ and $J_x$ in $M_{C}$.
    Set $\Omega' = \wp(\R)^{\Ult(N,J)}$
    By increasing $\gamma < \Theta^{\Gamma}$ if necessary, we may also assume that, for each $p \in \Omega'$ and every $X \subseteq \Omega'$, if $X \in \OD_{\{p\}}^{L(\Gamma)}$, then $X$ is ordinal definable from $p$ in $M_{C}$.
    By elementarity of $k_1$, the set $k_1(C)$ codes a model that witnesses all relevant apt definitions in $L(\Gamma_1)$, and by Corollary \ref{sealing-reach-corollary}, $k_1(C)$ is within reach.
\end{proof}

Lemma \ref{reach-lemma} also immediately gives the following.
        
\begin{corollary}\label{almost-huge-reach-corollary}
    Suppose $j,g,\kappa,\mathcal{N}_*$ are as above, and $j : V \to M$ is an almost huge embedding, i.e. $M^{<j(\kappa)} \subseteq M$.
    Then, every $C \in \Gamma_1$ is within reach.
\end{corollary}

\begin{lemma}\label{x-ult-PPR}
    Suppose $(\pi,Q,\sigma)$ is a good factor of $\mathcal{N}_*$ with $\wp(\R)^Q$ countable in $\mathcal{N}_1$.
    Let $\Gamma_Q = \wp(\R)^Q$ and $S = \sigma \rest \Gamma_Q$.
    \begin{enumerate}
        \item If $\mathcal{N}_*$ reaches $S$,
            \[
            \mathcal{N}^{\Gamma_1}_S \cap \wp(\wp(\R)) \subseteq Q ~.
            \]
        \item If $\mathcal{N}_*$ reaches $J_0$,
            \[
            Q \cap \wp(\wp(\R)) \subseteq \mathcal{N}^{\Gamma_1}_S ~.
            \]
    \end{enumerate}
\end{lemma}

\begin{proof}[Proof of (1) of Lemma \ref{x-ult-PPR}]

    Fix $B \in \Gamma_Q$ and $X \in \wp(\Gamma_Q) \cap (\OD_{\{B,S\}})^{L(\Gamma_1)}$.
    Let $C \in \Gamma_1$ witness that $\mathcal{N}_*$ has an apt $(\Gamma_Q, \{B,S\})$-definition of $X$ within reach, i.e. $C$ codes a model $M_C$ as in Definition \ref{reach-defs}.
    Apply Lemma \ref{dm-capturing} to $C$, obtaining $i : Q \cap V_{\Theta^{\Gamma_1}} \to Q^*$, $k : Q^* \to \mathcal{N}_2 \cap V_{\Theta^{\Gamma_3}}$ and $h$.
    Let $D$ be the derived model over $Q^*$ associated to $h$ so that $j_2 \circ j_1(C) \in D$.
    We have the following claim.
    
    \begin{claim}\label{psi}
        Let $\psi_{\lambda}$ be a binary predicate given by
        \[
        \psi_{\lambda}(A,\bar{\mu}) \iff A \in \wp(\R) ~\wedge~ \text{$\bar{\mu}$ witnesses that $A$ is $\lambda$-homogeneous}.
        \]
        For every sufficiently large $\lambda< \Ord \cap Q^*$, $\psi_{\lambda}$ defines $j_2 \circ j_1 \circ S$ over $Q^*$ in the following sense:
            \[
            \forall A,\bar{\mu} \in Q^* ~ (\psi_{\lambda}^{Q^*}(A,\bar{\mu}) \Rightarrow S_{\bar{\mu},Q^*} \cap \R_3 = j_2 \circ j_1 \circ S(A))
            \]
    \end{claim}

    \begin{proof}[Proof of Claim \ref{psi}]
        Fix $A \in \Gamma_Q$ and $\bar{\mu} \in Q^*$ such that $\bar{\mu}$ witnesses that $A$ is $\lambda$-homogeneous.
        Note that $k$ and $j_1 \circ \sigma$ agree on $\Gamma_Q$ and $S = \sigma \rest \Gamma_Q$.
        Hence, we have
            \[
            j_2 \circ k(A) = j_2 \circ j_1 \circ S(A)
            \]
        and thus
            \[
            (S_{j_2 \circ k (\bar{\mu})})^{\mathcal{N}_3} = j_2 \circ j_1 \circ S (A) ~.
            \]
        By Lemma \ref{wf-up-and-down}, we conclude
            \[
            S_{\bar{\mu},Q^*} \cap \R_3 = j_2 \circ j_1 \circ S(A) ~.
            \]
    \end{proof}

    Since $C$ witnesses that $\mathcal{N}_*$ has an apt $(\Gamma_Q, \{B,S\})$-definition of $X$ within reach, there is a formula $\varphi$ and a finite sequence of ordinals $a \in \Ord^{<\omega} \cap M_C$ such that, for all $x \in \Gamma_Q$,
        \[
        x \in X \iff M_C \models \varphi(x,a,B,S)~.
        \]
    Note that $j_2 \circ j_1 (C)$ codes some model $M$ which has the same reals as the derived model $D$, and thus $\wp(\R)^M$ is a Wadge initial segment of the sets of reals in $D$.
    In particular $M$ is ordinal definable in $D$.
    Applying $j_2 \circ j_1$ to the apt definition of $X$ we get
        \begin{align*}
            X &= \{x \in \Gamma_Q \mid M_C \models \varphi(x,a,B,S)\} \\
            &= \{x \in \Gamma_Q \mid M \models \varphi(x, j_2 \circ j_1(a), B, j_2 \circ j_1 (S))\} ~.
        \end{align*}
    Note that $S$ is countable in $\mathcal{N}_1$, and thus $j_2 \circ j_1(S) = j_2 \circ j_1 \circ S$.
    By the homogeneity of the Levy collapse and Claim \ref{psi}, we conclude that $X \in Q^*$, and thus $X \in Q$. This concludes the proof of Lemma \ref{x-ult-PPR}(1).
    \end{proof}
    We have also proved the following.

    \begin{corollary}\label{first-order-definitions}
        Suppose $\mathcal{N}_*$ reaches $J_0$ and $\lambda < \Theta^{\Gamma_1}$ is a sufficiently large limit of Woodin cardinals in $\mathcal{N}_0$.
        Then, for every $\alpha \in [\lambda, \Theta^{\Gamma_1})$ and for every $X \subseteq \wp(\R)$ in $\mathcal{N}_0$, 
            \begin{align*}
                (V_{\Theta^{\Gamma_1}})^{\mathcal{N}_0} \models & \text{``$X$ is ordinal definable in the derived model at $\lambda$} \\
                            & \text{from the function induced by $\psi_{\alpha}$ and some $A \in \Gamma_0$''} ~.
            \end{align*}
    \end{corollary}

    \begin{proof}[Proof of (2) of Lemma \ref{x-ult-PPR}]
    Fix $X \in \wp(\wp(\R))^Q$.
    Using the elementarity of $\pi$, Corollary \ref{first-order-definitions} implies that
        \begin{align*}
        (V_{\Theta^{\Gamma_1}})^Q \models & \text{``$X$ is ordinal definable in the derived model at $\lambda$} \\
                  & \text{from the function induced by $\psi_{\pi(\lambda)}$ and some $A \in \Gamma_Q$''} ~,
        \end{align*}
    for all sufficiently large $\lambda < \Theta^{\Gamma_1}$ that are limit of Woodin cardinals in $Q$.
    Fix such a sufficiently large limit of Woodin cardinals $\lambda$.
    Apply Lemma \ref{dm-capturing} (with $C=\emptyset$) to obtain $i : Q \cap V_{\Theta^{\Gamma_1}} \to Q^*$, $k : Q^* \to \mathcal{N}_2 \cap V_{\Theta^{\Gamma_3}}$ and $h$.
    Claim \ref{psi} applies and thus $\psi_{i \circ \pi (\lambda)}$ defines the parameter $j_2 \circ j_1 (S)$.
    It follows that $X$ is ordinal definable in $D$ from $j_2 \circ j_1 (S)$ and some $A \in \Gamma_Q$.
    Since $D \subseteq L(\Gamma_3)$, and using the elementarity of $j_2 \circ j_1$, we conclude $X \in \OD_{\{S,A\}}^{L(\Gamma_1)}$, and we are done with the proof of Lemma \ref{x-ult-PPR}.
\end{proof}

\begin{remark}
    Lemma \ref{x-ult-PPR} applies to $Q = \Ult_x(N_0,J_0)$ for all $x \in \R_1$, if $\mathcal{N}_*$ is a prescient sequence derived from a sufficiently supercompact embedding (such that Lemma \ref{sc-to-cs-reach} applies).
\end{remark}

%% file: 44_R-ult.tex
\subsection{The $\R_1$-ultrapower of $\mathcal{N}_0$}\label{R-ult}

As in the previous subsection we fix a prescient sequence $\mathcal{N}_*$ and we use the notation of Definition \ref{coh-seq}.
Our next goal is a version of Lemma \ref{x-ult-PPR} for the $\R_1$-ultrapower of $(\mathcal{N}_0,J_0)$, i.e. for $\Ult(\mathcal{N}_0,J_0)$.
Let us denote this ultrapower by $Q$ for the moment.
Then, the main result of this section, Lemma \ref{R-ult-PPR}, states that $Q$ and $\HOD_{\wp(\R) \cap Q}^{L(\Gamma_1)}$ have the same $\wp(\wp(\R))$ assuming that $\mathcal{N}_*$ has sets of reals of high enough Wadge rank within reach.
To prove this, we first argue using Lemma \ref{dm-capturing}, as in the proof of Lemma \ref{x-ult-PPR}, to show that $\wp(\wp(\R))^Q$ contains all suitably definable subsets of $\wp(\R)^Q$.
Then, for the second inclusion, we would like to argue that the $\R_1$-ultrapower $Q$ is ordinal definable.
However, the definition of the directed system of Definition \ref{R-ult-def} relies on the given real-extender pair, and thus the definition of $Q$ seemingly requires the parameter $J_0$.
To address this issue, we define a suitable replacement for the directed system of Definition \ref{R-ult-def}, a second directed system that can be defined in $L(\Gamma_1)$ from an ordinal.\footnote{This is the same approach as in the HOD-analysis (see Section 8 of \cite{Steel2010}).}
Crucially, the direct limit of this second directed system will have the same $\wp(\wp(\R))$ as $Q$.
Our aim is to prove that $\wp(\wp(\R))^Q \subseteq \OD_{\wp(\R) \cap Q}^{L(\Gamma_1)}$ from the definability of this second directed system.
To this end, we want to track local definitions of sets, as these sets and the defining parameters move through the directed system.
We do this using \emph{minimal apt definitions}.
If $Y$ has an apt $(\Gamma,p)$-definition, let $\mad^{\Gamma}_p(Y)$ be the minimal apt $(\Gamma,p)$-definition of $Y$, in the lexicographical ordering, and let $\mad^{\Gamma}_p(Y)$ be undefined otherwise.\footnote{Apt definitions are defined in Definition \ref{apt-def}.}
   
\begin{lemma}\label{internalize-apt-def-order}
    There is a formula $\zeta$ such that, for every good factor $(\pi,Q,\sigma)$ of $\mathcal{N}_*$ with $\wp(\R)^Q$ countable in $\mathcal{N}_1$, setting $\Gamma = \wp(\R)^Q$ and $J = \sigma \rest \Gamma$, if $\mathcal{N}_*$ reaches $J$,
        \[
       \bigl( L(\Gamma_1) \models \mad^{\Gamma}_{B,J}(X) < \mad^{\Gamma}_{B,J}(Y) \bigr) \iff \bigl(  (V_{\Theta^{\Gamma_1}})^Q \models \zeta(B,X,Y) \bigr)~,
        \]
    for each $B \in \Gamma$ and for every $X,Y \in \wp(\wp(\R))^Q$.
\end{lemma}

\begin{proof}[Proof sketch]
    The formula $\zeta$ simply checks whether, for all sufficiently large limits of Woodin cardinals $\lambda < \Theta^{\Gamma_1}$,
        \[
        D_{\lambda} \models \mad^{\Gamma}_{B,J'}(X) <  \mad^{\Gamma}_{B,J'}(Y)~,
        \]
    where $D_{\lambda}$ is the derived model at $\lambda$ and $J' : \Gamma \to \wp(\R)^D$ is induced by the predicate $\psi_{\lambda}$ from Claim \ref{psi}.
    Then, it follows from the proof of Lemma \ref{x-ult-PPR} that $\zeta$ is as desired.
    The key point is that the minimality of an apt definition is absolute between determinacy models with the same reals.
\end{proof}

\begin{remark}\label{defining-ODJ}
    We take $\zeta$ such that $(V_{\Theta^{\Gamma_1}})^Q \models \neg \zeta(B,X,Y)$ in case $X$ or $Y$ does not have an appropriate apt definition in $L(\Gamma_1)$.
    In particular, we get a uniform definition of $\OD_{\{J,B\}}^{L(\Gamma_1)} \cap \wp(\wp(\R))^Q$ over $(V_{\Theta^{\Gamma_1}})^Q$.
\end{remark}

For the remainder of this subsection we work with the real-extender pair $(\mathcal{N}_0,J_0)$ using the following notation
    \[
    \mathcal{N}_x = \Ult_x(\mathcal{N}_0,J_0), ~ J_x = (J_0)_x, ~ \Gamma_x = \wp(\R)^{\mathcal{N}_x}
    \]
for $x \in \R_1$, and similarly we use $\mathcal{N}_A,J_A,\Gamma_A$ for $A \subseteq \R_1$.
Suppose that $\mathcal{N}_*$ reaches $J_x$ for each $x \in \R_1$.
Then, minimal apt definitions let us rank the elements of $\wp(\wp(\R))^{\mathcal{N}_{\R_1}}$ in the following way.
For $B \in \Gamma_1$, define
        \begin{align*}
        W_B = \{X \subseteq \Gamma_1 \mid \exists & x \in \R_1 \exists B', X' \in \mathcal{N}_x : \\
            & \pi^{(\mathcal{N}_0,J_0)}_{x,\R_1}(B',X') = (B,X) ~\wedge~ X' \in \OD_{\{B',J_x\}}^{L(\Gamma_1)}\} ~.
        \end{align*}
and, for $X,Y \in W_B$, define
    \begin{align*}
        X \prec_B Y \iff \exists x \in \R_1 & \exists B',X',Y' \in \mathcal{N}_x : \\
        & \pi^{(\mathcal{N}_0,J_0)}_{x,\R_1}(B',X',Y') = (B,X,Y) ~\wedge~ \\
        & L(\Gamma_1) \models \mad^{\Gamma_x}_{B',J_x}(X') < \mad^{\Gamma_x}_{B',J_x}(Y') ~.
    \end{align*}
By the above lemma, $\prec_B$ is a linear order, and since the directed system converging to $\Ult(\mathcal{N}_0,J_0)$ is countably directed, $\prec_B$ is well-founded.

\begin{lemma}\label{well-ordering-ODB}
    Suppose $\mathcal{N}_*$ reaches $J_x$ for every $x \in \R_1$ and let $B \in \Gamma_1$.
    Then, $\prec_B$ is a well-ordering of $W_B$.
\end{lemma}

We now turn to the main result of this section.

\begin{lemma}\label{R-ult-PPR}
    Let $Q = \Ult(N_0,J_0)$ and set $\Omega = \wp(\R)^Q$.
        \begin{enumerate}[(1)]
            \item If $\mathcal{N}_*$ reaches $\id \rest \Omega$, then 
                \[
                \HOD_{\Omega}^{L(\Gamma_1)} \cap \wp(\wp(\R)) \subseteq Q~.
                \]
            \item If $\mathcal{N}_*$ reaches $J_A$ for every $A \subseteq \R_1$ that is countable in $\mathcal{N}_1$, then
                \[
                Q \cap \wp(\wp(\R)) \subseteq \HOD_{\Omega}^{L(\Gamma_1)} ~.
                \]
        \end{enumerate}
\end{lemma}
        
\begin{proof}
    (1): We follow the same strategy as in the proof of (1) of Lemma $\ref{x-ult-PPR}$.
    Fix $B \in \Omega$ and $X \in \wp(\Omega) \cap \OD_{\{B\}}^{L(\Gamma_1)}$.
    Let $C \in \Gamma_1$ witness that $\mathcal{N}_*$ has an apt $(\Omega,B)$-definition for $X$ within reach.
    Let $\pi = \pi_{\emptyset,\R_1}^{(\mathcal{N}_0,J_0)}$ and let $\sigma : Q \to \mathcal{N}_1$ be the natural factor embedding such that $\sigma \circ \pi = j_0$.
    Note that $\sigma [\Omega] = \Omega \in L(\Gamma_1)$.
    Hence, $(\pi,Q,\sigma)$ is a good factor and we may apply Lemma \ref{dm-capturing} to obtain $i :V_{\Theta^{\Gamma_1}} \cap Q \to Q^*$, $k : Q^* \to V_{\Theta^{\Gamma_3}} \cap \mathcal{N}_2$ and $h$.
    As in Claim \ref{psi}, we get that, for all sufficiently large $\lambda < \Ord \cap Q^*$, $\psi_{\lambda}$ defines $j_2 \circ j_1 \rest \Omega$ over $Q^*$.
    Now, let $\varphi$ and $a \in \Ord^{<\omega}$ be such that, for every $x \in \Omega$,
        \[
        x \in X \iff M_C \models \varphi(x,a,B) ~.
        \]
    Let $M = j_2 \circ j_1(M_C)$ and note that
        \begin{align*}
           X &= \{x \in \Omega \mid M_C \models \varphi(x,a,B)\} \\
                        &= \{x \in \Omega \mid M \models \varphi(j_2 \circ j_1 (x),j_2 \circ j_1 (a), j_2 \circ j_1(B))\} ~.
        \end{align*}
    Hence, we can compute $X$ in $Q^*$, and thus we have $X \in Q$. 
    This concludes the proof of (1).
    
    (2): Let $Q^-$ be the set of all $x \in Q$ for which there exists in $Q$ a surjection from $\Omega$ onto the transitive closure of $x$, i.e. $Q^- = \mathcal{M}_{\mathcal{A}}$ (as defined in the beginning of Section \ref{ultrapowers}) with $\mathcal{A} = \wp(\wp(\R))^Q$.
    Similarly, let $\mathcal{N}_x^- = \mathcal{M}_{\mathcal{B}_x}$ with $\mathcal{B}_x = \wp(\wp(\R))^{\mathcal{N}_x}$.
    We first argue that $Q^-$ is the direct limit of a directed system that extends the directed system $\langle \mathcal{N}_x^- \mid x \in \R_1 \rangle$. 
    Crucially, $\langle \mathcal{N}_x^- \mid x \in \R_1 \rangle$ will be dense in the extended directed system.
    Moreover, the extended directed system will be ordinal definable in $L(\Gamma_1)$.
    Let $\Lambda$ be the set of all real-extender pairs $(M,I) \in L(\Gamma_1)$ such that the following hold:
            \begin{enumerate}[(i)]
                \item $M$ is transitive;
                \item $\wp(\R)^M$ is countable in $L(\Gamma_1)$;
                \item $\sprt(I) = \R_1$;
                \item $\sup \{w_{\R_1}(A) \mid A \in \range(I)\} = \sup \{w_{\R_1}(A) \mid A \in \range(J_0)\}$, where $w_{\R_1}(A)$ is the Wadge-rank of $A$ in $L(\Gamma_1)$;
                \item for every $A \subseteq \R_1$ that is countable in $L(\Gamma_1)$,
                    \[
                    M_A = \mathcal{M}_{\mathcal{B}_A},
                    \]
                where $\mathcal{B}_A = \wp(\wp(\R)) \cap \mathcal{N}_{I_A}^{\Gamma_1}$.\footnote{The notation $M_A$ is defined in Section \ref{seals}, the notation $\mathcal{M}_{\mathcal{B}_A}$ at the beginning of Section \ref{ultrapowers}, and the notation $\mathcal{N}^{\Gamma_1}_{I_A}$ in Section \ref{pres-seq}.}
            \end{enumerate}
    Note that $\Lambda$ is ordinal definable in $L(\Gamma_1)$.
    By Lemma \ref{x-ult-PPR}, $(\mathcal{N}_0^-,J_0)$ is in $\Lambda$.
    It follows from the results of Subsection \ref{seals}, that the models of appropriate pairs in $L(\Gamma_1)$ form a directed system with direct limit $Q^-$.
    Now, fix any $B \in \Omega$.
    We finish by showing that $W_B$ and $\prec_B$, as defined above, are ordinal definable from $B$ in $L(\Gamma_1)$.
    For $X \subseteq \Omega$, we have $X \in W_B$ if and only if, for every $(M,I) \in \Lambda$, there is $x \in \R_1$ such that for every $y \in \R_1$, there are $B',X' \in M_{\{x,y\}}$ with
        \[
        \pi^{(M,I)}_{\{x,y\},\R_1}(B',X') =(B,X)
        \]
    and 
        \[
        X' \in \OD_{\{I',B'\}}^{L(\Gamma_1)} ~,
        \]
    where $I' = I_{\{x,y\}}$.
    Similarly, for $X,Y \in W_B$, we can check $X \prec_B Y$ by checking whether, for every $(M,I) \in \Lambda$, there is $x \in \R_1$ such that for every $y \in \R_1$, there are $B',X',Y' \in M_{\{x,y\}}$ with 
        \[
        \pi^{(M,I)}_{\{x,y\},\R_1}(B',X',Y') = (B,X,Y)
        \]
    and 
        \[
        L(\Gamma_1) \models \mad^{\Gamma}_{B',I'} (X') < \mad^{\Gamma}_{B',I'}(Y') ~,
        \]
    where $I' = I_{\{x,y\}}$ and $\Gamma = \wp(\R) \cap M_{\{x,y\}}$.
    Hence, $W_B$ and $\prec_B$ are ordinal definable in $L(\Gamma_1)$.
    Since each $X \in \wp(\wp(\R))^Q$ is in $W_B$ for some $B \in \Omega$, this concludes the proof of (2).
\end{proof}

For the remainder of this section, we use the notation
    \[
    \mathcal{N}_0^- = \mathcal{M}_{\wp(\wp(\R))^{\mathcal{N}_0}} \text{ and } Q^- = \mathcal{M}_{\wp(\wp(\R))^Q} ~.
    \]
The corollary below implies that, the ultrapower map $\pi = \pi_{\emptyset,\R_1}^{(\mathcal{N}_0,J_0)}$ is such that
    \[
    \pi\bigl(\HOD_{\{J_0\}}^{L(\Gamma_1)} \cap \mathcal{N}_0^-\bigr) = \HOD^{L(\Gamma_1)} \cap Q^- ~.
    \]
\begin{corollary}\label{ZFC-core}
    Let $Q = \Ult(\mathcal{N}_0,J_0)$, let $\pi = \pi_{\emptyset,\R_1}^{(\mathcal{N}_0,J_0)}$ be the associated ultrapower embedding, and let $\Omega = \wp(\R)^Q$.
    Suppose $\mathcal{N}_*$ reaches $\id \rest \Omega$ as well as $J_A$ for every $A \subseteq \R_1$ that is countable in $\mathcal{N}_1$.
    Then,
        \[
        \pi\bigl(\wp(\Gamma_0) \cap \OD_{\{J_0\}}^{L(\Gamma_1)}\bigr) = \wp(\Omega) \cap \OD^{L(\Gamma_1)}
        \]
    and thus
        \[
        \pi \bigl(\mathcal{N}_0^- \cap \OD_{\{J_0\}}^{L(\Gamma_1)} \bigr) = Q^- \cap \OD^{L(\Gamma_1)} ~.
        \]
\end{corollary}

\begin{proof}
    First, we show that each member of $\pi(\wp(\Gamma_0) \cap \OD_{\{J_0\}}^{L(\Gamma_1)})$ is ordinal definable in $L(\Gamma_1)$.
    Fix $X \in \pi(\wp(\Gamma_0) \cap \OD_{\{J_0\}}^{L(\Gamma_1)})$.
    Let $f : \R_0 \to \wp(\Gamma_0) \cap \OD_{\{J_0\}}^{L(\Gamma_1)}$ and $z \in \R_1$ be such that $\pi_{z,\R_1}([f]_z) = X$.
    Set $X' = [f]_z$.
    By \L{}os and Lemma \ref{internalize-apt-def-order}, we have $X' \in (\OD_{\{J_z\}})^{L(\Gamma_1)}$.
    In particular, we have $X \in W_{\emptyset}$.
    Hence, arguing as in the proof of Lemma \ref{R-ult-PPR}, we can use $\prec_{\emptyset}$ to get an ordinal definition of $X$.
    We have shown that
        \[
        \pi(\wp(\Gamma_0) \cap \OD_{\{J_0\}}^{L(\Gamma_1)}) \subseteq \wp(\Omega) \cap \OD^{L(\Gamma_1)} ~.
        \]
    For the converse inclusion, take any $X \in \wp(\Omega) \cap \OD^{L(\Gamma_1)}$.
    Take $z \in \R_1$ and $X' \in \mathcal{N}_z$ such that $\pi_{z,\R_1}^{(\mathcal{N}_0,J_0)}(X') = X$.
    Since $\pi_{z,\R_1}^{(\mathcal{N}_0,J_0)} =  \pi_{\emptyset,\R_1}^{(\mathcal{N}_z,J_z)}$, we see that $X'$ is ordinal definable from $\{J_z\}$ in $L(\Gamma_1)$.
    By elementarity of $\pi_{\emptyset,z}^{(\mathcal{N}_0,J_0)}$ together with Lemma \ref{internalize-apt-def-order}, we have 
        \[
        X' \in \pi_{\emptyset,z}^{(\mathcal{N}_0,J_0)} \bigl(\wp(\Gamma_0) \cap \OD_{\{J_0\}}^{L(\Gamma_1)} \bigr)
        \]
    and hence 
        \[X \in \pi_{\emptyset,\R_1}^{(\mathcal{N}_0,J_0)} \bigl(\wp(\Gamma_0) \cap \OD_{\{J_0\}}^{L(\Gamma_1)}\bigr) ~.
        \]
    We have shown
        \[
        \pi\bigl(\wp(\Gamma_0) \cap \OD_{\{J_0\}}^{L(\Gamma_1)}\bigr) = \wp(\Omega) \cap \OD^{L(\Gamma_1)} ~.
        \]
    To see the remaining claim, first observe the following general fact: Given three sets $p,Z,X$,
    if there are an $\OD_{\{p\}}$ surjection from $Z$ onto a superset of $Z^{<\omega}$ and an $\OD_{\{p\} \cup Z}$ surjection from $Z$ onto a superset of $X$, there is also an $\OD_{\{p\}}$ surjection from $Z$ onto a superset of $X$.
    This observation allows us to view members of $\mathcal{N}_0^- \cap \OD_{\{J_0\}}^{L(\Gamma_1)}$ and of $Q^- \cap \OD^{L(\Gamma_1)}$ as members of $\wp(\Gamma_0) \cap \OD_{\{J_0\}}^{L(\Gamma_1)}$ and of $\wp(\Omega) \cap \OD^{L(\Gamma_1)}$, respectively.
\end{proof}
            
An important upshot of the above corollary is that it lets us compute the $\mathcal{N}_0$-cardinality of the Vop\v{e}nka-type forcing that gives $\mathcal{N}_0$ as a symmetric extension of $\HOD_{\{J_0\}}^{L(\Gamma_1)}$.
The relevant variant of Vope\v{e}nka forcing is that of Definition \ref{vop-matrix-def} with $J = J_0$ and $S = (\Theta^{\omega})^{\mathcal{N}_0}$.

\begin{corollary}\label{Vopenka-card-cor}
    Suppose $\mathcal{N}_*$ is as in Corollary \ref{ZFC-core}.
    Then, $\mathcal{N}_0$ is the symmetric extension of $\mathcal{H}_0 = \HOD_{\{J_0\}}^{L(\Gamma_1)}$ via a forcing $\mathbb{P}$ such that $|\mathbb{P}|^{\mathcal{H}_0} = \Theta^{\mathcal{N}_0}$.
\end{corollary}

\begin{proof}
    Let $S_0 =(\Theta^{\omega})^{\mathcal{N}_0}$.
    By the Moschovakis Coding Lemma and since every set of reals in $\mathcal{N}_0$ is homogeneous (with measures on ordinals below $\Theta^{\Gamma_0}$), we can replace $\Gamma_0$ by $S_0$ in the definition of $\mathcal{N}_0$, i.e.
        \[
        \mathcal{N}_0 = \HOD_{\{J_0\} \cup \Gamma_0}^{L(\Gamma_1)} = \HOD_{\{J_0\} \cup S_0}^{L(\Gamma_1)} ~.
        \]
    Let $Q = \Ult(\mathcal{N}_0,J_0)$ be the $\R_1$-ultrapower of $\mathcal{N}_0$ and let $\pi = \pi^{\mathbf{P}}_{\emptyset,\R_1}$ be the according ultrapower embedding.
    Note that Corollary \ref{ZFC-core} implies 
        \[
        \pi(\mathbb{P}^{L(\Gamma_1)}(J_0,S_0)) = \mathbb{P}^{L(\Gamma_1)}(\emptyset,\pi(S_0)) ~,
        \]
    where $\mathbb{P}^{L(\Gamma_1)}(J,S)$ denotes the forcing from Definition \ref{vop-matrix-def} computed in $L(\Gamma_1)$.
    To see that the above equality holds, set
        \[
        X = \{(a,B) \mid a \in \Theta^{<\omega} , ~ B \subseteq \prod_{i<|a|} a(i)^{\omega} ,~ \forall b \in B : b^* = a\} \cap \mathcal{N}_0 ~,
        \]
    where $b^*(i)$ is the strict supremum of $b(i)$, and notice that
        \[
        \mathbb{P}^{L(\Gamma_1)}(J_0,S_0) = X \cap \OD_{\{J_0\}}^{L(\Gamma_1)}
        \]
    as well as
        \[
        \mathbb{P}^{L(\Gamma_1)}(\emptyset,\pi(S_0)) = \pi(X) \cap \OD^{L(\Gamma_1)} ~.
        \]
    By Corollary \ref{vop-bound2}, there is an $\OD^{L(\Gamma_1)}$ bijection between $\mathbb{P}^{L(\Gamma_1)}(\emptyset,\pi(S_0))$ and $\Theta^Q$.
    Any such bijection is in $Q^-$, by Lemma \ref{R-ult-PPR}.
    Hence, there is an $\OD_{\{J_0\}}^{L(\Gamma_1)}$ bijection between $\mathbb{P}^{L(\Gamma_1)}(J_0,S_0)$ and $\Theta^{\mathcal{N}_0}$, by Corollary \ref{ZFC-core}.
\end{proof}

Lastly, we record the following related fact.

\begin{lemma}\label{pw-definable}
    Suppose $\mathcal{N}_*$ is as above.
    Then, each element of $\mathcal{N}_0$ is definable in $\mathcal{N}_0$ from parameters in $\Gamma_0 \cup \HOD_{\{J_0\}}^{L(\Gamma_1)}$.
\end{lemma}

\begin{proof}
    We write $S_0 = (\Theta^{\omega})^{\mathcal{N}_0}$ and $\mathbb{P} = \mathbb{P}^{L(\Gamma_1)}(J_0,S_0)$.
    Let $g$ be $\Col{\omega}{S_0}$-generic.
    Fix $x \in \mathcal{N}_0$ and let $\dot{x} \in \HOD_{\{J_0\}}^{L(\Gamma_1)}$ be a hereditarily symmetric $\mathbb{P}$-name for $x$.
    Let $s \in [\omega]^{< \omega}$ witness that $\dot{x}$ is symmetric and pick an $\OD_{\{J_0\}}^{L(\Gamma_1)}$ bijection $\Phi : \mathbb{P} \to \Theta^{\Gamma_0}$.
    Let $v_g$ be as in Lemma \ref{Vopenka-main-lemma}.
    In $\mathcal{N}_0[g]$, we can compute $\Phi[v_g]$ from $\Phi$ and $g$.
    The function $\Phi$ is Ordinal definable in $\mathcal{N}_0$, by Corollary \ref{first-order-definitions}.
    Since $\dot{x}$ is $s$-symmetric, its evaluation by $\Phi[v_g]$ only depends on $g \rest s$.
    Moreover, we can compute $\dot{x}^{\Phi[v_g]}$ from $\dot{x}$ and $g \rest s$ in $\mathcal{N}_0$ in an ordinal definable way, since $\Col{\omega}{S_0}$ is homogeneous and ordinal definable in $\mathcal{N}_0$.
    Using the Moschovakis Coding Lemma we can replace $g \rest s$ by some $A \in \Gamma_0$.
\end{proof}

%% file: 45_quasi-factors.tex
\subsection{Quasi-factors}\label{qua-fac}

For this section, let us again fix a prescient sequence $\mathcal{N}_*$ of length $4$, and use the notation from Definition \ref{coh-seq}.
In later sections, we will consider ultrapowers of $\mathcal{H}_0 = \HOD_{\{J_0\}}^{L(\Gamma_1)}$ derived from $j_0 \rest \mathcal{H}_0$.
Given properties analogous to those of Definition \ref{factor}, we call these ultrapowers \emph{good quasi-factors}.
In general, it is not possible to extend such good quasi-factors to good factors of $\mathcal{N}_*$ (see Remark \ref{extend-quasi-factor-rmk}).
Nevertheless, the analysis of good factors from the previous two subsections applies to these ultrapowers with only minor modifications.
This is because the derived models of good quasi-factors, just like the derived models of good factors, sufficiently resemble $L(\Gamma_1)$, assuming $\mathcal{N}_*$ has sets of reals of high enough Wadge-rank within reach.

We write $\mathcal{H}_1$ for $j_0(\mathcal{H}_0)$, $\mathcal{H}_2$ for $j_1(\mathcal{H}_1)$, and so on.

\begin{definition}\label{quasi-factor}
    We say that $(\pi,Q,\sigma)$ is a \emph{good quasi-factor} of $\mathcal{N}_*$ if the following hold:
    \begin{enumerate}[(i)]
        \item $\pi : \mathcal{H}_0 \to Q$ and $\sigma : Q \to \mathcal{H}_1$ are elementary embeddings with $\sigma \circ \pi = j_0 \rest \mathcal{H}_0$,
        \item $\pi(\Theta^{\Gamma_1}) = \Theta^{\Gamma_1}$,
        \item $\sigma \rest (Q \cap V_{\pi(\Theta^{\Gamma_0})}) \in \mathcal{N}_1$, and
        \item $Q \cap V_{\Theta^{\Gamma_1}}$ is countable in $\mathcal{N}_2$.
    \end{enumerate}
\end{definition}

We have an analogue of Lemma \ref{dm-capturing} for good quasi-factors.
The proof carries over without notable modifications.

\begin{lemma}\label{dm-capturing2}
    Suppose $(\pi,Q,\sigma)$ is a good quasi-factor of $\mathcal{N}_*$ and $C \in \Gamma_1$ is within reach for $\mathcal{N}_*$.
    Then, for every $\alpha < \Theta^{\Gamma_1}$, in any forcing extension of $V$ where $\R_3$ is countable, there are elementary embeddings $i : Q \cap V_{\Theta^{\Gamma_1}} \to Q^*$ and $k : Q^* \to \mathcal{H}_2 \cap V_{\Theta^{\Gamma_3}}$, and a generic $h^*$ over $Q^*$ such that
    \begin{enumerate}[(i)]
        \item $\crit(i) > \alpha$,
        \item $k \circ i \rest \pi(\Theta^{\Gamma_0}) = j_1 \circ \sigma \rest \pi(\Theta^{\Gamma_0})$, and
        \item $h^*$ is a generic for the Levy collapse at a limit of Woodin cardinals in $Q^*$ such that, for the derived model $D$ associated to $h^*$, we have 
            \[
            \R^D = \R_3 \text{ and } j_2 \circ j_1 (C) \in D \subseteq L(\Gamma_3) ~.
            \]
    \end{enumerate}
\end{lemma}

Suppose $(\pi,Q,\sigma)$ is a good quasi-factor of $\mathcal{N}_*$.
Let $S_0 = (\Theta^{\omega})^{\mathcal{N}_0}$, let $\mathbb{Q} \in \mathcal{H}_0$ be such that there is an $\OD_{\{J_0\}}^{L(\Gamma_1)}$ isomorphism $\Phi : \mathbb{Q} \to \mathbb{P}^{L(\Gamma_1)}(J_0,S_0)$, and set $\mathbb{P} = \pi(\mathbb{Q})$. 
For any $\mathbb{P}$-generic $g$ over $Q$, we let $Q_g$ be the associated symmetric extension of $Q$, as in Lemma \ref{Vopenka-main-lemma}, and we let $\sigma_g = (\oc^{L(\Gamma_1)})^{-1} \circ \sigma \circ \oc^{L(\Gamma)}$.

\begin{definition}
    Suppose $Q,\sigma,g,Q_g,\sigma_g$ are as described above and let $\Gamma = \wp(\R)^{Q_g}$.
    The \emph{$\R_1$-extender derived from $\sigma,g$}, denoted by $J_{\sigma,g}$, is given by
    \[
    (A,B) \in J_{\sigma,g} \iff \exists \bar{\mu} \in Z : (S_{\bar{\mu}})^{L(\Gamma)} = A ~\wedge~ (S_{\sigma_g \circ \bar{\mu}})^{L(\Gamma_1)} = B ~,
    \]
where $Z$ denotes the set of homogeneity systems on ordinals ${<}\Theta^{\Gamma}$ in $L(\Gamma)$.
\end{definition}

\begin{remark}
    Note that $J_{\sigma,g}$ depends only on $\Gamma$ and $\sigma \rest \pi(\Theta^{\Gamma_0})$, and thus, $J_{\sigma,g}$ is in $L(\Gamma_1)$ whenever $\Gamma$ is.
\end{remark}

For the remainder of this subsection, we fix a good quasi-factor $(\pi,Q,\sigma)$, we let $\mathbb{P},g,Q_g,J_{\sigma,g}$ be as above, and we assume that $\wp(\R)^{Q_g}$ is countable in $\mathcal{N}_1$.

\begin{lemma}\label{induced-ext-is-Rext}
    $J_{\sigma,g}$ is an $\R_1$-extender with $\dom(J_{\sigma,g}) = \wp(\R)^{Q_g}$, and thus $(Q_g,J_{\sigma,g})$ is a real-extender pair.
\end{lemma}

\begin{proof}
    We will argue that
        \[
        \mathcal{N}_3 \models \text{``$j_2 \circ j_1(J_{\sigma,g})$ is an $\R_3$-extender with domain $\wp(\R)^{Q_g}$''} ~.
        \]
    We start by applying Lemma \ref{dm-capturing2} with sufficiently large $\alpha$, obtaining
        \[
        i : (V_{\Theta^{\Gamma_1}})^Q \to Q^* ,~ k : Q^* \to (V_{\Theta^{\Gamma_3}})^{\mathcal{N}_2} \text{ and } h^* ~.
        \]
    We may assume without loss of generality that $g \in \mathcal{N}_3$ and thus $g \in Q^*[h]$.
    Note that $g$ is generic over $Q^*$ and we get an associated symmetric extension $Q^*_g$ of $Q^*$ such that $\wp(\R)^{Q^*_g} = \wp(\R)^{Q_g}$.
    Letting $D$ be the derived model over $Q^*$ associated to $h^*$, we have that $D$ is also a derived model over $Q^*_g$.
    Then, for all sufficiently large $\lambda < \Ord \cap Q^*$, letting $\psi_{\lambda}$ be as in Claim \ref{psi}, we have
        \[
        Q^*_g \models \text{``$\psi_{\lambda}$ induces an $\R^D$-extender with domain $\wp(\R)$'' ~.}
        \]
    This is because, by Claim \ref{psi}, the statement is true for all sufficiently large $\lambda$ in $\mathcal{N}_0 \cap V_{\Theta^{\Gamma_1}}$.
    Let $J$ be the extender induced by $\psi_{\lambda}$ over $Q^*_g$.
    We finish this proof by showing that
        \[
        J = j_2 \circ j_1 (J_{\sigma,g}).
        \]
    Set $\Gamma = \wp(\R)^{Q_g}$ ($= \wp(\R)^{Q^*_g}$).
    Note that, for every $\lambda < \Theta^{\Gamma_1}$, by the proof of Lemma \ref{every-set-is-hom}, there is a function $F_{\lambda}$ in $Q$ that takes each ordinal code of $L(\Gamma)$ for a measure on an ordinal ${<}\Theta^{\Gamma}$ to a $\lambda$-complete measure in $Q$, and such that, for every homogeneity system $\bar{\mu} \in L(\Gamma)$ on an ordinal ${<}\Theta^{\Gamma}$, setting $\bar{\nu} = F_{\lambda} \circ \oc^{L(\Gamma)} \circ \bar{\mu}$, we have
        \[
        S_{\bar{\mu}}^{Q_g} = S_{\bar{\nu}}^{Q_g} ~.
        \]
    We also fix an elementary embedding $k_0 : Q \cap V_{\Theta^{\Gamma_1}} \to \mathcal{H}_2 \cap V_{\Theta^{\Gamma_3}}$ as in Claim \ref{replace-emb}, but for Lemma \ref{dm-capturing2} instead of Lemma \ref{dm-capturing}.
    In particular, $k_0 = k \circ i$, $k_0$ agrees with $j_1 \circ \sigma$ on $Q \cap V_{\Theta^{\Gamma}}$ and $k_0$ is in a suitably small Vop\v{e}nka extension of $\mathcal{H}_2$.
    Now, take any $(A,B) \in J_{\sigma,g}$.
    We have to show $J(A) = j_2 \circ j_1 (B)$.
    Fix a homogeneity system $\bar{\mu} \in L(\Gamma)$ on an ordinal ${<} \Theta^{\Gamma}$ such that $S_{\bar{\mu}}^{L(\Gamma)} = A$ and $S_{\bar{\nu}}^{L(\Gamma_1)} = B$, where $\bar{\nu} = (\oc^{L(\Gamma_1)})^{-1} \circ \sigma \circ \oc^{L(\Gamma)} \circ \bar{\mu}$.
    Setting $\bar{\alpha} = \oc^{L(\Gamma)} \circ \bar{\mu}$, we have 
        \[
        (S_{i(F_{\lambda}) \circ \bar{\alpha}})^{Q_g^*} = (S_{\bar{\mu}})^{Q^*_g} = A
        \]
    and hence,
        \[
        J(A) = S_{i(F_{\lambda}) \circ \bar{\alpha}, Q^*} \cap \R_3 ~.
        \]
    By Corollary \ref{up-down-corollary}, we get
        \[
        J(A) = S_{j_2 \circ k[i(F_{\lambda}) \circ \bar{\alpha}],\mathcal{N}_3} \cap \R_3 = S_{j_2 \circ k_0[F_{\lambda} \circ \bar{\alpha}],\mathcal{N}_3} \cap \R_3~.
        \]
    Let $\bar{\nu}' = (\oc^{L(\Gamma_3)})^{-1} \circ j_2 \circ k_0 \circ \bar{\alpha}$.
    Then,
        \[
        \mathcal{N}_3 \models S_{\bar{\nu}'} = S_{j_2 \circ k_0[F_{\lambda} \circ \bar{\alpha}]} ~,
        \]
    since the latter homogeneity system is $j_2(k_0(F_{\lambda})) \circ \oc^{L(\Gamma_3)} \circ \bar{\nu}'$.
    Finally, note that $\bar{\nu}' = j_2 \circ j_1 (\bar{\nu})$, since $k_0$ and $j_1 \circ \sigma$ agree on $\Theta^{\Gamma}$.
    Hence, we have
        \[
        j_2 \circ j_1 (B) = j_2 \circ j_1 (S_{\bar{\nu}}^{\mathcal{N}_1}) = S_{\bar{\nu}'}^{\mathcal{N}_3} = J(A) ~,
        \]
    and we are done.
\end{proof}

The proof of the next lemma is similar to that of the previous lemma, so we only sketch the proof.

\begin{lemma}\label{lsa-capturing-lemma}
    Let $Q' = \Ult(Q_g,J_{\sigma,g})$, let $\rho : Q_g \to Q'$ be the associated ultrapower embedding, and suppose  that $\Theta^{Q'}$ is well-founded.
    Set $\Gamma = \wp(\R)^{Q_g}$ and $\Omega = \wp(\R)^{Q'}$.
    Let $\bar{\mu}'$ be a homogeneity system in $L(\Omega)$ on some ordinal below $\Theta^{\Omega}$, suppose all measures of $\bar{\mu}'$ are in the range of $\rho$, and set $\bar{\mu} = \rho^{-1}[\bar{\mu}']$.
    Then,
        \[
        (S_{\bar{\mu}'})^{Q'} = (S_{\bar{\nu}})^{\mathcal{N}_1} ~,
        \]
    where
        \[
        \bar{\nu} = (\oc^{-1})^{L(\Gamma_1)} \circ \sigma \circ \oc^{L(\Gamma)} \circ \bar{\mu}~.
        \]
\end{lemma}

\begin{proof}[Proof sketch]
    Let $\lambda < \Theta^{\Gamma_1}$ be sufficiently large and let $F_{\lambda} \in Q$ be as in the proof of Lemma \ref{induced-ext-is-Rext}.
    Let $\eta \in (\Theta^{\Gamma},\lambda)$ be a limit of Woodin cardinals in $Q$, let $\R^*$ be the symmetric reals of a $\Lev{\omega}{\eta}$-extension of $Q_g$ and let $J$ be given by $\psi_{\lambda}$ (in the sense of Claim \ref{psi}).
    Set $Q^* = \Ult(Q_g,J)$ and let $\pi^* : Q_g \to Q^*$ be the associated ultrapower embedding.
    We have
        \[
        \forall \bar{\mu}^* \in Q^* \text{ on an ordinal } {<}\Theta^{Q^*} ~ \big( \bar{\mu}^* \subseteq \range(\pi^*) \Rightarrow(S_{\bar{\mu}^*})^{Q^*} = S_{F_{\lambda}\circ \bar{\beta},Q} \cap \R^* \big) ~,
        \]
    where $\bar{\beta} = \oc^{L(\Gamma)} \circ (\pi^*)^{-1} [\bar{\mu}^*]$.
    This follows from Corollary \ref{up-down-corollary} together with the property of $\pi^*(F_{\lambda})$.
    Apply Lemma \ref{dm-capturing2} to make all reals in $\R_3$ generic over an iterate of $Q_g$.
    Note that the analogue of the above observation holds for the iterate.
    Then, use this together with Corollary \ref{up-down-corollary} and the fact that, for all sufficiently large $\lambda$, $\psi_{\lambda}$ defines $j_2 \circ j_1(J_{\sigma,g})$, to see that $j_2 \circ j_1(S_{\bar{\mu}'}^{Q'}) = j_2 \circ j_1(S_{\bar{\nu}}^{\mathcal{N}_1})$.\footnote{Note that $j_2 \circ j_1 (Q')$ and $\Ult(Q_g,j_2 \circ j_1(J_{\sigma,g}))$ have the same sets of reals.}
    By elementarity of $j_2 \circ j_1$, get the claim.
\end{proof}

In light of the proof of Lemma \ref{induced-ext-is-Rext}, the arguments from Lemma $\ref{x-ult-PPR}$ and Lemma \ref{internalize-apt-def-order} apply also to good quasi-factors.
We get the following.

\begin{lemma}\label{quasi-factor-PPR}
    Suppose that $\mathcal{N}_*$ reaches $J_0$ and $J_{\sigma,g}$.
    Then,
        \[
        Q_g \cap \wp(\wp(\R)) = \mathcal{N}^{\Gamma_1}_{J_{\sigma,g}} \cap \wp(\wp(\R))
        \]
    and, setting $\eta = (\Theta^+)^{Q_g}$,
        \[
        (H_{\eta})^Q = (H_\eta)^{Q'} ~,
        \]
    where $Q' = \HOD_{\{J_{\sigma,g}\}}^{L(\Gamma_1)}$ and $H_{\eta} = \{x \mid |\trcl(x)| < \eta\}$.
\end{lemma}

Next, we give a generalization of Lemma \ref{R-ult-PPR} for good quasi-factors.
That is, we compute an appropriate initial segment of the ultrapower of $Q_g$ by $J_{\sigma,g}$.
Since it is not clear whether the ultrapower induced by $J_{\sigma,g}$ realizes back into $\mathcal{N}_1$, and thus produces a good factor, or even whether the restriction of the ultrapower embedding to $Q$ yields a good quasi-factor, we take a different approach than in the proof of Lemma \ref{R-ult-PPR}.
The main idea is that $\mathcal{N}_0$ can see how its ultrapower by $J_0$ sits inside $L(\Gamma_1)$ by consulting a derived model, provided $\mathcal{N}_*$ reaches sufficiently high Wadge ranks.
Moreover, the relevant information about the $J_0$-ultrapower can be expressed in a first-order way over $\mathcal{H}_0$, and thus transfers to $Q$, where it corresponds to information about the $J_{\sigma,g}$-ultrapower of $Q_g$.
The following definition guarantees that ordinal definability in the relevant derived models aligns sufficiently with ordinal definability in $L(\Gamma_1)$.
In particular, for the below lemma, we will need to guarantee that the derived model is correct about the $\wp(\wp(\R))$ of $\HOD_{\Omega}$, where $\Omega$ is the $\wp(\R)$ of the relevant $\R$-ultrapower.

\begin{definition}
    We say that $\mathcal{N}_*$ \emph{reaches beyond $J$} if there is a single set $A \in \Gamma_1$ within reach that witnesses that $\mathcal{N}_*$ reaches $J$, i.e., setting $\Gamma = \dom(J)$, for each $p \in (\Gamma \cup \{J\})^{<\omega}$ and every $X \in \wp(\Gamma) \cap \OD_{\{p\}}^{L(\Gamma_1)}$, there is $C \leq_{\R_1} A$ as in Definition \ref{reach-defs}.1.
\end{definition}

\begin{remark}
    In Lemma \ref{sc-to-cs-reach}, we actually proved that $\mathcal{N}_*$ reaches beyond $(J_0)_{\R_1}$ ($ = \id \rest \wp(\R)^{\Ult(\mathcal{N}_0,J_0)}$) and beyond $(J_0)_x$ for every $x \in \R_1$.
\end{remark}

As in the previous section, we write $\mathcal{N}_0^-$ for the set of all $x$ such that there is a surjection $f : \Gamma_0 \to \trcl(x)$ in $\mathcal{N}_0$.
We also write $\mathcal{H}_0^-$ for $\mathcal{H}_0 \cap \mathcal{N}_0^-$.
Note that
    \[
    \mathcal{H}_0^- = \bigl\{x \mid |\trcl(x)| \leq \Theta^{\Gamma_0} \bigr\}^{\mathcal{H}_0} ~.
    \]

Lemma \ref{R-ult-PPR} and Corollary \ref{ZFC-core} together with the proof of Lemma \ref{x-ult-PPR} yield the following.

\begin{lemma}
    Suppose $\mathcal{N}_*$ reaches $(J_0)_A$ for each $A \subseteq \R_1$ that is countable in $\mathcal{N}_1$ and $\mathcal{N}_*$ reaches beyond $(J_0)_{\R_1}$.
    Suppose $\lambda < \Theta^{\Gamma_1}$ is a sufficiently large limit of Woodin cardinals in $\mathcal{N}_0$, and let $D$ be the derived model over $\mathcal{N}_0$ at $\lambda$.
    Let $J$ be the extender induced by $\psi_{\lambda}$ over $\mathcal{N}_0$ (as in Claim \ref{psi}).
    Then, $\Ult(\mathcal{N}_0^-,J)$ is well-founded,
        \[
        D \models \wp(\wp(\R)) \cap \Ult(\mathcal{N}_0^-,J) = \wp(\wp(\R)) \cap \HOD_{\wp(\R) \cap \Ult(\mathcal{N}_0^-,J)}~
        \]
    and, setting $\pi' = \pi^{(\mathcal{N}_0^-,J)}_{\emptyset,\R^D}$,
        \[
        D \models \pi'(\mathcal{H}_0^-) = \bigl\{ x \mid |\trcl(x)| \leq \pi'(\Theta^{\Gamma_0}) \bigr\}^{\HOD} ~.
        \]
\end{lemma}

An argument as in the proof of Lemma \ref{induced-ext-is-Rext} shows that the previous lemma implies the following.

\begin{lemma}\label{quasi-factor-R-ult}
    Let $Q' = \Ult(Q_g,J_{\sigma,g})$, let $\pi' : Q_g \to Q'$ be the associated ultrapower embedding and set $\Omega = \wp(\R)^{Q'}$.
    Suppose that $\mathcal{N}_*$ reaches $(J_0)_A$ for each $A \subseteq \R_1$ that is countable in $\mathcal{N}_1$, as well as beyond $(J_0)_{\R_1}$ and beyond $\id \rest \Omega$.
    Then, $(\Theta^+)^{Q'}$ is well-founded,
         \[
        \wp(\wp(\R)) \cap Q' = \wp(\wp(\R)) \cap \HOD_{\Omega}^{L(\Gamma_1)}
        \]
    and
        \[
        \pi'\Bigl( \bigl\{ x \mid |\trcl(x)| \leq \Theta^{Q_g} \bigr\}^Q \Bigr) = \bigl\{ x \mid |\trcl(x)| \leq \Theta^{\Omega} \bigr\}^{\HOD^{L(\Gamma_1)}} ~.
        \]
\end{lemma}

%% file: 50_cof-omega.tex
In this subsection we argue that, assuming $V \models \Sealing$+"there is a supercompact cardinal and a proper class of inaccessible limits of Woodin cardinals", in every further forcing extension after a sufficiently large collapse forcing, the cofinality of the ordinal height of the $\uBp$ of that forcing extension is omega.
We can make sense of the ``ordinal height of $\uBp$'' as follows.
For $\mathcal{A} \subseteq \wp(\wp(\R))$, let 
    \[
    \eta^{\mathcal{A}} = \sup\{ \lh(R) \mid R\in \mathcal{A} \text{ is a pwo of } \Gamma_{\mathcal{A}}\} ~,
    \]
where $\Gamma_{\mathcal{A}} = \bigcup \mathcal{A}$.
We call $\cof(\eta^{\mathcal{A}})$ the cofinality of $\mathcal{A}$ and we write $\cof(\mathcal{A})$ for the cofinality of $\mathcal{A}$.
Below, we write $\eta$ for $\eta^{\wp(\wp(\R))}$.

\begin{remark}
    If $\AD +\DC_{\R}$ holds, we have $\eta = \Theta^+$, since, for all ordinals $\alpha$,
        \[
        \exists f : \wp(\R) \to \alpha ~ (f \text{ is surjective}) \iff \exists g : \Theta \to \alpha ~ (g \text{ is surjective}) ~.
        \]
    Moreover, $g$ can be constructed from $f$ in a definable way.
    Hence, for any set $J$ and any transitive model $N \models \AD^+$ such that $N = \HOD_{\Gamma \cup \{J\}}$, with $\Gamma = \wp(\R)^N$ and $\Gamma \in \OD_{\{J\}}$, we have
        \[
        \eta^N = (\Theta^N)^{+ \HOD_{\{J\}}}.
        \]
    In particular, this applies to the models of a
    prescient sequence.
\end{remark}

The following is the main theorem of this section, Theorem \ref{cof-thm} of the introduction.

\begin{theorem}\label{cof-omega-thm}
    Suppose there is a proper class of inaccessible limits of Woodin cardinals and $\kappa$ is a supercompact cardinal.
    Suppose $h$ is any generic over $V$ such that $(2^{\kappa})^V$ is countable in $V[h]$.
    Then,
        \[
        V[h] \models \cof(\uBp_{h}) = \omega ~.
        \]
\end{theorem}

To motivate the proof of the above theorem, we first prove a related result from a stronger large cardinal hypothesis.
The key ideas will carry over to the proof of the main theorem.

\begin{proposition}\label{cof-omega-prop}
    Suppose there is a proper class of inaccessible limits of Woodin cardinals and $\kappa$ is a super-almost-2-huge cardinal, i.e. for every ordinal $\lambda$, there is an elementary embedding $j : V \to M$ with $M$ transitive, $j(\kappa) > \lambda$, and such that $M^{<j^2(\kappa)} \subseteq M$.
    Let $g_0 \subseteq \Lev{\omega}{\kappa}$ be generic over $V$.
    Then,
        \[
        V[g_0] \models \cof(\uBp_{g_0}) = \omega ~.
        \]
\end{proposition}

\begin{proof}
    First, note that, since $\kappa$ is supercompact, $\wp(\R)^{L(\uBp_g)} = \uB_g$, as a consequence of Lemma \ref{dm-rep} and Lemma \ref{dm-seq} (see the proof of Theorem 1.19 in \cite{MuellerSargsyan2025}).
    Also note that $L(\uBp_{g_0}) \models \Treg$.\footnote{This follows by a generalization of Woodin's argument (see \cite{Woodin2024brink}).}
    Let $j : V \to M$ be an almost-2-hugeness embedding with $\crit(j) = \kappa$.
    Note that Corollary \ref{same-uBp} applies, since $j(\kappa)$ is a limit of Woodin cardinals.
    We thus have
        \[
        \uBp^{V[g_0]} = \uBp^{M[g_0]} ~.
        \]
    Take $g \supseteq g_0$ to be a generic for a sufficiently large Levy collapse, and let $\mathcal{N}_*$ be the prescient sequence of length 4 derived from $j^2,g$ as in Proposition \ref{ms-to-cs}.
    We use the notation of Proposition \ref{ms-to-cs}, and we write $\mathcal{H}_i = \HOD_{\{J_i\}}^{L(\Gamma_{i+1})}$.
    In particular, we have $M_1 = j(M)$ and $g_1 = g \rest  j^2(\kappa)$.
    Since $\Sealing$ holds in $M_1$ and Corollary \ref{same-uBp} applies to $j^2$, we have
        \[
        \wp(\wp(\R))^{\mathcal{N}_0} = \uBp^{M_1[g_0]} = \uBp^{V[g_0]} ~,
        \]
    and thus
        \[
        \mathcal{N}_0 \models \Treg ~.
        \]
    Let $\Gamma = \uB^{M[g \rest j(\kappa)]}$ and let $E$ be the (long) $\mathcal{H}_0$-extender of length $\Theta^{\Gamma}$ derived from $j \rest \mathcal{H}_0$.
    Note that $j \rest (\wp(\Theta^{\Gamma_0}) \cap  \mathcal{H}_0)$ is in $M$, by the closure of $M$, and thus in $M_1$, by the agreement of $M$ and $M_1$.
    Moreover, $E$ is hereditarily countable in $M_1[g_1]$, and thus $E$ is in $\mathcal{N}_1$ and $E$ is countable in $\mathcal{N}_1$.
    Set $Q = \Ult(\mathcal{H}_0,E)$ and let $\pi : \mathcal{H}_0 \to Q$ be the associated ultrapower embedding.
    Note that $\pi$ factors $j_0 \rest \mathcal{H}_0$ ($= j^2 \rest \mathcal{H}_0$), and let $\sigma : Q \to \mathcal{H}_1$ be the natural factor embedding, so that $\sigma \circ \pi = j_0\rest \mathcal{H}_0$.
    We want to see that $(\pi,Q,\sigma)$ is a good quasi-factor of $\mathcal{N}_*$.
    Since $E$ and $\mathcal{H}_0 \cap V_{\Theta^{\Gamma_1}}$ are countable in $\mathcal{N}_2$, so is $Q \cap V_{\Theta^{\Gamma_1}}$.
    Moreover, we have $\pi(\Theta^{\Gamma_1}) = \Theta^{\Gamma_1}$, for the same reason.
    Let $\tau : Q \to j(\mathcal{H}_0)$ be the embedding factoring $j \rest \mathcal{H}_0$, such that $\tau \circ \pi = j$.
    Such an embedding exists since $E$ was derived from $j \rest \mathcal{H}_0$.
    We have $\tau \rest \Theta^{\Gamma} = \id \rest \Theta^{\Gamma}$, since $\lh(E) = \Theta^{\Gamma}$.
    Moreover, $j(\Theta^{\Gamma_0}) = \Theta^{\Gamma}$, and hence, $\tau(\Theta^{\Gamma}) = \Theta^{\Gamma}$.
    In particular, we have
        \[
        \sigma \rest \pi(\Theta^{\Gamma_0}) = j(j) \rest \Theta^{\Gamma} \in L(\Gamma_1) ~.
        \]
    Thus, $(\pi,Q,\sigma)$ is indeed a good quasi-factor of $\mathcal{N}_*$.
    It follows from Corollary \ref{ZFC-core}, that $\Theta^{\Gamma_0}$ is inaccessible in $\mathcal{H}_0$, and thus $\Theta^{\Gamma}$ is inaccessible in both $j(\mathcal{H}_0)$ and $Q$.
    Therefore, we have
        \[
        Q \cap V_{\Theta^{\Gamma}} = j(\mathcal{H}_0)\cap V_{\Theta^{\Gamma}} ~.
        \]
    Next, we extend $(\pi,Q,\sigma)$ to a good factor of $\mathcal{N}_*$.
    Let $j^+ : V[g_0] \to M[g \rest j(\kappa)]$ be the lift-up of $j$ and similarly $j(j)^+ : M[g \rest j(\kappa)] \to M_1[g_1]$ be the lift-up of $j(j)$.
    Let $\mathbb{P} \in (V_{\Theta^{\Gamma_0} +2})^{\mathcal{H}_0}$ be the Vop\v{e}nka-type forcing, so that $\mathcal{N}_0$ is a symmetric extension of $\mathcal{H}_0$, as in Corollary \ref{Vopenka-card-cor}.
    Then, $j^+(\mathcal{N}_0)$ is a symmetric extension of $j(\mathcal{H}_0)$ via $j(\mathbb{P})$.
    Since $\wp(\wp(\R))^{j^+(\mathcal{N}_0)}$ is countable in $\mathcal{N}_1$, we can find, in $\mathcal{N}_1$, a suitable generic $h \subseteq j(\mathbb{P})$ over $j(\mathcal{H}_0)$ (see Lemma \ref{Vopenka-main-lemma}).
    Notice that $\pi(\mathbb{P}) = j(\mathbb{P})$ and $h$ is generic over $Q$.
    Let $Q_h$ be the associated symmetric extension of $Q$.
    Since the rank of $j(\mathbb{P})$ is below the critical point of $\tau$, the factor map $\tau$ lifts to $\tau^+ : Q[h] \to j(\mathcal{H}_0)[h]$ whose restriction to $Q_h$ is an elementary embedding into $j(\mathcal{N}_0)$.
    \begin{claim}
        $\wp(\R)^{Q_h} = \Gamma ~ (= \wp(\R)^{j^+(\mathcal{N}_0)})$.
    \end{claim}
    \begin{proof}[Proof of the claim]
        Let $\alpha = \Theta^{\Gamma}$.
        Since the models in question are models of $\AD_{\R}$, it suffices to show that
            \[
            (\alpha^{\omega})^{Q_h} = (\alpha^{\omega})^{j^+(\mathcal{N}_0)} ~.
            \]
        To see this, simply note that $j(\mathcal{H}_0)[h]$ can decode each member of $(\alpha^{\omega})^{j^+(\mathcal{N}_0)}$ from $h$, and, in the same way, $Q[h]$ decodes each member of $(\alpha^{\omega})^{Q_h}$ from $h$.
    \end{proof}
    It now follows from Lemma \ref{pw-definable}, that 
        \[
        j^+[\mathcal{N}_0] \subseteq \tau^+[Q_h] ~,
        \]
    and thus, $\pi$ lifts to $\pi^+ : \mathcal{N}_0 \to Q_h$.
    Setting $\sigma^+ = j(j)^+ \circ \tau^+ \rest Q_h$, we have that $(\pi^+,Q_h,\sigma^+)$ is a good factor of $\mathcal{N}_*$ with $\wp(\R)^{Q_h}$ countable in $\mathcal{N}_1$.
    By Corollary \ref{almost-huge-reach-corollary}, $\mathcal{N}_*$ reaches $\sigma^+ \rest \wp(\R)^{Q_h}$ ($=j(j)^+ \rest \Gamma$), and thus, we can apply Lemma \ref{x-ult-PPR} to $(\pi^+,Q_h,\sigma^+)$ to see that 
        \[
        \wp(\wp(\R))^{Q_h} = \uBp^{M_1[g \rest j(\kappa)]} ~,
        \]
    and thus
        \[
        \wp(\wp(\R))^{Q_h} = \wp(\wp(\R))^{j^+(\mathcal{N}_0)}~.
        \]
    In particular, 
        \[
        \eta^{Q_h} = \eta^{j^+(\mathcal{N}_0)} = j(\eta^{\uBp_{g_0}}) ~.
        \]
    Finally, note that 
    \begin{itemize}
        \item $\eta^{\mathcal{N}_0}$ is countable in $M[g \rest j(\kappa)]$,
        \item $\eta^{Q_h} = (\Theta^{Q_h})^{+ Q}$, and
        \item all generators of $E$ are below $\Theta^{Q_h}$.
    \end{itemize}
    Thus, $\pi " \eta^{\mathcal{N}_0}$ is a countable cofinal subset of $\eta^{Q_h}$ in $M[g \rest j(\kappa)]$.
    In particular,
        \[
        M[g \rest j(\kappa)] \models \cof(j(\uBp_{g_0})) = \omega ~,
        \]
    and, by elementarity, the claim of the proposition follows.
\end{proof}
    
We now turn to the proof of Theorem \ref{cof-omega-thm}.
In contrast to the proof of Proposition \ref{cof-omega-prop}, we will work with a prescient sequence $\mathcal{N}_*$ that is derived from a sufficiently supercompact embedding $j : V \to M$ that is not even necessarily almost-huge.
As in the proof of Proposition \ref{cof-omega-prop}, our goal is to construct an appropriate good quasi-factor $(\pi,Q,\sigma)$, by applying an extender $E$ to $\mathcal{H}_0$.
The model $Q$ will be such that, for some generic $k$, the $\wp(\wp(\R))$ of the associated symmetric extension $Q_k$ is precisely $\uBp_h$, for $h$ as in the statement of the theorem.
The obvious obstacle that arises when working without almost-hugeness is ensuring that $\mathcal{N}_*$ reaches the $\R$-extender associated to the good quasi-factor.
We overcome this by taking $E$ to be derived from an embedding $i_0$ as in Lemma \ref{dm-seq}, which ensures that $E$ exists in an extension of $M[h]$ by a suitably small forcing, and thus allows us to invoke Corollary \ref{sealing-reach-corollary}. 

\begin{proof}[Proof of Theorem \ref{cof-omega-thm}]
    Fix $h$ as in the statement of the theorem.
    Let $j : V \to M$ be a $\lambda$-supercompactness embedding with $\crit(j) = \kappa$ and $\lambda$ a sufficiently large inaccessible limit of Woodin cardinals such that $h$ is a $\lambda$-generic and $\uBp^{M[h]} = \uBp^{V[h]}$.
    We apply Lemma \ref{dm-seq} with $h_0 = h$ and $h_1 = \emptyset$, obtaining an elementary embedding $i : V \to M'$ and a generic filter $h'$ over $M'$ such that $\uBp^{M'[h']} = \uBp^{V[h]}$. (The embedding $i$ is the embedding $i_0$ from \ref{dm-seq}, and $h'$ is $k$ from $\ref{dm-seq}$.)
    By Remark \ref{dm-seq-rmk}, we can choose $i$ such that there is a factor embedding $\sigma' : M' \to M$, i.e. $j = \sigma' \circ i$.
    Let $l \subseteq \Col{\omega_1}{\uB_h}$ such that $i,h',\sigma'$ are in $V[h][l]$, and let $g$ be a generic over $V$ for a sufficiently large Levy collapse, such that $g \rest \kappa = h' \rest \kappa$ and such that $h,l \in V[g \rest \lambda]$.
    As in the proof of Proposition \ref{cof-omega-prop}, we have, $\wp(\R)^{L(\uBp_{g \rest \kappa})} = \uB_{g \rest \kappa}$ and $L(\uBp_{g \rest \kappa}) \models \Treg$.
    Let $\mathcal{N}_*$ be the prescient sequence derived from $j,g$.
    Set $\Gamma = \uB^{V[h]}$ ($=\uB^{M'[h']}$), let $E$ be the long extender with length $\Theta^{\Gamma}$ derived from $i \rest \mathcal{H}_0$, let $Q = \Ult(\mathcal{H}_0,E)$ be the ultrapower with ultrapower embedding $\pi : \mathcal{H}_0 \to Q$.
    Let $\tau : Q \to i(\mathcal{H}_0)$ be the factor embedding, and set $\sigma = \sigma' \circ \tau$.
    By the closure of $M[g \rest \lambda]$, we have that $E$ and $\sigma' \rest \Theta^{\Gamma}$ are in $M[g \rest \lambda]$.
    Then, $E$ is coded as a real in $M[g \rest j(\kappa)]$ and $\sigma' \rest \Theta^{\Gamma}$ is coded as a countable subset of $\Theta^{\Gamma_1}$ in $M[g \rest j(\kappa)]$, and thus $E$ and $\sigma' \rest \Theta^{\Gamma}$ are in $L(\Gamma_1)$.
    As in the proof of Proposition \ref{cof-omega-prop}, we have $\tau(\Theta^{\Gamma}) = \Theta^{\Gamma} = \pi(\Theta^{\Gamma_0})$, $\tau \rest \Theta^{\Gamma} = \id \rest \Theta^{\Gamma}$ and $Q \cap V_{\Theta^{\Gamma}} =  i(\mathcal{H}_0) \cap V_{\Theta^{\Gamma}}$.
    In particular, $\sigma \rest \pi(\Theta^{\Gamma_0})$ is in $L(\Gamma_1)$, and thus $(\pi,Q,\sigma)$ is a good quasi-factor.
    Let $i^+ : V[h' \rest \kappa] \to M'[h']$ be the lift-up of $i$, and let $k$ be a Vop\v{e}nka generic over $i(\mathcal{H}_0)$ so that $i^+(\mathcal{N}_0)$ is the symmetric extension associated to $k$.
    As in the proof of Proposition \ref{cof-omega-prop}, $k$ is generic over $Q$ and, letting $Q_k$ be the associated symmetric extension, we have
        \[
        \wp(\R)^{Q_k} = \wp(\R)^{i^+(\mathcal{N}_0)} = \Gamma ~.
        \]
    Note that $\Gamma = \uB^{M[h]}$, and hence, there is a natural $\R_1$-extender $J : \Gamma \to \Gamma_1$ given by the uB-representations in $M[h]$.
    Let $J_{\sigma,k}$ be the $\R$-extender induced by $\sigma,k$ as in Lemma \ref{induced-ext-is-Rext}.
    \begin{claim}
        $J_{\sigma,k} = J$.
    \end{claim}
    \begin{proof}[Proof of the claim]
        Fix $A \in \Gamma$.
        Let $\bar{\mu}$ be a homogeneity system in $L(\Gamma)$ on an ordinal ${<} \Theta^{\Gamma}$, such that $S_{\bar{\mu}}^{L(\Gamma)} = \R^{L(\Gamma)} \setminus A$, let $\alpha$ be a limit member of the Solovay sequence of $L(\Gamma)$ such that $\alpha > \sup(\oc^{L(\Gamma)} \circ \bar{\mu})$, and let $F$ be an $\alpha$-upwards flipping function of $L(\Gamma)$ acting on all measures of $\bar{\mu}$.
        In particular, $F$ is definable from some ordinal $\xi$ in $L(\Gamma)$, and we let $\sigma'(F)$ be given by the same definition using parameter $\sigma'(\xi)$ in $L(\Gamma_1)$.
        Note that $(F \circ \bar{\mu}) \rest \HOD^{L(\Gamma)}$ is $\alpha$-generic over $\HOD^{L(\Gamma)}$, and hence,
            \[
            S_{F \circ \bar{\mu},\HOD^{L(\Gamma)}} \cap \R^{L(\Gamma)} = A ~,
            \]
        by Lemma \ref{uw-flipping-HOD}.
        By homogeneity of the Levy collapse and elementarity of $\sigma'$, we see that there are infinitely many Solovay sequence members of $L(\Gamma_1)$ in the interval $(\sigma'(\sup(\oc^{L(\Gamma)} \circ \bar{\mu})),\sigma'(\alpha))$, and thus $\sigma' [F \circ \bar{\mu} \rest \HOD^{L(\Gamma)}]$ is $\sigma'(\alpha)$-generic over $\HOD^{L(\Gamma_1)}$.
        Set $\bar{\nu} = \sigma' [F \circ \bar{\mu} \rest \HOD^{L(\Gamma)}]$.
        Note that 
            \[
            S_{\bar{\nu},\HOD^{L(\Gamma_1)}} \cap \R^{L(\Gamma)} = A ~,
            \]
        by Corollary \ref{up-down-corollary}.
        Let $\bar{\gamma} = \sigma'[\oc^{L(\Gamma)} \circ \bar{\mu}]$, so that $(\sigma'(F) \circ (\oc^{L(\Gamma_1)})^{-1} \circ \bar{\gamma} ) \rest \HOD^{L(\Gamma_1)} = \bar{\nu}$.
        Note that $\bar{\gamma} \in V[h][l]$, since $\Gamma = \uB_h$ and $\sigma'$ is in $V[h][l]$.
        Since $l$ is a generic for a countably closed forcing, we get $\bar{\gamma} \in V[h]$, and hence, $\bar{\gamma} \in M[h]$, by the closure of $M[h]$.
        Take $\beta$-absolutely complementing trees $(S,T)$ in $\HOD_{\{\bar{\gamma}\}}^{L(\Gamma_1)}$ such that
            \[
            \HOD_{\{\bar{\gamma}\}}^{L(\Gamma_1)} \models \text{``$S$ is a homogeneous tree as witnessed by $\bar{\nu}$''}~,
            \]
        with $\beta$ a sufficiently large inaccessible in $\HOD_{\{\bar{\gamma}\}}^{L(\Gamma_1)}$ such that every real of $L(\Gamma_1)$ is $\beta$-generic over $\HOD_{\{\bar{\gamma}\}}^{L(\Gamma_1)}$.
        Note that $S,T$ are in $M[h]$, and there they are ${<}j(\kappa)$-absolutely complementing, and such that $p[S]^{M[h]} = S_{\bar{\nu},\HOD^{L(\Gamma_1)}} \cap \R_h = A$.
        In particular, we may use $S$ to compute $J(A)$.
        We get
            \[
            J(A) = p[S]^{M_1[g_1]} = S_{\bar{\nu},\HOD^{L(\Gamma_1)}} \cap \R_1 = (S_{(\sigma'(F) \circ (\oc^{L(\Gamma_1)})^{-1} \circ \bar{\gamma}})^{L(\Gamma_1)} = J_{\sigma,k}(A) ~,
            \]
        where, for the third equality, we use Lemma \ref{uw-flipping-HOD}.
    \end{proof}
    
    Notice that $\uBp^{M[h]} = \uBp^{V[h]}$, by Corollary \ref{same-uBp}, and $\wp(\R)^{L(\uBp_h)} = \uB_h$ by Theorem \ref{uBp-weak-sealing}.
    Hence, by Lemma \ref{basic-uBp-lemma}, we have
        \[
        \wp(\wp(\R))^{\mathcal{N}_J^{\Gamma_1}} = \uBp_h~.
        \]
    We want to apply Lemma \ref{quasi-factor-PPR} to see that $\wp(\wp(\R))^{Q_k} = \uBp_h$.
    We need that $\mathcal{N}_*$ reaches $J_0$ and $J_{\sigma,k}$.
    That $\mathcal{N}_*$ reaches $J_0$ follows directly from Lemma \ref{sc-to-cs-reach}, and since $J_{\sigma,k} = J$, we can argue as in the proof of Lemma \ref{sc-to-cs-reach} to see that $\mathcal{N}_*$ reaches $J_{\sigma,k}$.
    Hence, we may apply Lemma \ref{quasi-factor-PPR}, and we get
        \[
        \wp(\wp(\R))^{Q_k} = \wp(\wp(\R))^{\mathcal{N}_J^{\Gamma_1}} = \uBp_h ~,
        \]
    Finally, we can argue as in the proof of Proposition \ref{cof-omega-prop} to see that $\pi[ \eta^{\uBp_{g \rest \kappa}}]$ is cofinal in $\eta^{\uBp_h}$.
    Since $\pi$ lives in an extension of $V[h]$ by a countably closed forcing, we are done. 
\end{proof}

%% file: 60_lsa.tex
Below we define LSA and the notion of fullness in which we are interested.
        
\begin{definition}
    \leavevmode
    \begin{enumerate}
        \item The \emph{Largest Suslin Axiom} (LSA) states that there is a largest Suslin cardinal $\zeta$ and $\zeta$ is a member of the Solovay sequence.
        \item We say that $\Gamma \subseteq \wp(\R)$ is an \emph{LSA-pointclass} (resp. \emph{$\AD_{\R}$-pointclass}) if $L(\Gamma) \cap \wp(\R) = \Gamma$ and $L(\Gamma) \models $LSA (resp. $\AD_{\R}$).
        \item We say that $\Gamma \subseteq \wp(\R)$ is \emph{$\OD_{\R}$-full} if
            \[
            \wp(\R) \cap \OD_{\R \cup \Gamma} \subseteq \Gamma ~.
            \]
    \end{enumerate}
\end{definition}

To prove that the models we want to consider satisfy LSA, we use the following lemma.

\begin{lemma}[$AD^+$ + $V = L(\wp(\R))$]\label{LSA-lemma}
    Suppose $\neg \AD_{\R}$ and each Suslin-co-Suslin set of reals is a member of an $\OD_{\R}$-full $\AD_{\R}$-pointclass.
    Then, the Largest Suslin Axiom holds.          
\end{lemma}

\begin{proof}
    Since $\AD_{\R}$ fails there is a largest Suslin cardinal $\zeta$ and a largest member of the Solovay sequence $\theta_*$.
    Since $\AD^+$ holds, $\theta_*$ is a Suslin cardinal.
    Now, assume towards contradiction that $\theta_* < \zeta$.
    Note that $\mathcal{S}_{\theta_*}$, the pointclass of $\theta_*$-Suslin sets, is not self-dual.
    Hence, there is some $A \in \mathcal{S}_{\theta_*} \setminus \Check{\mathcal{S}}_{\theta_*}$.
    Since $\theta_* < \zeta$, we have $\mathcal{S}_{\theta_*} \cup \Check{\mathcal{S}}_{\theta_*} \subseteq \mathcal{S}_{\zeta}$, and in particular $A$ is Suslin-co-Suslin.
    Let $\Gamma$ be a $\OD_{\R}$-full $\AD_{\R}$-pointclass containing $A$.
    Now, $A$ is Suslin-co-Suslin in $L(\Gamma)$, and hence $\Theta^{\Gamma} > \theta_*$.
    But $\Gamma$ is $\OD_{\R}$-full, and so $\Theta^{\Gamma}$ is on the Solovay sequence - contradiction!
\end{proof}

The following is our main theorem, Theorem \ref{main-thm} of the introduction.

\begin{theorem}\label{full-LSA}
    Suppose there are a proper class of inaccessible limits of Woodin cardinals and a supercompact cardinal.
    Then, for each $D \in \uB$,
        \[
        L(\uB) \models \text{``there is an $\OD_{\R}$-full LSA-pointclass that contains $D$''} .
        \]
\end{theorem}

\begin{remark}
    A proper class of inaccessible limits of Woodin cardinals is more than enough here.
    Our arguments still apply if one only assumes a proper class of Woodin cardinals plus two inaccessible limits of Woodin cardinals above a supercompact cardinal.
\end{remark}
 
\begin{proof}[Proof of Theorem \ref{full-LSA}]
    Since $\Sealing$ holds and the conclusion concerns a first-order statement of $L(\uB)$, it suffices to show the conclusion holds in $V[h]$ where $h$ is $\Col{\omega}{2^\kappa}$-generic.
    Set $\Gamma = \uB_h$ and let $C_h$ be the Chang-over-uBp model of $V[h]$ (Definition \ref{Chang-over-uBp}).
    Note that $\wp(\R)^{C_h} = \Gamma$, by Theorem \ref{Chang-weak-sealing}.
    
    We return to the set up of the proof of Theorem \ref{cof-omega-thm}:
    \begin{itemize}
        \item $j : V \to M$ is a $\lambda$-supercompactness embedding with $\crit(j) = \kappa$ and $\lambda$ a sufficiently large inaccessible limit of Woodin cardinals;
        \item $i : V \to M'$ and a generic $h'$ over $M'$ are such that $\uBp^{M'[h']} = \uBp^{V[h]}$, given by Lemma \ref{dm-seq};
        \item $\sigma' : M' \to M$ is the associated factor embedding (see Remark \ref{dm-seq-rmk});
        \item $l \subseteq \Col{\omega_1}{\uB_h}$ is generic over $V$ such that $i,h',\sigma'$ are in $V[h][l]$, and $g$ is a generic over $V$ for a sufficiently large Levy collapse, such that $g \rest \kappa = h' \rest \kappa$ and such that $h,l \in V[g \rest \lambda]$,
        \item $\mathcal{N}_*$ is the prescient sequence derived from $j,g$,
        \item $\Gamma = \uB^{V[h]}$ ($=\uB^{M'[h']}$),
        \item $E$ is the length-$\Theta^{\Gamma}$-extender derived from $i \rest \mathcal{H}_0$,
        \item $Q = \Ult(\mathcal{H}_0,E)$ with ultrapower embedding $\pi : \mathcal{H}_0 \to Q$ and factor embedding $\sigma : Q \to \mathcal{H}_1$.
        \item $k$ is a Vop\v{e}nka generic for $Q$ such that for the symmetric extension $Q_k$ we have $\wp(\R)^{Q_k} = \Gamma$,
        \item $J_{\sigma,k} : \Gamma \to \Gamma_1$, the $\R_1$-extender induced by $\sigma,k$, agrees with the Sealing-embedding from $M[h]$ to $M[g \rest j(\kappa)]$.
    \end{itemize}
    Setting $s =\pi[\mathcal{H}_0^-]$, consider the following pointclass $\Omega \subseteq \Gamma$:
        \[
        \Omega = \Gamma \cap \OD_{\R \cup \{W_h,s,D\}}^{C_h} ~,
        \]
    where $W_h$ is $W$ as in Definition \ref{Chang-over-uBp} but computed in $V[h]$.
    Note that $\AD_{\R}$ fails in $L(\Omega)$, since $\Unif$ fails in $L(\Omega)$ (by Solovay's argument that $\Unif$ fails in $L(\R)$).
    Furthermore, $\Omega$ is $\OD_{\R}$-full in $L(\Gamma)$, since $L(\Gamma)$ is ordinal definable in $C_h$.
    It remains to show that the second part of the hypothesis of Lemma \ref{LSA-lemma} holds in $L(\Omega)$, i.e. that each Suslin-co-Suslin set of reals in $L(\Omega)$ is in an $\OD_{\R}$-full pointclass of $L(\Omega)$.
    Notice that $W_h(\emptyset)$ well-orders $Q^- = \{x \mid |\trcl(x)| \leq \Theta^{Q_k}\}^Q$, and hence we get according Skolem functions for $Q^-$.
    Now, fix an $A \in \Omega$ which is Suslin-co-Suslin in $L(\Omega)$.
    We will show that
        \[
        L(\Gamma) \models \text{``$A$ is in an $\OD_{\R}$-full $\AD_{\R}$-point class''} ~.
        \]
    By \cite{MartinSteel2008}, in $L(\Gamma)$, there is a homogeneity system $\bar{\mu} \in \OD_{\Omega}^{L(\Gamma)}$ on some ordinal below $\Theta^{\Gamma}$ such that $\bar{\mu}$ projects to $A$.
    Set $\bar{\alpha} = \oc^{L(\Gamma)}[\bar{\mu}]$.
    Let $X \prec Q^-$ be the Skolem hull of $\bar{\alpha} \cup \pi"\mathcal{H}_0^-$,
        \[
        X = \Hull^{Q^-}(\bar{\alpha} \cup \pi"\mathcal{H}_0^- )
        \]
    where $\mathcal{H}_0^- = \{x \mid |\trcl(x)| \leq \Theta^{\Gamma_0}\})^{\mathcal{H}_0}$.
    Then, let $M_X^-$ be the transitive collapse of $X$ with uncollapse map $\upsilon_x : M_X^- \to Q^-$ and let $\pi_X^- = \upsilon_x^{-1} \circ \pi \rest \mathcal{H}_0^-$.
    Let $\eta_X = M_X^- \cap \Ord$ and let $E_X$ be the extender of length $\eta_X$ derived from $\pi_{X}^-$.
    Then, set 
        \[
        M_X = \Ult(\mathcal{H}_0,E_X)
        \]
    with ultrapower embedding $\pi_X : \mathcal{H}_0 \to M_X$.
    Since $\pi"\mathcal{H}_0^-$ is $\in$-cofinal in $Q^-$,  the range of $\pi_X^-$ is $\in$-cofinal in $M_X^-$.
    Thus, we have 
        \[
        M_X^- = \{x \mid |\trcl(x)| < \eta_X \}^{M_X}
        \]
    and $\pi_X \rest \mathcal{H}_0^- = \pi_X^-$.
    Moreover, there is a natural factor embedding $\sigma'_X : M_X \to Q$ given by $\pi_X(f)(a) \mapsto \pi(f)(\upsilon_X(a))$ with the property that $\sigma'_X \circ \pi_X = \pi$.
    We set $\sigma_X = \sigma \circ \sigma'_X$ to obtain an elementary embedding $\sigma_X : M_X \to \mathcal{H}_1$.
    We claim that $(\pi_X,M_X,\sigma_X)$ is a good quasi-factor of $\mathcal{N}_*$.
    Indeed, just notice that $\sigma'_X \rest (M_X \cap  V_{\pi_X(\Theta^{\Gamma_0})})$ and $E_X$ are coded as elements of $\R_1$.
    Since $(\pi,Q,\sigma)$ is a good quasi-factor, it follows that $(\pi_X,M_X,\sigma_X)$ also is a good quasi-factor.
    Notice that $M_X^- \in L(\Gamma)$, and hence, we can fix a Vop\v{e}nka generic $k_X \in L(\Gamma)$ for $M_X$ as in \ref{induced-ext-is-Rext}, and let $J_X$ be the $\R_1$-extender induced by $k_X,\sigma_X$.
    Similarly, let $J_X'$ be induced by $k_X,\sigma_X'$ in the same way but in $L(\Gamma)$.\footnote{Besides $k_X$, we only need $\sigma_X' \rest (M_X \cap V_{\pi_X(\Theta^{\Gamma_0}))})$ to compute $J_X'$, which is coded as a member of $\Gamma$. This is the crucial application of the fact that $\wp(\R)^{C_h} = \uB_h$.}
    Let $j_{h,g_1}$ be the Sealing embedding from $M[h]$ to $M[g \rest j(\kappa)]$.
    Since $j_{h,g_1} \rest \Gamma = J_{\sigma,k}$ (see the proof of Theorem \ref{cof-omega-thm}) and $\sigma_X = \sigma \circ \sigma'_X$, we have $j_{h,g_1}(J_X') = J_X$ and $J_X = J_{\sigma,k} \circ J_X'$.
    We can argue as in the proof of Theorem \ref{cof-omega-thm} to see that $\mathcal{N}_*$ has sets of reals of high enough Wadge ranks within reach, and hence we can apply Lemma \ref{quasi-factor-R-ult} to see that $\Gamma_{J_X} = \{B \in \Gamma_1 \mid \exists C : B \leq_{\R_1} J_X(C)\}$ is $\OD_{\R}$-full in $L(\Gamma_1)$.
    It follows that $\Gamma_{J_X'} = \{B \in \Gamma \mid \exists C : B \leq_{\R_h} J_X'(C)\}$ is $\OD_{\R}$-full in $L(\Gamma)$.
    Moreover, since $J_X' \in \OD_{\R \cup \{W_h,s,D\}}^{C_h}$, we have $\Gamma_{J_X'} \subseteq \Omega$.
    It remains to show that $A \in \Gamma_{J_X'}$ or equivalently that $J_{\sigma,k}(A) \in \Gamma_{J_X}$.
    But this follows readily from Lemma \ref{lsa-capturing-lemma}, noting that, by the Coding Lemma, $\pi_{J_X}[\upsilon_X^{-1}[\bar{\alpha}]] \in L(\Gamma_{J_X})$, where $\pi_{J_X}$ is the ultrapower embedding associated to $J_X$.
    \end{proof}

    \begin{remark}\label{extend-quasi-factor-rmk}
        It follows from the above proof that not every good quasi-factor can be extended to a good factor.
        To see this, simply replace $\bar{\alpha}$ by $\{\alpha\}$ with $\alpha$ in the interval $(\Theta^{\Omega},\Theta^{\Gamma})$, assume that the resulting good quasi-factor extends to a good factor, and note that $\Gamma_{J_X'} \subseteq \Omega$ contradicts the fact that $\Gamma_{J_X'}$ must contain a set of reals of Wadge-rank $\alpha$.
    \end{remark}

%% file: ref.bib
@book{LarsonAD,
  title = {Extensions of the Axiom of Determinacy},
  author = {Larson, Paul B.},
  isbn = {978-1470472108},
  url = {},
  year = {2023},
  publisher = {American Mathematical Society},
  }

@book{KaragilaLN,
  title = {Forcing \& Symmetric Extensions},
  author = {Karagila, Asaf},
  isbn = {},
  url = {https://karagila.org/files/Forcing-2023.pdf},
  year = {2025},
  publisher = {},
  }

@article{SteelTrangSigma1refl,
  title={AD+, derived models, and $\Sigma$1-reflection},
  author={Steel, JR and Trang, Nam},
  journal={available at math. cmu. edu/~ namtrang},
  year={2010}
}

@article{LevySolovay1967,
	title = {Measurable cardinals and the continuum hypothesis},
	volume = {5},
	issn = {1565-8511},
	url = {https://doi.org/10.1007/BF02771612},
	doi = {10.1007/BF02771612},
	pages = {234--248},
	number = {4},
	journaltitle = {Israel Journal of Mathematics},
	shortjournal = {Israel Journal of Mathematics},
	author = {Lévy, A. and Solovay, R. M.},
	date = {1967-10-01},
}

@Inbook{Neeman2010,
author="Neeman, Itay",
editor="Foreman, Matthew
and Kanamori, Akihiro",
title="Determinacy in $L(\R)$",
bookTitle="Handbook of Set Theory",
year="2010",
publisher="Springer Netherlands",
address="Dordrecht",
pages="1877--1950",
isbn="978-1-4020-5764-9",
doi="10.1007/978-1-4020-5764-9_23",
url="https://doi.org/10.1007/978-1-4020-5764-9_23"
}

@article{Steel2007,
  title={A stationary-tower-free proof of the derived model theorem},
  author={Steel, John R},
  journal={Contemporary Mathematics},
  volume={425},
  pages={1--8},
  year={2007},
  publisher={Providence, RI: American Mathematical Society}
}

@article{Hamkins1998,
author = {Hamkins, Joel and Woodin, W.},
year = {1998},
month = {09},
pages = {},
title = {Small forcing creates neither strong nor Woodin cardinals},
volume = {128},
journal = {Proceedings of the American Mathematical Society},
doi = {10.1090/S0002-9939-00-05347-8}
}

@Inbook{Steel2010,
author="Steel, John R.",
editor="Foreman, Matthew
and Kanamori, Akihiro",
title="An Outline of Inner Model Theory",
bookTitle="Handbook of Set Theory",
year="2010",
publisher="Springer Netherlands",
address="Dordrecht",
pages="1595--1684",
isbn="978-1-4020-5764-9",
doi="10.1007/978-1-4020-5764-9_20",
url="https://doi.org/10.1007/978-1-4020-5764-9_20"
}

@inproceedings{Steel2009,
  title={The derived model theorem},
  author={Steel, John R},
  booktitle={Logic Colloquium 2006},
  volume={32},
  pages={280--327},
  year={2009},
  organization={Cambridge University Press Cambridge}
}

@inbook{MartinSteel2008,
    place={Cambridge},
    series={Lecture Notes in Logic},
    title={The tree of a Moschovakis scale is homogeneous},
    booktitle={Games, Scales and Suslin Cardinals: The Cabal Seminar, Volume I},
    publisher={Cambridge University Press},
    author={Martin, Donald A. and Steel, John R.}, editor={Kechris, Alexander S. and Löwe, Benedikt and Steel, John R.},
    year={2008}, pages={404–420},
    collection={Lecture Notes in Logic}
    }

@InProceedings{KKMW1981,
author="Kechris, Alexander S.
and Kleinberg, Eugene M.
and Moschovakis, Yiannis N.
and Woodin, W. Hugh",
editor="Kechris, Alexander S.
and Martin, Donald A.
and Moschovakis, Yiannis N.",
title="The axiom of determinacy, strong partition properties and nonsingular measures",
booktitle="Cabal Seminar 77 -- 79",
year="1981",
publisher="Springer Berlin Heidelberg",
address="Berlin, Heidelberg",
pages="75--99",
isbn="978-3-540-38422-9"
}

@article{Karagila2019,
    title={ITERATING SYMMETRIC EXTENSIONS},
    volume={84},
    DOI={10.1017/jsl.2018.73},
    number={1},
    journal={The Journal of Symbolic Logic},
    author={KARAGILA, ASAF},
    year={2019},
    pages={123–159}
    }

@misc{MuellerSargsyan2025,
      title={Towards a generic absoluteness theorem for Chang models}, 
      author={Sandra Müller and Grigor Sargsyan},
      year={2025},
      eprint={2304.07623},
      archivePrefix={arXiv},
      primaryClass={math.LO},
      url={https://arxiv.org/abs/2304.07623}, 
}

@InProceedings{Solovay1978,
author="Solovay, Robert M.",
editor="Kechris, Alexander S.
and Moschovakis, Yiannis N.",
title="The independence of DC from AD",
booktitle="Cabal Seminar 76--77",
year="1978",
publisher="Springer Berlin Heidelberg",
address="Berlin, Heidelberg",
pages="171--183",
isbn="978-3-540-35626-4"
}

@inproceedings{LarsonST,
  title={The Stationary Tower: Notes on a Course by W. Hugh Woodin},
  author={Paul B. Larson},
  year={2004},
  url={https://api.semanticscholar.org/CorpusID:117100660}
}

@article{MartinSteel1989,
 ISSN = {08940347, 10886834},
 URL = {http://www.jstor.org/stable/1990913},
 author = {Donald A. Martin and John R. Steel},
 journal = {Journal of the American Mathematical Society},
 number = {1},
 pages = {71--125},
 publisher = {American Mathematical Society},
 title = {A Proof of Projective Determinacy},
 urldate = {2025-10-20},
 volume = {2},
 year = {1989}
}

@article{Steel2024,
title = {The comparison lemma},
journal = {Annals of Pure and Applied Logic},
volume = {175},
number = {1, Part B},
pages = {103329},
year = {2024},
note = {Kenneth Kunen (1943-2020)},
issn = {0168-0072},
doi = {https://doi.org/10.1016/j.apal.2023.103329},
url = {https://www.sciencedirect.com/science/article/pii/S0168007223000866},
author = {John R. Steel}
}

@article{Steel2015,
title = {An Introduction to Iterated Ultrapowers},
journal = {lecture notes},
volume = {},
number = {},
pages = {},
year = {2015},
note = {},
issn = {},
doi = {},
url = {https://www.math.cmu.edu/users/jcumming/Appalachian/steel_cmu_2015_files/Iteration-Ultrapowers.pdf},
author = {John R. Steel}
}

@book{WoodinPmax,
url = {https://doi.org/10.1515/9783110804737},
title = {The Axiom of Determinacy, Forcing Axioms, and the Nonstationary Ideal},
author = {W. Hugh Woodin},
publisher = {De Gruyter},
address = {Berlin, New York},
doi = {doi:10.1515/9783110804737},
isbn = {9783110804737},
year = {1999},
lastchecked = {2026-06-15}
}

@book{Cabal1,
place={Cambridge},
series={Lecture Notes in Logic},
title={Games, Scales and Suslin Cardinals: The Cabal Seminar, Volume I}, 
publisher={Cambridge University Press}, year={2008}, 
collection={Lecture Notes in Logic}
}

@book{Jech2007set,
  title={Set Theory: The Third Millennium Edition, revised and expanded},
  author={Jech, T.},
  isbn={9783540447610},
  lccn={2002030443},
  series={Springer Monographs in Mathematics},
  url={https://books.google.at/books?id=CZb-CAAAQBAJ},
  year={2007},
  publisher={Springer Berlin Heidelberg}
}

@InProceedings{FMW1992ub,
author="Feng, Qi
and Magidor, Menachem
and Woodin, Hugh",
editor="Judah, Haim
and Just, Winfried
and Woodin, Hugh",
title="Universally Baire Sets of Reals",
booktitle="Set Theory of the Continuum",
year="1992",
publisher="Springer US",
address="New York, NY",
pages="203--242",
isbn="978-1-4613-9754-0"
}

@article{Blass1979,
 ISSN = {00029947},
 URL = {http://www.jstor.org/stable/1998165},
 author = {Andreas Blass},
 journal = {Transactions of the American Mathematical Society},
 pages = {31--59},
 publisher = {American Mathematical Society},
 title = {Injectivity, Projectivity, and the Axiom of Choice},
 urldate = {2026-07-22},
 volume = {255},
 year = {1979}
}

@misc{bls2025nairian,
      title={Nairian Models}, 
      author={Douglas Blue and Paul B. Larson and Grigor Sargsyan},
      year={2025},
      eprint={2501.18958},
      archivePrefix={arXiv},
      primaryClass={math.LO},
      url={https://arxiv.org/abs/2501.18958}, 
    }

@article{SargsyanTrang2024,
        title={The exact consistency strength of the generic absoluteness for the universally Baire sets},
        volume={12},
        DOI={10.1017/fms.2023.127}, 
        journal={Forum of Mathematics, Sigma}, 
        author={Sargsyan, Grigor and Trang, Nam}, 
        year={2024},
        }

@book{SargsyanTrang2024lsa, 
place={Cambridge}, 
series={Lecture Notes in Logic}, 
title={The Largest Suslin Axiom}, 
publisher={Cambridge University Press}, 
author={Sargsyan, Grigor and Trang, Nam}, 
year={2024}, 
collection={Lecture Notes in Logic}
}

@article{Steel2005PFA,
  author  = {Steel, John R.},
  title   = {{PFA} implies {$AD^{L(\mathbb{R})}$}},
  journal = {The Journal of Symbolic Logic},
  volume  = {70},
  number  = {4},
  pages   = {1255--1296},
  year    = {2005}
}

@phdthesis{Ketchersid2000,
  author = {Ketchersid, Richard O'Neal},
  title  = {Toward {$AD_{\mathbb{R}}$} from the Continuum Hypothesis
            and an {$\omega_1$}-dense ideal},
  school = {University of California, Berkeley},
  year   = {2000}
}

@unpublished{SchindlerSteelCMI,
  author = {Schindler, Ralf and Steel, John R.},
  title  = {The Core Model Induction},
  note   = {Unpublished manuscript},
  year   = {2007},
  url    = {https://math.berkeley.edu/~steel/papers/corebookjul07.pdf}
}

@article{AdolfSargsyanTrangWilsonZeman2024,
  author  = {Adolf, Dominik and
             Sargsyan, Grigor and
             Trang, Nam and
             Wilson, Trevor M. and
             Zeman, Martin},
  title   = {Ideals and Strong Axioms of Determinacy},
  journal = {Journal of the American Mathematical Society},
  volume  = {37},
  number  = {4},
  pages   = {1203--1273},
  year    = {2024},
  doi     = {10.1090/jams/1041}
}

@article{Kunen1970,
title = {Some applications of iterated ultrapowers in set theory},
journal = {Annals of Mathematical Logic},
volume = {1},
number = {2},
pages = {179-227},
year = {1970},
issn = {0003-4843},
doi = {https://doi.org/10.1016/0003-4843(70)90013-6},
url = {https://www.sciencedirect.com/science/article/pii/0003484370900136},
author = {Kenneth Kunen}
}

@book{MitchellSteel2017fsit, place={Cambridge}, series={Lecture Notes in Logic}, title={Fine Structure and Iteration Trees}, publisher={Cambridge University Press}, author={Mitchell, William J. and Steel, John R.}, year={2017}, collection={Lecture Notes in Logic}}

@article{Neeman2002,
title = {Inner models in the region of a Woodin limit of Woodin cardinals},
journal = {Annals of Pure and Applied Logic},
volume = {116},
number = {1},
pages = {67-155},
year = {2002},
issn = {0168-0072},
url = {https://doi.org/10.1016/S0168-0072(01)00103-8},
author = {Itay Neeman}
}

@article{MuellerSargsyan2025gp,
  author  = {M{\"u}ller, Sandra and Sargsyan, Grigor},
  title   = {{G{\"o}del}'s program in set theory},
  journal = {Monatshefte f{\"u}r Mathematik},
  volume  = {208},
  pages   = {729--750},
  year    = {2025},
  doi     = {10.1007/s00605-025-02086-x},
  url     = {https://doi.org/10.1007/s00605-025-02086-x}
}

@article{Sargsyan2015,
author = {Sargsyan, Grigor},
year = {2015},
month = {07},
title = {Hod mice and the Mouse Set Conjecture},
volume = {236},
journal = {Memoirs of the American Mathematical Society},
doi = {10.1090/memo/1111}
}

@book{Steel2022MousePairs,
  author    = {Steel, John R.},
  title     = {A Comparison Process for Mouse Pairs},
  series    = {Lecture Notes in Logic},
  volume    = {51},
  publisher = {Cambridge University Press},
  year      = {2022},
  doi       = {10.1017/9781108886840},
  url       = {https://doi.org/10.1017/9781108886840}
}

@inbook{Steel2014Goedel, place={Cambridge}, series={Interpreting}, title={Gödel’s program}, booktitle={Interpreting Gödel: Critical Essays}, publisher={Cambridge University Press}, author={Steel, John R.}, editor={Kennedy, Juliette}, year={2014}, pages={153–179}, collection={Interpreting}}

@misc{BLS2026fse,
      title={The failure of square at all uncountable cardinals is weaker than a Woodin limit of Woodin cardinals}, 
      author={Douglas Blue and Paul Larson and Grigor Sargsyan},
      year={2026},
      eprint={2602.13077},
      archivePrefix={arXiv},
      primaryClass={math.LO},
      url={https://arxiv.org/abs/2602.13077}, 
}

@misc{GoldbergSargsyan2026measures,
      title={Measures in Nairian models, I}, 
      author={Gabriel Goldberg and Grigor Sargsyan},
      year={2026},
      eprint={2610.19088},
      archivePrefix={arXiv},
      primaryClass={math.LO},
      url={https://arxiv.org/abs/2610.19088}, 
}

@unpublished{Koschat2026changub,
  author = {Koschat, Lukas},
  title  = {The Chang-plus model over the universally Baire sets is a canonical model of determinacy},
  note   = {In preparation}
}

@article{Woodin2024brink,
title = {Large cardinals at the brink},
journal = {Annals of Pure and Applied Logic},
volume = {175},
number = {1, Part B},
pages = {103328},
year = {2024},
note = {Kenneth Kunen (1943-2020)},
issn = {0168-0072},
doi = {https://doi.org/10.1016/j.apal.2023.103328},
url = {https://www.sciencedirect.com/science/article/pii/S0168007223000854},
author = {W. {Hugh Woodin}}
}

@misc{Poveda2026UltimateL,
  author = {Poveda, Alejandro},
  title  = {The failure of the {Ultimate-$L$} conjecture},
  year   = {2026},
  month  = dec,
  note   = {Preprint, submitted},
  url    = {https://alejandropovedaruzafa.com/wp-content/uploads/2026/12/Arxiv.pdf}
}
